\documentclass[a4paper, reqno, 11pt, oneside]{amsart}

\usepackage[utf8]{inputenc}
\usepackage[UKenglish]{babel}
\usepackage{csquotes}
\usepackage{amsmath, amssymb, amsthm, amsfonts}
\usepackage{caption}
\usepackage{microtype}
\usepackage{mathtools}
\usepackage{graphicx}
\usepackage[dvipsnames]{xcolor}
\usepackage[bookmarks, bookmarksdepth=subsection, colorlinks, allcolors=Blue, final, pdfusetitle]{hyperref}
\usepackage{xpatch}
\usepackage{color}
\usepackage{tikz-cd}
\usepackage[inline,shortlabels]{enumitem}
\usepackage[capitalise,noabbrev,nameinlink]{cleveref}
\usepackage{quiver}
\usepackage{ifthen}
\usepackage{array}
\usepackage{booktabs}

\usepackage[colorinlistoftodos, obeyDraft, textsize=tiny, format=textup, tickmarkheight={0.1cm}]{todonotes}

\definecolor{neon-yellow}{RGB}{250, 255, 80}
\definecolor{neon-pink}{RGB}{255, 100, 250}
\definecolor{neon-green}{RGB}{160, 255, 100}
\definecolor{neon-blue}{RGB}{0, 250, 255}
\definecolor{neon-purple}{RGB}{200, 150, 255}

\usepackage{ifdraft}

\ifdraft{
    \addtolength{\oddsidemargin}{-2.5cm}
    \addtolength{\evensidemargin}{2.5cm}
    \addtolength{\marginparwidth}{2.5cm}

    \usepackage[inline]{showlabels}
}{
	\usepackage[final]{showlabels}
}

\usepackage[
    backend=biber,
    style=alphabetic,
    giveninits=true,
    maxbibnames=10,
    minbibnames=10,
    mincrossrefs=10,
    maxalphanames=3,
    minalphanames=2,
    bibencoding=utf8]{biblatex}

\AtBeginBibliography{
    \raggedright
}

\xpatchcmd{\proof}{\itshape}{\normalfont\bfseries}{}{}

\newtheorem{theorem}{Theorem}[section]
\newtheorem{proposition}[theorem]{Proposition}
\newtheorem{lemma}[theorem]{Lemma}

\newtheorem*{theorem*}{Theorem}

\theoremstyle{definition}

\newtheorem{definition}[theorem]{Definition}
\newtheorem{remark}[theorem]{Remark}

\newtheorem{example}[theorem]{Example}

\crefname{fact}{Fact}{Facts}
\Crefname{fact}{Fact}{Facts}
\crefname{assumption}{Assumption}{Assumptions}
\Crefname{assumption}{Assumption}{Assumptions}
\crefname{convention}{Convention}{Conventions}
\Crefname{convention}{Convention}{Conventions}
\crefname{question}{Question}{Questions}
\Crefname{question}{Question}{Questions}
\crefname{diagram}{Diagram}{Diagrams}
\Crefname{diagram}{Diagram}{Diagrams}
\makeatletter
\newcommand{\fps@diagram}{tbp}
\newcounter{diagram}
\def\ftype@diagram{1}
\def\ext@diagram{lof}
\def\fnum@diagram{\diagramname\ \thediagram}
\def\diagramname{Diagram}
\newenvironment{diagram}{%
\@float{diagram}%
}{%
\end@float
}
\newenvironment{diagram*}{%
\@dblfloat{diagram}%
}{%
\end@dblfloat
}
\makeatother

\usepackage{euscript} % Euler Script, without changing \mathcal.
\usepackage{xparse}   % \NewDocumentCommand and LaTeX3 support.

\NewDocumentCommand{\oneVar}{m}{\mathcal{#1}}

\DeclareMathAlphabet{\twoVar}{OT1}{lmss}{m}{sl} 

\DeclareMathAlphabet{\twoCon}{OT1}{lmss}{m}{n}

\ExplSyntaxOn

\tl_new:N \l__catnotation_name_tl

\NewDocumentCommand{\oneCon}{m}
  {
    \group_begin:
      \tl_set:Nn \l__catnotation_name_tl {#1}
      \regex_replace_all:nnN
        { [A-Z]+ }
        { \c{EuScript} \cB\{ \0 \cE\} }
        \l__catnotation_name_tl
      \mathord{\mathrm{\tl_use:N \l__catnotation_name_tl}}
    \group_end:
  }

\ExplSyntaxOff

\newcommand{\D}{\oneVar{D}}

\newcommand{\I}{\oneVar{I}}
\newcommand{\K}{\oneVar{K}}

\newcommand{\N}{\mathbb{N}}
\newcommand{\Z}{\mathbb{Z}}
\newcommand{\Q}{\mathbb{Q}}

\newcommand{\Set}{\oneCon{Set}}
\newcommand{\Mod}{\oneCon{Mod}}
\newcommand{\Graph}{\oneCon{Graph}}
\newcommand{\Vect}[1][\KK]{#1\text{-}\oneCon{Vect}}
\newcommand{\Hilb}{\oneCon{Hilb}}
\newcommand{\Ab}{\oneCon{Ab}}
\newcommand{\Field}{\oneCon{Field}}
\newcommand{\CRing}{\oneCon{CRing}}
\newcommand{\Mat}[1][\KK]{#1\text{-}\oneCon{Mat}}

\newcommand{\Rel}{\oneCon{Rel}}
\newcommand{\Corel}{\oneCon{Corel}}
\newcommand{\Codil}{\oneCon{Codil}}
\newcommand{\Cospan}{\oneCon{Cospan}}
\newcommand{\Amalg}{\oneCon{Amalg}}

\newcommand{\Gtp}{\oneCon{Gtp}}
\newcommand{\Isom}{\oneCon{Isom}}
\newcommand{\RegMono}{\oneCon{RegMono}}
\newcommand{\ParMono}{\oneCon{ParMono}}
\newcommand{\Mono}{\oneCon{Mono}}
\newcommand{\Con}{\oneCon{Con}}
\newcommand{\ProbSB}{{\oneCon{Prob}_{\mathrm{sb}}}}
\newcommand{\ProbStochSB}{{\oneCon{ProbStoch}_{\mathrm{sb}}}}

\newcommand{\Cat}{\twoCon{Cat}}
\newcommand{\Ind}{\twoCon{Ind}}
\newcommand{\Dag}{\twoCon{Dag}}
\newcommand{\Fix}{\twoCon{Fix}}

\newcommand{\ws}{\mathsf{ws}}
\newcommand{\wsr}{\mathsf{wsr}}
\newcommand{\jc}{\mathsf{jc}}

\DeclareMathOperator{\supp}{supp}

\DeclareMathOperator{\gtp}{gtp}

\DeclareMathOperator{\im}{im}

\newcommand{\id}{\mathrm{id}}
\renewcommand{\leq}{\leqslant}
\renewcommand{\geq}{\geqslant}

\renewcommand{\phi}{\varphi}
\newcommand{\op}{{\mathrm{op}}}
\newcommand{\tf}{{\mathrm{tf}}}
\newcommand{\ac}{{\mathrm{ac}}}
\newcommand{\conn}{{\mathrm{c}}}
\newcommand{\CC}{\mathbb{C}}
\newcommand{\KK}{\mathbb{K}}
\newcommand{\TT}{\mathbb{T}}
\newcommand{\PP}{\mathbb{P}}

\newcommand{\ScaleInd}[2]{%
\begingroup
\setbox0=\hbox{$#1\perp$}%
\setbox2=\hbox{$#1\smile$}%
\setbox4=\hbox{$#1\mid$}%
\dimen0=\dimexpr\wd2-\wd0\relax \multiply\dimen0 by 3
\ifdim\dimen0>\ht0 \dimen0=\ht0\fi
\dimen2=\fontdimen22\textfont2
\dimen4=.3\fontdimen8\textfont3
\ifx#1\scriptstyle
  \dimen2=\fontdimen22\scriptfont2 \dimen4=.3\fontdimen8\scriptfont3
\fi
\ifx#1\scriptscriptstyle
  \dimen2=\fontdimen22\scriptscriptfont2 \dimen4=.3\fontdimen8\scriptscriptfont3
\fi
\dimen4=\dimexpr\ht2-\dimen2+\dimen4\relax
\dimen4=.75\dimen4
\dimen6=2\dimen4 \divide\dimen6 by 3
\dimen8=\dimexpr\dimen0+\dimen6\relax
\setbox2=\hbox{%
  \lower\dimexpr.756\dimen2-\dimen4+\dimen6\relax
  \hbox{\scalebox{.75}{\box2}}}%
\ht2=\dimexpr2\dimen4-\dimen6\relax \dp2=\dimen6
\dimen4=.5\fontdimen8\textfont3
\ifx#1\scriptstyle \dimen4=.5\fontdimen8\scriptfont3\fi
\ifx#1\scriptscriptstyle \dimen4=.5\fontdimen8\scriptscriptfont3\fi
\setbox4=\hbox{%
  \raisebox{\dimexpr\depth+\dimen4\relax}{%
    \resizebox*{\width}{\dimexpr\dimen8-\dimen4\relax}{\box4}}}%
\hbox to\wd0{\hss
  \hbox to0pt{\hss\lower\dimen6\box4\hss}%
  \hbox to0pt{\hss\box2\hss}%
  \ifx#2\relax\else
    \setbox6=\hbox{$#1#2$\kern\wd0}%
    \ht6=\dimexpr\ht6+.086\dimen2\relax
    \dp6=\dimexpr\dp6+.086\dimen2\relax
    \hbox to0pt{\hss\lower\dimen6\hbox{%
      \raisebox{\depth}{\resizebox*{\width}{\dimen8}{\box6}}}\hss}%
  \fi
\hss}%
\endgroup}
\DeclareRobustCommand{\ind}{\mathop{\mathpalette\ScaleInd\relax}}

\tikzcdset{
    transformation/.style n args={2}{
        Rightarrow,
        to path={
            ($(\tikztostart)!#1!(\tikztotarget) + (0,0)!1ex!#2:(1,0)$)
            -- ($(\tikztostart)!#1!(\tikztotarget) - (0,0)!1ex!#2:(1,0)$) \tikztonodes
        },
        every label/.append style={
            inner sep=0.8ex,
        }
    },
    transformation/.default={0.5}{90}
}

\title[Connecting independence]{Connecting independence in model theory and dagger category theory}
\author{Matthew Di Meglio, Mark Kamsma, and Ji\v{r}\'{i} Rosick\'{y}}

\date{\today}

\thanks{
\begin{minipage}{0.6\textwidth}
The second-named author was supported by the Marie Sk\l{}odowska-Curie postdoctoral fellowship 101130801.
\end{minipage}%
\begin{minipage}{0.4\textwidth}
\begin{center}
    \includegraphics[height=1cm]{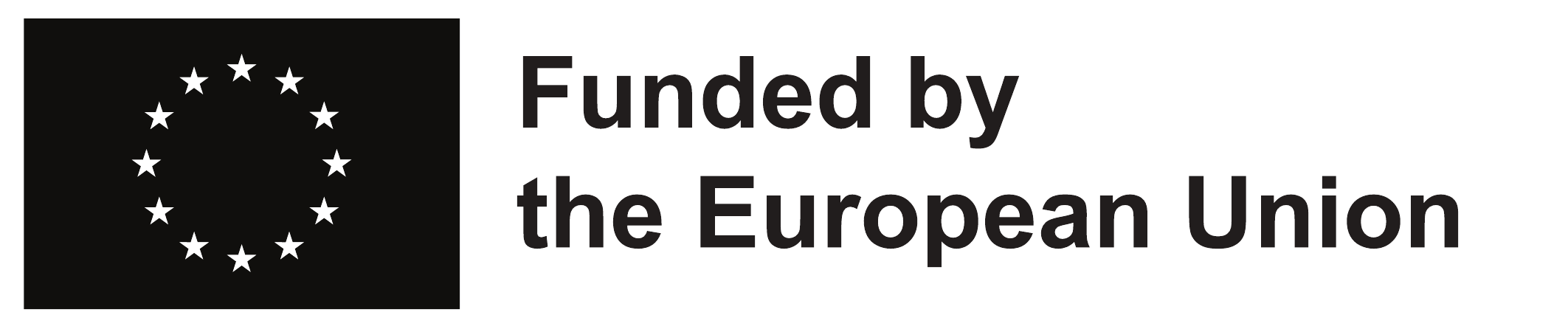}
\end{center}
\end{minipage}
\nopunct
}

\address[Matthew Di Meglio]{Laboratoire Méthodes Formelles, Inria, CNRS, ENS Paris-Saclay, Université Paris-Saclay, 91190, Gif-sur-Yvette, France}
\email[]{mattd@lmf.cnrs.fr}
\urladdr{https://mdimeglio.github.io}

\address[Mark Kamsma]{Department of Mathematics and Statistics\newline
Masaryk University, Faculty of Sciences\newline
Kotl\'{a}\v{r}sk\'{a} 2, 611 37, Brno, Czech Republic}
\email[]{mark@markkamsma.nl}
\urladdr{https://markkamsma.nl}

\address[Ji\v{r}\'{i} Rosick\'{y}]{Department of Mathematics and Statistics\newline
Masaryk University, Faculty of Sciences\newline
Kotl\'{a}\v{r}sk\'{a} 2, 611 37, Brno, Czech Republic}
\email[]{rosicky@math.muni.cz}
\urladdr{https://www.math.muni.cz/~rosicky/}
 
\begin{document}

\begin{abstract}
Independence relations, such as linear independence in vector spaces, orthogonality in Hilbert spaces, and algebraic independence in fields, have recently been studied categorically from different perspectives: one coming from model theory and one using the language of dagger categories. We establish a correspondence between the two in terms of a 2-equivalence. Given a category with a weakly stable independence relation, we construct a dagger category of co-relations, which are encoded by Galois types. The key ingredients, Galois types and weak stability, come from model theory. Conversely, given a dagger category, its wide subcategory of isometries carries a natural independence relation, which we call \emph{dagger independence}. These constructions are 2-functorial. We establish a relative 2-adjunction between these 2-functors, which restricts to a 2-adjoint 2-equivalence between categories with a weakly stable independence relation in which every independent square is a pullback and dagger categories with joint codilations. This generalises (after dualising) the known equivalence between epi-regular independence categories and dilatory dagger categories.
\end{abstract}

\maketitle

\setcounter{tocdepth}{1}
\tableofcontents

\section{Introduction}

Linear independence, algebraic independence, stochastic independence, and orthogonality play similar roles in different parts of mathematics. Two lines of research, one originating in model theory~\cite{lieberman-forking_independence_categorical_point_view,lieberman-cellular_categories_stable_independence,kamsma-unstable_independence_categorical_point_view} and the other in computer science and probability theory~\cite{simpson-category_theoretic_structure_independence_conditional_independence,simpson-equivalence_conditional_independence_atomic_sheaf_logic}, separately arrived at similar category-theoretic abstractions of such notions of independence. 
In both cases, the abstraction is a distinguished class of commuting squares. We call such a class an \emph{independence relation} and refer to its elements as \textit{independent squares}. The independence of a commuting square formed by a cospan \(A \rightarrow D \leftarrow B\) and a span \(A \leftarrow C \rightarrow B\) is usually interpreted as the independence of \(A\) and \(B\) in \(D\) relative to \(C\).

Of central interest to model theorists are the independence relations that they call \textit{weakly stable}~\cite[Rem.~2.6(2)]{lieberman-cellular_categories_stable_independence} (or \textit{stationary}~\cite{tentIsometryGroupUrysohn2013}). The axioms, which are listed in \cref{s:weakly-stable}, are inspired by Shelah's non-forking independence in stable first-order theories~\cite{shelahClassificationTheoryNumber1990,lieberman-forking_independence_categorical_point_view}. The independence relations studied by computer scientists and probability theorists are, in essence, the weakly stable ones with respect to which each span has an \textit{independent pushout}, that is, an initial completion to an independent square. Certain canonical constructions resembling pushouts or pullbacks, like the conditional product of probability spaces, are in fact independent pushouts with respect to such an independence relation (possibly after dualising).\footnote{
Weak stability is not a self-dual concept. In the present paper, the cited definitions and results from computer science and probability theory have been dualised, where appropriate, to align them with the ones from model theory. One reason to prefer the model-theory orientation is that accessibility, which is important in model theory, does not dualise well.} While the existence of independent pushouts simplifies the theory, there are many important weakly stable independence relations, such as algebraic independence on the category of algebraically closed fields (see \cref{ex:running-fields,independent-polypushout-example}), with respect to which not all independent pushouts exist.

The abstraction from computer science has already been connected with dagger categories~\cite{di_meglio-dagger_categories_relations}, the basic structures of categorical quantum theory~\cite{abramskyCategoricalSemanticsQuantum2004,selinger-dagger_compact_closed_categories,heunenCategoriesQuantumTheory2019}. A \emph{dagger} on a category is an involution \(f \mapsto f^\dagger\) that reverses the direction of morphisms; it abstracts the adjoint of a bounded linear map and the converse of a relation. The \emph{isometries} in a dagger category~\(\D\) are the morphisms~\(f\) such that \(f^\dagger f\) is an identity. They form a wide subcategory \(\Isom(\D)\) of \(\D\), on which the dagger determines an independence relation that we call \emph{dagger independence} (\cref{s:dag}). For Hilbert spaces, dagger independence is orthogonality of closed subspaces relative to their intersection.

Our main result (\cref{fixed-point-2-equivalence}) connects the two lines of research, by establishing a 2-equivalence between the appropriate 2-subcategories of the 2-categories $\Dag$ of dagger categories and $\Ind$ of categories equipped with an independence relation. Our result extends an existing 2-equivalence \cite[Thm~4.12]{di_meglio-dagger_categories_relations}, as we explain further down and in \cref{s:factorisation}.
\begin{theorem*}
The 2-functors below form a 2-equivalence of 2-categories
\[
    \begin{tikzcd}[column sep=huge, cramped]
        \Ind_{\wsr} \arrow[r, "\Gtp", shift left=2]
        & \Dag_{\jc} \arrow[l, "\Isom", shift left=2]
    \end{tikzcd}.
\]
\end{theorem*}
Here $\Dag_{\jc}$ is the 2-category of dagger categories with joint codilations, which we further explain below, and $\Ind_{\wsr}$ is the 2-category of categories equipped with a weakly stable independence relation whose morphisms are all regular monomorphisms. The condition that all morphisms are regular monomorphisms is equivalent to all independent squares being pullback squares (\cref{p:eta-isomorphism}). Many independence relations that arise naturally in model theory have this property (see the proof of \cref{omega-stability-implies-weak-independent-pushouts}) and are thus covered by this 2-equivalence.

On the dagger side, a \emph{codilation} of a morphism $f$ is a cospan of isometries $(s_1, s_2)$ such that $f = s_2^\dagger s_1$ (\cref{codilations}). A dagger category \emph{has joint codilations} when every morphism has a codilation and any two codilations of the same morphism admit morphisms of codilations into a common `bigger' codilation (\cref{joint-codilations}).

Under the 2\nobreakdash-equivalence, sets and injective functions, with the pullback squares as the independent squares, correspond to sets and injective partial functions. Similarly, Hilbert spaces and isometries, with dagger independence, correspond to Hilbert spaces and \emph{contractions}, which are the linear maps of norm at most~\(1\) (\cref{ex:gtp-set-mono,ex:bounded-hilb,ex:counits}).

We already described one half of the 2-equivalence: to a dagger category $\D$ we associate the category $\Isom(\D)$ of isometries with dagger independence $\perp$. Conversely, given a category $\K$ with a weakly stable independence relation $\ind$, we construct a dagger category $\Gtp(\K, \ind)$ with the same objects and whose morphisms are \emph{co-relations}. In a category with pushouts, co-relations can be encoded by isomorphism classes of cospans and are composed using pushouts. The dagger swaps the legs of the cospan. We use independent squares instead of pushouts. So to keep composition well-defined, we have to weaken the equivalence relation on the cospans. The key ingredient for doing so is that of \emph{Galois types}, which generalise the types from model theory (\cref{s:galois-types}). Two cospans have the same Galois type when they become equal after their apices are mapped into a common object. For example, in the category of sets with injective functions, the Galois type of a cospan $A \to D \leftarrow B$ is determined by which elements of $A$ are identified with elements of $B$ in $D$. These constructions work in greater generality than our 2-equivalence, resulting in a more general relative 2-adjunction (\cref{gal-isom-adj}), which restricts to our 2-equivalence.
\begin{theorem*}
The 2-functor $\Gtp$ is left 2-adjoint to $\Isom$, relative to the inclusion $\Ind_{\ws} \hookrightarrow \Ind$. That is, there is a family of isomorphisms of hom-categories
\[
\Dag(\Gtp(\K, \ind), \D) \cong \Ind((\K, \ind), (\Isom(\D), \perp)),
\]
natural in $\D$ in $\Dag$ and $(\K, \ind)$ in $\Ind_{\ws}$.
\end{theorem*}
The idea of using independent squares to compose (equivalence classes of) cospans comes from earlier work on dagger categories of relations, where \emph{mono-coregular independence categories} were introduced~\cite{di_meglio-dagger_categories_relations}. Such categories more directly generalise composition using pushouts: they assume that every cospan factors through a jointly epic cospan and that every span has an \emph{independent pushout}. An independent pushout of a span is an initial cospan among those that complete the span to an independent square~\cite[Def.~6.1]{simpson-equivalence_conditional_independence_atomic_sheaf_logic}. The co-relations are then encoded by isomorphism classes of jointly epic cospans, which are composed using independent pushouts. There is a 2-equivalence between mono-coregular independence categories and dagger categories with codilators for all morphisms~\cite[Thm~4.12]{di_meglio-dagger_categories_relations}. A \emph{codilator} of a morphism is an initial codilation of that morphism. Having codilators for all morphisms implies having joint codilations (\cref{t:correspondence}\ref{t:correspondence:all}). On the other side, the factorisation axiom means that every cospan has the same Galois type as a jointly epic cospan. As a result, we recover this 2-equivalence as a restriction of our 2-equivalence (\cref{s:factorisation}).

The universal property that the axioms from computer science add to weak stability is the existence of independent pushouts, but generally these may not exist. We already mentioned the example of algebraic independence in algebraically closed fields. However, algebraic independence does have \emph{independent polypushouts} (\cref{independent-polypushout-example}), where the morphism induced by the universal property is unique only up to a unique automorphism of the cospan. \emph{Weak independent pushouts} are a further weakening that only require some induced morphism, without any uniqueness requirements. Non-forking independence for a complete countable $\omega$-stable theory always has weak independent pushouts (\cref{omega-stability-implies-weak-independent-pushouts}). Codilators can be weakened in a similar manner. \Cref{t:correspondence} states the correspondence between independent pushouts, codilators, and their weakenings. The examples of \cref{s:examples} show that all of these notions are distinct.

%%%%%%%%%%%%%%%%%%%%%%%%%%%%%%%%%%%%%%%%
\subsection*{Conventions and notation}
\label{s:conventions}
%%%%%%%%%%%%%%%%%%%%%%%%%%%%%%%%%%%%%%%%

In this paper, all 2-categorical notions (2-categories, 2-functors, etc.) are assumed to be strict. The reader interested only in the (1-)categorical story may safely ignore the prefix ``2-'' and skip the discussions about the 2-cells. Composition of morphisms and horizontal composition of 2-cells will either be written explicitly using \(\circ\) or implicitly via juxtaposition. Vertical composition of 2-cells will always be written explicitly using \(*\).

We will write \((f, g) \colon C \to (A, B)\) for a span
\[
	\begin{tikzcd}[cramped]
		A &
		C \arrow[l, "f" swap] \arrow[r, "g"]	&
		B
	\end{tikzcd}
	.
\]
Similarly, we will write \((u, v) \colon (A, B) \to D\) for a cospan 
\[
	\begin{tikzcd}[cramped]
		A &
		D \arrow[from=l, "u"] \arrow[from=r, "v" swap]	&
		B
	\end{tikzcd}
	.
\]
Given objects \(X\) and \(Y\), a morphism from a cospan \((a_1, a_2) \colon (X, Y) \to A\) to a cospan \((b_1, b_2) \colon (X, Y) \to B\) is a morphism \(f \colon A \to B\) such that \(fa_1 = b_1\) and \(fa_2 = b_2\); such cospans and their morphisms form a category, which we will denote by \(\Cospan_{\K}(X, Y)\), where \(\K\) is the ambient category, or by \(\Cospan(X, Y)\) when \(\K\) is clear from the context.

An \textit{amalgam} of a span \((f, g) \colon C \to (A, B)\) is a cospan \((u, v) \colon (A, B) \to D\) such that \(uf = vg\).

%%%%%%%%%%%%%%%%%%%%%%%%%%%%%%%%%%%%%%%%
%%%%%%%%%%%%%%%%%%%%%%%%%%%%%%%%%%%%%%%%
\section{Independence relations}
\label{s:ind}
%%%%%%%%%%%%%%%%%%%%%%%%%%%%%%%%%%%%%%%%
%%%%%%%%%%%%%%%%%%%%%%%%%%%%%%%%%%%%%%%%

This section introduces the concepts needed to state the main results (\cref{gal-isom-adj,fixed-point-2-equivalence}). Categories equipped with an independence relation are organised into a 2-category \(\Ind\) (\cref{s:compositional}); those whose independence relation is weakly stable, a kind studied in model theory, form a full 2-subcategory \(\Ind_{\ws}\) (\cref{s:weakly-stable}). The isometries of each dagger category carry a canonical independence relation, which yields a 2-functor \(\Isom \colon \Dag \to \Ind\) from the 2-category of dagger categories (\cref{s:dag}). This is the easy half of the correspondence: \cref{s:ind-to-dag} constructs a left 2-adjoint of \(\Isom\) relative to the inclusion of \(\Ind_{\ws}\) into \(\Ind\).

\begin{definition}
\label{independence-relation}
An \emph{independence relation} on a category $\K$ is a class $\ind$ of commuting squares in $\K$. A square in \(\K\) is called $\ind$-\emph{independent} (or merely \emph{independent} if $\ind$ is clear from context) if it is in \(\ind\). To say that a square
\[\begin{tikzcd}[sep=scriptsize]
	A & D \\
	C & B
	\arrow[from=1-1, to=1-2]
	\arrow[from=2-1, to=1-1]
	\arrow[from=2-1, to=2-2]
	\arrow[from=2-2, to=1-2]
\end{tikzcd}\]
is $\ind$-\emph{independent}, we sometimes write $A \ind^D_C B$. An amalgam of a span is called \textit{\(\ind\)-independent} (or merely \textit{independent}) if the commuting square that it forms with the span is \(\ind\)-independent.
\end{definition}

The reader not yet familiar with the literature on independence in model theory may object to the lack of axioms in the (standard) definition above. The issue with including axioms is that it is unclear which ones should be included: there are several non-equivalent options.

%%%%%%%%%%%%%%%%%%%%%%%%%%%%%%%%%%%%%%%%
\subsection{Compositional independence}
\label{s:compositional}
%%%%%%%%%%%%%%%%%%%%%%%%%%%%%%%%%%%%%%%%

Categories equipped with an independence relation and functors that preserve independent squares form a category. To extend it to a 2-category, the natural transformations whose naturality squares are independent are the obvious candidates for the 2-cells. Unfortunately, these natural transformations are not closed under the usual vertical composition of natural transformations. The issue is that we did not require independent squares to be closed under composition.

\begin{definition}
\label{d:compositional}
An independence relation
\begin{itemize}
	\item is (\textit{horizontally}) \textit{unital} when a commuting square is independent if its top and bottom morphisms are identity morphisms;
	\item is (\textit{horizontally}) \emph{transitive} when the outer rectangle in a diagram
	\[\begin{tikzcd}[sep=scriptsize]
		A & D & F \\
		C & B & E
		\arrow[from=1-1, to=1-2]
		\arrow[from=1-2, to=1-3]
		\arrow[from=2-1, to=1-1]
		\arrow[from=2-1, to=2-2]
		\arrow[from=2-2, to=1-2]
		\arrow[from=2-2, to=2-3]
		\arrow[from=2-3, to=1-3]
	\end{tikzcd}\]
	is independent if the inner squares are independent; and
	\item is (\textit{horizontally}) \textit{compositional} if it is unital and transitive.
\end{itemize}
\end{definition}

Reflecting squares along their diagonals yields the analogous notions of \textit{vertically} unital, transitive, and compositional independence relations.\footnote{Horizontal and vertical transitivity are called right and left transitivity, respectively, in the model-theoretic literature~\cite[Def.~3.15]{lieberman-forking_independence_categorical_point_view}.} For each symmetric independence relation (\cref{weakly-stable-independence} below), each horizontal notion is equivalent to its vertical counterpart.

\begin{definition}
Let \(\Ind\) denote the 2-category whose
\begin{itemize}
	\item objects are the pairs \((\K, \ind)\) consisting of a category \(\K\) and a vertically compositional independence relation \(\ind\) on \(\K\);
	\item morphisms \((\K, \ind) \to (\K', \ind')\) are the functors \(F \colon \K \to \K'\) that map \(\ind\)-independent squares to \(\ind'\)-independent squares; and
	\item 2-cells \(F \Rightarrow G \colon (\K, \ind) \to (\K', \ind')\) are the natural transformations \(\alpha \colon F \Rightarrow G\) whose naturality squares are \(\ind'\)-independent, that is, such that for each morphism \(f \colon X \to Y\) in \(\K\), the square
	\[
		\begin{tikzcd}
			GX
				\arrow[r, "Gf"]
				&
			GY
				\\
			FX
				\arrow[u, "\alpha_X"]
				\arrow[r, "Ff" swap]
				&
			FY
				\arrow[u, "\alpha_Y" swap]
		\end{tikzcd}
	\]
	in \(\K'\) is \(\ind'\)-independent;
\end{itemize}
with the usual compositions of functors and natural transformations.
\end{definition}

Requiring that the independence relations in the objects be vertically compositional ensures that the 2-cells include the identity natural transformations and are closed under the usual vertical composition of natural transformations. This is because the naturality squares of a vertical composite are obtained by pasting naturality squares vertically. The 2-cells are also closed under whiskering. Indeed, given morphisms \(F,G\) and a 2-cell \(\alpha\) in \(\Ind\) such that \(F\alpha\) and \(\alpha G\) are defined, the naturality squares of \(F\alpha\) are the images under \(F\) of those of \(\alpha\), and those of \(\alpha G\) are among those of \(\alpha\). Since every horizontal composite is a vertical composite of whiskerings, the 2-cells are closed under horizontal composition.

\begin{lemma}
\label{l:ind-iso-reflects}
A morphism in \(\Ind\) is an isomorphism if and only if it reflects independent squares and lies over an isomorphism in \(\Cat\).
\end{lemma}

\begin{proof}
Let \(F \colon (\K,\ind) \to (\K',\ind')\) be a morphism in \(\Ind\). If \(F\) has an inverse \(G\) in \(\Ind\), then their underlying functors are inverses of each other in \(\Cat\). Moreover, for each square \(S\) in \(\K\), if \(F(S)\) is independent, then \(G(F(S))=S\) is independent because \(G\) preserves independence. Hence \(F\) reflects independence. Conversely, suppose that the underlying functor of \(F\) has an inverse \(G\), and that \(F\) reflects independence. For each independent square \(S'\) in \(\K'\), the square \(F(G(S'))=S'\) is independent; since \(F\) reflects independence, the square \(G(S')\) is also independent. Hence \(G\) is a morphism in \(\Ind\), and thus is an inverse of \(F\) in \(\Ind\).
\end{proof}

%%%%%%%%%%%%%%%%%%%%%%%%%%%%%%%%%%%%%%%%
\subsection{Weakly stable independence}
\label{s:weakly-stable}
%%%%%%%%%%%%%%%%%%%%%%%%%%%%%%%%%%%%%%%%
The central notion of independence in this paper is that of \textit{weakly stable} independence~\cite[Rem.~2.6(2)]{lieberman-cellular_categories_stable_independence}, which we recall below. This is a weakening of \emph{stable} independence, which captures the properties of Shelah's non-forking independence in stable theories \cite{shelahClassificationTheoryNumber1990,lieberman-forking_independence_categorical_point_view}. A weakly stable independence relation is stable precisely when it satisfies an additional smallness condition~\cite[Rem.~2.6(2)]{lieberman-cellular_categories_stable_independence}, which we will not need and thus not recall.

\begin{definition}
\label{weakly-stable-independence}
An independence relation
\begin{itemize}
	\item is \emph{symmetric} when a square is independent if its reflection along its diagonal is independent;
	\item is \emph{invariant} when, for each diagram
	\[\begin{tikzcd}[sep=scriptsize]
		&& {D'} \\
		A & D & \\
		C & B &
		\arrow[curve={height=-12pt}, from=2-1, to=1-3]
		\arrow[from=2-1, to=2-2]
		\arrow[from=2-2, to=1-3]
		\arrow[from=3-1, to=2-1]
		\arrow[from=3-1, to=3-2]
		\arrow[from=3-2, to=2-2]
		\arrow[curve={height=12pt}, from=3-2, to=1-3]
	\end{tikzcd}\]
	that commutes, the inner square is independent if and only if the outer square is independent;\footnote{The \textit{if} direction is dual to the \textit{descent property}~\cite[Def.~6.2]{simpson-equivalence_conditional_independence_atomic_sheaf_logic}; see \cref{s:correspondence}.}
	\item satisfies \emph{existence} when every span admits an independent amalgam;
	\item satisfies \emph{uniqueness} when, for each span \((f, g)\) and all independent amalgams \((u_1, v_1) \colon (A, B) \to D_1\) and \((u_2, v_2) \colon (A, B) \to D_2\) of \((f, g)\), there exists a cospan \((d_1, d_2) \colon (D_1, D_2) \to D\) such that the diagram
	\[\begin{tikzcd}[sep=scriptsize]
		& {D_1} & D \\
		A && {D_2} \\
		C & B
		\arrow["{d_1}", from=1-2, to=1-3]
		\arrow["{u_1}", from=2-1, to=1-2]
		\arrow["{u_2}"{pos=0.8}, from=2-1, to=2-3]
		\arrow["{d_2}"', from=2-3, to=1-3]
		\arrow["f", from=3-1, to=2-1]
		\arrow["g"', from=3-1, to=3-2]
		\arrow["{v_1}"{pos=0.2}, crossing over, from=3-2, to=1-2]
		\arrow["{v_2}"', from=3-2, to=2-3]
	\end{tikzcd}\]
	commutes, that is, such that \(d_1 u_1 = d_2 u_2\) and \(d_1 v_1 = d_2 v_2\); and
	\item is \emph{weakly stable} if it is symmetric, transitive, and invariant, and satisfies existence and uniqueness.
\end{itemize}
\end{definition}

The existence and uniqueness properties can be conveniently rephrased in terms of the following categories of amalgams.

\begin{definition}
\label{d:amalg}
For each span \((f, g) \colon C \to (A, B)\) in a category with an independence relation \(\ind\), let \(\Amalg_{\ind}(f, g)\) denote the full subcategory of \(\Cospan(A, B)\) whose objects are the \(\ind\)-independent amalgams of \((f, g)\).
\end{definition}

Say that a category has the \emph{joint continuation property} if every two of its objects are the feet of some cospan.\footnote{This is the categorical form of the \emph{joint embedding property} from model theory (e.g.,~\cite[p.~363]{hodges-model_theory}).}

\begin{remark}
\label{r:amalg-jcp}
The existence property of an invariant independence relation \(\ind\) says that every category \(\Amalg_{\ind}(f, g)\) is non-empty. The uniqueness property says that every such category has the joint continuation property.
\end{remark}

Let us now recall some examples of weakly stable independence relations. When the ambient category consists only of embeddings, we will identify the corners of a commuting square with their images in the top-right corner.

\begin{example}
\label{ex:running-sets}
Let \(\Mono(\Set)\) denote the category of sets and injective functions. Declare a commuting square
\[\begin{tikzcd}[sep=small]
	A & D \\
	C & B
	\arrow[from=1-1, to=1-2]
	\arrow[from=2-1, to=1-1]
	\arrow[from=2-1, to=2-2]
	\arrow[from=2-2, to=1-2]
\end{tikzcd}\]
in \(\Mono(\Set)\) independent when it is a pullback in \(\Set\), or equivalently in \(\Mono(\Set)\), that is, when \(A \cap B = C\). In other words, \(A\) and \(B\) are disjoint relative to \(C\). This independence relation is weakly stable~\cite[Ex.~3.31(1)]{lieberman-forking_independence_categorical_point_view}.
\end{example}

\begin{example}
\label{ex:running-vect}
Given a field \(\KK\), let \(\Mono(\Vect)\) denote the category of vector spaces over \(\KK\) and injective linear maps. Declare a commuting square
\[\begin{tikzcd}[sep=small]
	A & D \\
	C & B
	\arrow[from=1-1, to=1-2]
	\arrow[from=2-1, to=1-1]
	\arrow[from=2-1, to=2-2]
	\arrow[from=2-2, to=1-2]
\end{tikzcd}\]
in \(\Mono(\Vect)\) independent when it is a pullback, that is, when \(A \cap B = C\). In other words, \(A\) and \(B\) are linearly independent relative to \(C\): the sum of \(A/C\) and \(B/C\) in \(D/C\) is direct. Again, this independence relation is weakly stable~\cite[Ex.~3.31(2)]{lieberman-forking_independence_categorical_point_view}.
\end{example}

We will now see an example of a category that admits two different weakly stable independence structures, thus showing that weakly stable independence relations really are additional structure on a category.

\begin{example}
\label{ex:running-graphs}
A \emph{graph} is a set equipped with a reflexive and symmetric binary relation; the elements of the set are called \emph{vertices}, and related vertices are said to be \emph{adjacent}. Let \(\Graph\) denote the category of graphs and graph homomorphisms, and let \(\RegMono(\Graph)\) denote its wide subcategory of regular monomorphisms. These are precisely the \emph{embeddings}, that is, the injective graph homomorphisms that reflect adjacency. A commuting square
\[\begin{tikzcd}[sep=small]
	A & D \\
	C & B
	\arrow[from=1-1, to=1-2]
	\arrow[from=2-1, to=1-1]
	\arrow[from=2-1, to=2-2]
	\arrow[from=2-2, to=1-2]
\end{tikzcd}\]
in \(\RegMono(\Graph)\) is \(\ind\)-independent when \(A \cap B = C\) and no vertex of \(A \setminus C\) is adjacent to a vertex of \(B \setminus C\), and is \(\ind'\)-independent when \(A \cap B = C\) and every vertex of \(A \setminus C\) is adjacent to every vertex of \(B \setminus C\). Both of these independence relations are weakly stable~\cite[Ex.~3.31(6) and Rem.~5.5]{lieberman-forking_independence_categorical_point_view}. A high-level way to prove this uses an alternative characterisation of the \(\ind\)-independent squares as the ones whose comparison to \(D\) from the pushout of \(A\) and \(B\) over \(C\) in \(\Graph\) is a regular monomorphism~\cite[Defs.~3.1 and~3.4, and Prop.~3.5]{kamsma-unstable_independence_categorical_point_view}, and the fact that \(\ind'\) is the image of \(\ind\) under the automorphism of \(\RegMono(\Graph)\) that interchanges adjacency and non-adjacency of distinct vertices.
\end{example}

\begin{example}
\label{ex:running-fields}
Let \(\Field_\ac\) denote the category of algebraically closed fields and field homomorphisms. For each span \(C \to (A, B)\) in \(\Field_\ac\), the pushout of the span in the category \(\CRing\) of commutative rings is the tensor product \(A \otimes_C B\). Declare a commuting square
\[\begin{tikzcd}[sep=small]
	A & D \\
	C & B
	\arrow[from=1-1, to=1-2]
	\arrow[from=2-1, to=1-1]
	\arrow[from=2-1, to=2-2]
	\arrow[from=2-2, to=1-2]
\end{tikzcd}\]
in \(\Field_\ac\) independent when the comparison \(A \otimes_C B \to D\) in \(\CRing\) is injective, that is, when \(A\) and \(B\) are linearly disjoint over \(C\) inside \(D\). As \(C\) is algebraically closed, this holds if and only if \(A\) and \(B\) are algebraically independent over \(C\) inside \(D\)~\cite[Props~VIII.3.2 and~VIII.4.11(c), and Thm~VIII.4.12]{lang-algebra}. This independence relation is weakly stable~\cite[Ex.~3.31(3)]{lieberman-forking_independence_categorical_point_view} (see also~\cite[Cor.~8.5.13]{tentCourseModelTheory2012}).
\end{example}

In all of the examples above, every independent square is a pullback. This property will be important in \cref{p:eta-isomorphism} in \cref{s:adj-equiv}. The next example, which comes from probability theory, does not have this property.

\begin{example}
\label{ex:running-probability}
Let \(\ProbSB\) be the category of standard Borel probability spaces and measure-preserving measurable maps~\cite[Def.~8.8]{simpson-equivalence_conditional_independence_atomic_sheaf_logic}.\footnote{The morphisms are \textit{not} taken modulo almost sure equality. Every standard Borel space admits a compatible Polish topology, so this category is equivalent to that of Polish probability spaces and measure-preserving Borel maps~\cite[Sec.~2]{simpson-probability_sheaves_giry_monad}.}
Its morphisms \((\Omega, \PP) \to (A, \PP_A)\) are the \(A\)-valued random variables on \((\Omega, \PP)\) whose distribution is~\(\PP_A\). Declare a commuting square
\[\begin{tikzcd}
	(\Omega, \PP) & (B, \PP_B) \\
	(A, \PP_A) & (C, \PP_C)
	\arrow["Y", from=1-1, to=1-2]
	\arrow["X"', from=1-1, to=2-1]
	\arrow["g", from=1-2, to=2-2]
	\arrow["f"', from=2-1, to=2-2]
\end{tikzcd}\]
in \(\ProbSB\) independent when \(X\) and~\(Y\) are conditionally independent given \(fX = gY\). The induced independence relation on \(\ProbSB^\op\) is weakly stable. Indeed, it is symmetric and transitive~\cite[Ex.~5.2]{simpson-category_theoretic_structure_independence_conditional_independence}. For invariance, compare the joint distribution of the relevant spans of random variables. Existence and uniqueness will be verified later in \cref{ex:probability}.
\end{example}

Every weakly stable independence relation has the properties introduced in \cref{d:extra-props} below; this follows from \cref{l:basic-existence,l:monotonic-isomorphism} after it.

\begin{definition}
\label{d:extra-props}
An independence relation
\begin{itemize}
	\item satisfies \emph{basic existence} when a commuting square is independent if its bottom or left-hand morphism is invertible;
	\item is \emph{isomorphism invariant} when for each commuting diagram
	\[\begin{tikzcd}[sep=scriptsize]
		{A'} &&& {D'} \\
		& A & D \\
		& C & B \\
		{C'} &&& {B'}
		\arrow[from=1-1, to=1-4]
		\arrow["\cong"{sloped, pos=0.4}, from=2-2, to=1-1]
		\arrow[from=2-2, to=2-3]
		\arrow["\cong"{sloped, pos=0.4}, from=2-3, to=1-4]
		\arrow[from=3-2, to=2-2]
		\arrow[from=3-2, to=3-3]
		\arrow["\cong"{sloped, pos=0.4}, from=3-2, to=4-1]
		\arrow[from=3-3, to=2-3]
		\arrow["\cong"{sloped, pos=0.4}, from=3-3, to=4-4]
		\arrow[from=4-1, to=1-1]
		\arrow[from=4-1, to=4-4]
		\arrow[from=4-4, to=1-4]
	\end{tikzcd}\]
	with the depicted isomorphisms, if the inner square is independent then the outer square is independent; and
	\item is (\textit{vertically}) \emph{monotonic}\footnote{This property is called left monotonicity in the model-theoretic literature~\cite[Def.~3.19]{lieberman-forking_independence_categorical_point_view}.} when for each diagram
	\[\begin{tikzcd}[sep=small]
		&A & D \\
		{A'} && \\
		C && B
		\arrow[from=1-2, to=1-3]
		\arrow[from=2-1, to=1-2]
		\arrow[from=3-1, to=2-1]
		\arrow[from=3-1, to=3-3]
		\arrow[from=3-3, to=1-3]
	\end{tikzcd}\]
	that commutes, if $A \ind^D_C B$ then $A' \ind^D_C B$.
\end{itemize}
\end{definition}

\begin{lemma}
\label{l:basic-existence}
If an independence relation is invariant and satisfies existence, then it satisfies basic existence.
\end{lemma}

\begin{proof}
The proof of~\cite[Lem.~3.12]{lieberman-forking_independence_categorical_point_view} applies essentially unchanged.
\end{proof}

\begin{lemma} 
\label{l:monotonic-isomorphism}
If an independence relation is transitive and satisfies basic existence, then it is monotonic and isomorphism invariant.
\end{lemma}

\begin{proof}
\underline{Monotonicity}. The left-hand rectangle in the diagram
\[
	\begin{tikzcd}[sep=scriptsize]
		{A'}
			\arrow[r]
			&
		A
			\arrow[r]
			&
		D
	\\
		&
		{A'}
			\arrow[u]
		&
	\\
		C
			\arrow[r, equals]
			\arrow[uu]
		&
		C
			\arrow[r]
			\arrow[u]
		&
		B
			\arrow[uu]
	\end{tikzcd}
\]
is independent by basic existence and the right-hand one is independent by assumption, so the outer square is independent by transitivity.

\underline{Isomorphism invariance}. By assumption, the centre square in the diagram
\[
	\begin{tikzcd}[sep=scriptsize]
		A'
			\arrow[r, "\cong"]
			&
		A
			\arrow[r]
			&
		D
			\arrow[r, "\cong"]
			&
		D'
			\\
		C'
			\arrow[u]
			\arrow[r, "\cong" swap]
			&
		C
			\arrow[r]
			\arrow[u]
			&
		B
			\arrow[r, "\cong" swap]
			\arrow[u]
			&
		B'
			\arrow[u]
	\end{tikzcd}
\]
is independent, where the two left-hand isomorphisms are the inverses of the given ones. By basic existence, the left-hand and right-hand squares are independent. The outer rectangle is then independent by transitivity.
\end{proof}

Basic existence implies unitality. Hence every weakly stable independence relation is compositional and, by symmetry, vertically compositional.

\begin{definition}
\label{ind-ws}
Let \(\Ind_{\ws}\) denote the full 2-subcategory of \(\Ind\) whose objects are the objects \((\K, \ind)\) where \(\ind\) is weakly stable.
\end{definition}

%%%%%%%%%%%%%%%%%%%%%%%%%%%%%%%%%%%%%%%%
\subsection{Dagger independence}
%%%%%%%%%%%%%%%%%%%%%%%%%%%%%%%%%%%%%%%%
\label{s:dag}

We now turn to the other side of the correspondence: dagger categories.
\begin{definition}
\label{dagger-category}
A \emph{dagger category} is a category equipped with a choice of morphism \(f^\dagger \colon Y \to X\) for each morphism \(f \colon X \to Y\) such that
\[{\id_X}^\dagger = \id_X, \qquad (gf)^\dagger = f^\dagger g^\dagger, \qquad\text{and}\qquad f^{\dagger\dagger} = f.\]
\end{definition}

The conditions on the operation \(f \mapsto f^\dagger\) are equivalent to it defining an involutive contravariant endofunctor that is the identity on objects.

\begin{example}
\label{ex:pinj}
Given sets \(X\) and \(Y\), an \emph{injective partial function} \(f \colon X \to Y\) is an injective function to \(Y\) from a distinguished subset \(\supp f\) of \(X\). Sets and injective partial functions form a dagger category \(\ParMono(\Set)\). The composite of morphisms \(f \colon X \to Y\) and \(g \colon Y \to Z\) is the composite of \(g\) with the restriction of \(f\) to the set \(f^{-1}(\supp g)\). The dagger of a morphism \(f\) is given by the inverse of the corestriction of \(f\) to its image.
\end{example}

\begin{example}
\label{ex:running-dagger}
Hilbert spaces (over the complex numbers)\footnote{What follows works \textit{mutatis mutandis} for real Hilbert spaces.} and bounded linear maps form a category \(\Hilb\). The operation that sends a bounded linear map to its adjoint makes \(\Hilb\) into a dagger category. Given Hilbert spaces \(X\) and \(Y\), a \emph{contraction} \(X \to Y\) is a linear map \(f \colon X \to Y\) such that \(\lVert f(x) \rVert \leq \lVert x \rVert\) for all \(x \in X\). Hilbert spaces and contractions form a wide subcategory \(\Con(\Hilb)\) of \(\Hilb\). Since the adjoint of a contraction is a contraction, it is actually a dagger subcategory of \(\Hilb\).
\end{example}

\begin{definition}
\label{isometry}
A morphism $f \colon A \to B$ in a dagger category is called 
\begin{itemize}
	\item an \emph{isometry} if $f^\dagger f = \id_A$,
	\item a \emph{coisometry} if $f f^\dagger = \id_B$,
	\item a \emph{partial isometry} if $f = f f^\dagger f$, and
	\item \emph{unitary} if it is both an isometry and coisometry (or equivalently, it is invertible and $f^{-1} = f^\dagger$).
\end{itemize}
For each dagger category \(\D\), let \(\Isom(\D)\) denote the wide subcategory of isometries of \(\D\).
\end{definition}

The isometries in \(\Hilb\) and \(\Con(\Hilb)\) are precisely the norm-preserving linear maps, so \(\Isom(\Con(\Hilb)) = \Isom(\Hilb)\).

\begin{definition}
A \textit{dagger functor} is a functor between dagger categories that preserves daggers.
A \textit{natural isometry} is a natural transformation between dagger functors whose components are all isometries. Let \(\Dag\) be the 2-category of dagger categories, dagger functors, and natural isometries.
\end{definition}

For each dagger category \(\D\), the dagger induces an independence relation on \(\Isom(\D)\)~\cite[Prop.~3.2]{di_meglio-dagger_categories_relations} whose definition we now recall.

\begin{definition}
\label{dagger-independence}
A commuting square 
\[\begin{tikzcd}[sep=scriptsize, cramped]
	A & D \\
	C & B
	\arrow["u", from=1-1, to=1-2]
	\arrow["f", from=2-1, to=1-1]
	\arrow["g"', from=2-1, to=2-2]
	\arrow["v"', from=2-2, to=1-2]
\end{tikzcd}\]
of isometries in a dagger category \(\D\) is called \textit{dagger independent} if
\[g f^\dagger = v^\dagger u.\]
Let \(\perp\) denote the independence relation on \(\Isom(\D)\) formed by the dagger independent squares. We call \(\perp\) the \textit{dagger independence relation} on \(\Isom(\D)\).
\end{definition}

\begin{example}
\label{ex:hilb-dagger-independence}
Given a closed subspace \(C\) of a Hilbert space \(B\), write \(B \ominus C\) for its orthogonal complement in \(B\). Consider a commuting square
\[\begin{tikzcd}[sep=small]
	A & D \\
	C & B
	\arrow[from=1-1, to=1-2]
	\arrow[from=2-1, to=1-1]
	\arrow[from=2-1, to=2-2]
	\arrow[from=2-2, to=1-2]
\end{tikzcd}\]
of isometries in \(\Hilb\). As in the earlier examples, its corners are regarded as closed subspaces of \(D\). The square is dagger independent if and only if \(A\) is orthogonal to \(B \ominus C\) inside \(D\). This is shown for matrices in~\cite[Ex.~3.7]{di_meglio-dagger_categories_relations}, and the same argument applies to Hilbert spaces.
\end{example}

Dagger independence relations and weakly stable independence relations have many properties in common.

\begin{theorem}
\label{dagger-independence-basic-properties}
Dagger independence relations are symmetric, transitive, and invariant, and satisfy basic existence.
\end{theorem}

By \cref{l:monotonic-isomorphism}, it follows that dagger independence relations are also monotonic and isomorphism invariant. While some of these properties of dagger independence relations are already known~\cite[Prop.~3.2]{di_meglio-dagger_categories_relations}, we will, for the sake of completeness, still verify all of the ones listed in the theorem statement above.

\begin{proof}
\underline{Invariance}. Consider a commuting diagram of isometries
\[\begin{tikzcd}[sep=scriptsize]
	&& {D'} \\
	A & D & \\
	C & B &
	\arrow["{u'}", curve={height=-12pt}, from=2-1, to=1-3]
	\arrow["u"', from=2-1, to=2-2]
	\arrow["d"', from=2-2, to=1-3]
	\arrow["f", from=3-1, to=2-1]
	\arrow["g"', from=3-1, to=3-2]
	\arrow["v", from=3-2, to=2-2]
	\arrow["{v'}"', curve={height=12pt}, from=3-2, to=1-3]
\end{tikzcd}\]
Then
\[{v'}^\dagger u' = (dv)^\dagger du = v^\dagger d^\dagger d u = v^\dagger u,\]
so $v^\dagger u = g f^\dagger$ if and only if ${v'}^\dagger u' = g f^\dagger$.

\underline{Transitivity}. If the left-hand and right-hand squares in a diagram
\[\begin{tikzcd}[sep=scriptsize]
	A & D & F \\
	C & B & E
	\arrow["u", from=1-1, to=1-2]
	\arrow["w", from=1-2, to=1-3]
	\arrow["f", from=2-1, to=1-1]
	\arrow["g"', from=2-1, to=2-2]
	\arrow["v"', from=2-2, to=1-2]
	\arrow["h"', from=2-2, to=2-3]
	\arrow["t"', from=2-3, to=1-3]
\end{tikzcd}\]
of isometries are dagger independent, then $t^\dagger w u = h v^\dagger u = h g f^\dagger$, so the outer rectangle is dagger independent.

\underline{Symmetry}. If a commuting square
\[\begin{tikzcd}[sep=scriptsize]
	A & D \\
	C & B
	\arrow["u", from=1-1, to=1-2]
	\arrow["f", from=2-1, to=1-1]
	\arrow["g"', from=2-1, to=2-2]
	\arrow["v"', from=2-2, to=1-2]
\end{tikzcd}\]
of isometries is dagger independent, then $f g^\dagger = (g f^\dagger)^\dagger = (v^\dagger u)^\dagger = u^\dagger v$, so its reflection along its diagonal is also dagger independent.

\underline{Basic existence}. Consider a commuting square of isometries as in the proof of symmetry, where $g$ is an isomorphism. Then $g$ is unitary, and \[v^\dagger u = g g^\dagger v^\dagger u = g (v g)^\dagger u = g (u f)^\dagger u = g f^\dagger u^\dagger u = g f^\dagger,\] so the square is dagger independent. The case where $f$ is an isomorphism follows from symmetry.
\end{proof}

The existence and uniqueness properties are conspicuously absent from \cref{dagger-independence-basic-properties}. They do not hold in general.

\begin{example}
Consider the full subcategory of \(\Hilb\) on the objects whose dimension is at most some fixed positive integer \(n\). With the dagger it inherits from \(\Hilb\), dagger independence does not satisfy existence. Indeed, an independent amalgam of the unique isometry \(0 \to \CC^n\) with itself would necessarily have dimension at least \(2n\).
\end{example}

When dagger independence does actually satisfy existence and uniqueness, it is weakly stable. In particular, dagger independence for \(\ParMono(\Set)\), \(\Hilb\), and \(\Con(\Hilb)\) is weakly stable (see \cref{ex:bounded-hilb,ex:counits}).

\cref{dagger-independence-basic-properties} implies that dagger independence is compositional.

\begin{definition}
\label{isom-functor-definition}
Let \(\Isom \colon \Dag \to \Ind\) denote the 2-functor that sends each dagger category \(\D\) to the pair \((\Isom(\D), \perp)\), each dagger functor to its restriction, and each natural isometry to the natural transformation with the same components.
\end{definition}

This 2-functor is well defined for the same reasons as the dual 2-functor of~\cite[Prop.~3.2 and Lem.~4.10]{di_meglio-dagger_categories_relations}.

%%%%%%%%%%%%%%%%%%%%%%%%%%%%%%%%%%%%%%%%
%%%%%%%%%%%%%%%%%%%%%%%%%%%%%%%%%%%%%%%%
\section{The relative 2-adjunction}
\label{s:ind-to-dag}
%%%%%%%%%%%%%%%%%%%%%%%%%%%%%%%%%%%%%%%%
%%%%%%%%%%%%%%%%%%%%%%%%%%%%%%%%%%%%%%%%

This section constructs a relative left 2-adjoint of the 2-functor \(\Isom\), generalising a similar 2-adjoint 2-equivalence in prior work~\cite{di_meglio-dagger_categories_relations}. In the prior work, the left 2-adjoint produced dagger categories of co-relations, there represented by jointly epic cospans. The model-theoretic notion of \textit{Galois type}~\cite[Sec.~3]{kamsma-kim_pillay_theorem_abstract_elementary_categories}, which we recall in \cref{s:galois-types}, is an alternative encoding of co-relations that supports composition under weaker assumptions on the ambient independence category. In particular, for each weakly stable independence relation, the Galois types form a dagger category; see \cref{s:gtp-category} for the construction and \cref{s:rel-adj} for its universal property. Under the stronger hypotheses of the prior work, the two representations of co-relations yield equivalent dagger categories; see \cref{jointly-epic-vs-galois-types}.

%%%%%%%%%%%%%%%%%%%%%%%%%%%%%%%%%%%%%%%%
\subsection{Galois types}
\label{s:galois-types}
%%%%%%%%%%%%%%%%%%%%%%%%%%%%%%%%%%%%%%%%

Galois types are motivated by model-theoretic types. The \emph{type} of a tuple of elements of a model is the set of all formulas that the tuple satisfies. For a complete first-order theory, types can be described without mentioning formulas: a tuple \(a\) in a model \(M\) and a tuple \(a'\) in a model \(M'\) have the same type if and only if there are elementary embeddings of \(M\) and \(M'\) into a common model that identify \(a\) with \(a'\). Galois types take this description as the definition, which makes sense even when no formulas are available. In a category, the role of a tuple in a model is played by a morphism into an object, where the domain can be thought of as the indexing set of the tuple.

\begin{definition}
\label{galois-similar}
Define the binary relation \(\sim_{\gtp}\) on the class of cospans in a category as follows: cospans \((a_1, b_1) \colon (A, B) \to C_1\) and \((a_2, b_2) \colon (A, B) \to C_2\) are related if 
there is a cospan $(f_1, f_2) \colon (C_1, C_2) \to D$ such that the diagram
% https://q.uiver.app/#q=WzAsNSxbMCwyLCJBIl0sWzEsMSwiQ18xIl0sWzMsMSwiQ18yIl0sWzIsMCwiRCJdLFs0LDIsIkIiXSxbMCwxLCJhXzEiXSxbMCwyLCJhXzIiLDJdLFs0LDEsImJfMSJdLFs0LDIsImJfMiIsMl0sWzIsMywiZl8yIiwyLHsic3R5bGUiOnsiYm9keSI6eyJuYW1lIjoiZGFzaGVkIn19fV0sWzEsMywiZl8xIiwwLHsic3R5bGUiOnsiYm9keSI6eyJuYW1lIjoiZGFzaGVkIn19fV1d
\[\begin{tikzcd}[sep=small]
	&& D && \\
	& {C_1} && {C_2} \\
	A &&&& B
	\arrow["{f_1}", from=2-2, to=1-3]
	\arrow["{f_2}"', from=2-4, to=1-3]
	\arrow["{a_1}", from=3-1, to=2-2]
	\arrow["{a_2}"{swap, near start}, from=3-1, to=2-4]
	\arrow["{b_1}" near start, crossing over, from=3-5, to=2-2]
	\arrow["{b_2}"', from=3-5, to=2-4]
\end{tikzcd}\]
commutes.
\end{definition}

A category has the \emph{amalgamation property} if every span in it has an amalgam. This name comes from model theory. In category theory, this property is also called \emph{confluence}~\cite[Def.~3.4]{simpson-equivalence_conditional_independence_atomic_sheaf_logic} and the \emph{left Ore condition}~\cite[A2.1.11(h)]{johnstone-sketches_elephant}. The following result is well known; the proof is included because it is instructive.

\begin{lemma}
\label{ap-iff-galois-type-equivalence-relation}
The relation $\sim_{\gtp}$ is an equivalence relation if and only if the ambient category has the amalgamation property.
\end{lemma}

\begin{proof}
For the \textit{if} direction, clearly $\sim_{\gtp}$ is reflexive and symmetric. To prove transitivity, suppose that $(a_1, b_1) \sim_{\gtp} (a_2, b_2)$ and $(a_2, b_2) \sim_{\gtp} (a_3, b_3)$. Construct the commutative diagram
\[\begin{tikzcd}[sep=small, crossing over clearance=0.6ex]
	&& E && \\
	& D && {D'} \\
	{C_1} && {C_2} && {C_3} \\
	A &&&& B
	\arrow[dotted, from=2-2, to=1-3]
	\arrow[dotted, from=2-4, to=1-3]
	\arrow[dashed, from=3-1, to=2-2]
	\arrow[dashed, from=3-3, to=2-2]
	\arrow[dashed, from=3-3, to=2-4]
	\arrow[dashed, from=3-5, to=2-4]
	\arrow["{a_1}", from=4-1, to=3-1]
	\arrow["{a_2}"{pos=0.3}, from=4-1, to=3-3]
	\arrow["{a_3}"{swap, pos=0.3}, from=4-1, to=3-5]
	\arrow["{b_1}"{pos=0.3}, crossing over, from=4-5, to=3-1]
	\arrow["{b_2}"{swap, pos=0.3}, crossing over, from=4-5, to=3-3]
	\arrow["{b_3}"{swap}, from=4-5, to=3-5]
\end{tikzcd}\]
as follows: first use the definition of $\sim_{\gtp}$ to construct the dashed arrows, then use the amalgamation property to construct the dotted arrows. The cospan $(C_1, C_3) \to E$ witnesses the relation $(a_1, b_1) \sim_{\gtp} (a_3, b_3)$.

For the \textit{only if} direction, consider a span $(a, b) \colon C \to (A, B)$. Since $(a, a) \sim_{\gtp} (\id_C, \id_C)$ and $(\id_C, \id_C) \sim_{\gtp} (b, b)$, transitivity of $\sim_{\gtp}$ yields $(a, a) \sim_{\gtp} (b, b)$. Every witness of this relation is an amalgam of $(a, b)$.
\end{proof}

\begin{definition}
\label{galois-type}
For each cospan $(a, b)$ in a category with the amalgamation property, let $\gtp(a, b)$ denote the equivalence class of $(a, b)$ with respect to $\sim_{\gtp}$; the class $\gtp(a, b)$ is called the \emph{Galois type} of $(a, b)$.
\end{definition}

\begin{remark}
\label{galois-local-smallness}
Let $\K$ be a category with the amalgamation property. The Galois types of cospans from a fixed object $A$ to a fixed object $B$ in $\K$ may form a proper class. We call $\K$ \emph{locally Galois-small} if, for all objects $A$ and $B$, the cospans from $A$ to $B$ admit a set of representatives of their Galois types. If $\K$ is small then it is locally Galois small. More interestingly, if $\K$ is accessible then it is locally Galois-small (adapt~\cite[Prop.~4.6]{kamsma-kim_pillay_theorem_abstract_elementary_categories}).
\end{remark}

\begin{remark}
\label{galois-invariance-equivalence}
In the literature, invariance and uniqueness are often stated in terms of Galois types~\cite{lieberman-forking_independence_categorical_point_view}. An independence relation is invariant if and only if, for each span, an amalgam of the span is independent whenever it is related by \(\sim_{\gtp}\) to an independent amalgam of the same span. It satisfies uniqueness if and only if every two independent amalgams of the same span are related by \(\sim_{\gtp}\). In the presence of the amalgamation property, this says that all independent amalgams of the span have the same Galois type.
\end{remark}

%%%%%%%%%%%%%%%%%%%%%%%%%%%%%%%%%%%%%%%%
\subsection{The category of Galois types}
\label{s:gtp-category}
%%%%%%%%%%%%%%%%%%%%%%%%%%%%%%%%%%%%%%%%

We now show that each weakly stable independence relation on a category induces a composition operation on the Galois types in the category, thus making them into the morphisms of a dagger category. This dagger category should be thought of as the dagger category of \textit{co-relations} in the original category (with respect to the independence relation).

\begin{definition}
\label{galois-type-category}
For each object \((\K, \ind)\) of \(\Ind_{\ws}\), let \(\Gtp(\K, \ind)\) be the dagger category whose
	\begin{itemize}
		\item objects are objects of \(\K\),
		\item morphisms \(X \to Y\) are Galois types of cospans in \(\K\) from \(X\) to \(Y\),
		\item identity morphisms are given by
		\[
			\id_X = \gtp(\id_X, \id_X)
		\]
		for each object \(X\) of \(\K\),
		\item dagger is given by
		\[
			\gtp(a_1, a_2)^\dagger = \gtp(a_2, a_1)
		\]
		for each cospan \((a_1, a_2)\) in \(\K\); and
		\item composition is defined by
		\[
			\gtp(b_1, b_2) \circ \gtp(a_1, a_2) = \gtp(s_1 a_1, s_2 b_2),
		\]
		for all cospans \((a_1, a_2) \colon (X, Y) \to A\) and \((b_1, b_2) \colon (Y, Z) \to B\) in \(\K\), where \((s_1, s_2) \colon (A, B) \to S\) is an \(\ind\)-independent amalgam of \((a_2, b_1)\), as depicted in \cref{f:gal-comp}.
\begin{diagram}
	\centering
	\begin{tikzcd}[sep=small]
		&& S && \\
		& A && B \\
		X && Y && Z
		\arrow["{s_1}", from=2-2, to=1-3]
		\arrow["{s_2}"', from=2-4, to=1-3]
		\arrow["{a_1}", from=3-1, to=2-2]
		\arrow["\ind"{description}, draw=none, from=3-3, to=1-3]
		\arrow["{a_2}", from=3-3, to=2-2]
		\arrow["{b_1}"', from=3-3, to=2-4]
		\arrow["{b_2}"', from=3-5, to=2-4]
	\end{tikzcd}
	\caption{}
	\label{f:gal-comp}
\end{diagram}
\end{itemize}
\end{definition}

\begin{proposition}
\label{galois-type-category-well-defined}
For each object \((\K, \ind)\) of \(\Ind_{\ws}\), the dagger category \(\Gtp(\K, \ind)\) is well defined.
\end{proposition}

\begin{proof}
The existence property gives the amalgamation property for $\K$, so $\sim_{\gtp}$ is an equivalence relation by \cref{ap-iff-galois-type-equivalence-relation}. Thus the Galois types in the definition are well defined, and independent amalgams for the definition of composition exist.

We first verify that composition is well defined. Consider cospans
\[
    (a_1, a_2) \colon (X, Y) \to A
    \qquad\text{and}\qquad
    (b_1, b_2) \colon (Y, Z) \to B,
\]
and morphisms $f \colon A \to A'$ and $g \colon B \to B'$. Let $(s_1, s_2) \colon (A, B) \to S$ and $(s'_1, s'_2) \colon (A', B') \to S'$ be \(\ind\)-independent amalgams of $(a_2, b_1)$ and $(f a_2, g b_1)$, respectively. The cospan \((s'_1 f, s'_2 g)\) is also an independent amalgam of \((a_2, b_1)\), by monotonicity and symmetry. Uniqueness thus supplies a cospan $(h, h') \colon (S, S') \to S''$ such that the diagram
\[\begin{tikzcd}[sep=scriptsize]
	&& {S'} && \\[0.3em]
	&& {S''} && \\[-0.3em]
	{A'} && S && {B'} \\
	& A && B \\
	X && Y && Z
	\arrow["{h'}", from=1-3, to=2-3]
	\arrow["{s'_1}", from=3-1, to=1-3]
	\arrow["h"', from=3-3, to=2-3]
	\arrow["{s'_2}"', from=3-5, to=1-3]
	\arrow["f", from=4-2, to=3-1]
	\arrow["{s_1}", from=4-2, to=3-3]
	\arrow["{s_2}"', from=4-4, to=3-3]
	\arrow["g"', from=4-4, to=3-5]
	\arrow["{a_1}", from=5-1, to=4-2]
	\arrow["{a_2}", from=5-3, to=4-2]
	\arrow["{b_1}"', from=5-3, to=4-4]
	\arrow["{b_2}"', from=5-5, to=4-4]
\end{tikzcd}\]
commutes. In particular,
\[
    h s_1 = h' s'_1 f
    \qquad\text{and}\qquad
    h s_2 = h' s'_2 g.
\]
It follows that
\begin{align*}
\gtp(s_1 a_1, s_2 b_2)
&= \gtp(h s_1 a_1, h s_2 b_2) \\
&= \gtp(h' s'_1 f a_1, h' s'_2 g b_2) \\
&= \gtp(s'_1 f a_1, s'_2 g b_2).
\end{align*}
Hence composition is well defined.

For the dagger, consider cospans
\[
    (a_1, a_2) \colon (X, Y) \to A
    \qquad\text{and}\qquad
    (a'_1, a'_2) \colon (X, Y) \to A'
\]
that have the same Galois type. Then there is a cospan $(f, f') \colon (A, A') \to A''$ such that $f a_1 = f' a'_1$ and $f a_2 = f' a'_2$. The same cospan witnesses $\gtp(a_2, a_1) = \gtp(a'_2, a'_1)$. Thus the dagger is well defined.

Next, we verify that composition is unital and associative. Given a cospan $(a_1, a_2) \colon (X, Y) \to A$, the square in the diagram
% https://q.uiver.app/#q=WzAsNixbMiwyLCJYIl0sWzQsMiwiWSJdLFswLDIsIlgiXSxbMSwxLCJYIl0sWzMsMSwiQSJdLFsyLDAsIkEiXSxbMiwzLCJcXGVxdWFscyJdLFswLDMsIlxcZXF1YWxzIiwyXSxbMCw0LCJhXzEiXSxbMSw0LCJhXzIiLDJdLFszLDUsImFfMSJdLFs0LDUsIlxcZXF1YWxzIiwyXSxbMCw1LCJcXGluZCIsMSx7InN0eWxlIjp7ImJvZHkiOnsibmFtZSI6Im5vbmUifSwiaGVhZCI6eyJuYW1lIjoibm9uZSJ9fX1dXQ==
\[\begin{tikzcd}[sep=small]
	&& A && \\
	& X && A \\
	X && X && Y
	\arrow["{a_1}", from=2-2, to=1-3]
	\arrow[equal, from=2-4, to=1-3]
	\arrow[equal, from=3-1, to=2-2]
	\arrow["\ind"{description}, draw=none, from=3-3, to=1-3]
	\arrow[equal, from=3-3, to=2-2]
	\arrow["{a_1}", from=3-3, to=2-4]
	\arrow["{a_2}"', from=3-5, to=2-4]
\end{tikzcd}\]
is independent by basic existence, so
\[\gtp(a_1, a_2) \circ \gtp(\id_X, \id_X) = \gtp(a_1, a_2).\]
Similarly, using the independent amalgam $(\id_A, a_2)$ of the span $(a_2, \id_Y)$ gives
\[\gtp(\id_Y, \id_Y) \circ \gtp(a_1, a_2) = \gtp(a_1, a_2).\]

For associativity, let
\[
    (a_1, a_2) \colon (X, Y) \to A, \quad
    (b_1, b_2) \colon (Y, Z) \to B, \quad\text{and}\quad
    (c_1, c_2) \colon (Z, W) \to C
\]
be cospans in \(\K\). First take independent amalgams
\[
    (s_1, s_2) \colon (A, B) \to S
    \qquad\text{and}\qquad
    (t_1, t_2) \colon (B, C) \to T
\]
of $(a_2, b_1)$ and $(b_2, c_1)$, respectively, and then an independent amalgam $(u_1, u_2) \colon (S, T) \to U$ of $(s_2, t_1)$, as in \cref{d:gal-associativity}.
% https://q.uiver.app/#q=WzAsMTAsWzAsMywiWCJdLFsyLDMsIlkiXSxbNCwzLCJaIl0sWzYsMywiVyJdLFsxLDIsIkEiXSxbMywyLCJCIl0sWzUsMiwiQyJdLFsyLDEsIlMiXSxbNCwxLCJUIl0sWzMsMCwiVSJdLFswLDQsImFfMSJdLFsxLDQsImFfMiJdLFsxLDUsImJfMSIsMl0sWzIsNSwiYl8yIl0sWzIsNiwiY18xIiwyXSxbMyw2LCJjXzIiLDJdLFs0LDcsInNfMSIsMCx7InN0eWxlIjp7ImJvZHkiOnsibmFtZSI6ImRhc2hlZCJ9fX1dLFs1LDcsInNfMiIsMSx7InN0eWxlIjp7ImJvZHkiOnsibmFtZSI6ImRhc2hlZCJ9fX1dLFs1LDgsInRfMSIsMSx7InN0eWxlIjp7ImJvZHkiOnsibmFtZSI6ImRhc2hlZCJ9fX1dLFs2LDgsInRfMiIsMix7InN0eWxlIjp7ImJvZHkiOnsibmFtZSI6ImRhc2hlZCJ9fX1dLFs3LDksInVfMSJdLFs4LDksInVfMiIsMl0sWzEsNywiXFxpbmQiLDEseyJzdHlsZSI6eyJib2R5Ijp7Im5hbWUiOiJub25lIn0sImhlYWQiOnsibmFtZSI6Im5vbmUifX19XSxbMiw4LCJcXGluZCIsMSx7InN0eWxlIjp7ImJvZHkiOnsibmFtZSI6Im5vbmUifSwiaGVhZCI6eyJuYW1lIjoibm9uZSJ9fX1dLFs1LDksIlxcaW5kIiwxLHsic3R5bGUiOnsiYm9keSI6eyJuYW1lIjoibm9uZSJ9LCJoZWFkIjp7Im5hbWUiOiJub25lIn19fV1d
\begin{diagram}
\centering
\begin{tikzcd}[sep=small]
	&&& U &&& \\
	&& S && T \\
	& A && B && C \\
	X && Y && Z && W
	\arrow["{u_1}", from=2-3, to=1-4]
	\arrow["{u_2}"', from=2-5, to=1-4]
	\arrow["{s_1}", from=3-2, to=2-3]
	\arrow["\ind"{description}, draw=none, from=3-4, to=1-4]
	\arrow["{s_2}" near start, from=3-4, to=2-3]
	\arrow["{t_1}"{swap, near start, inner sep={0.2ex}}, from=3-4, to=2-5]
	\arrow["{t_2}"', from=3-6, to=2-5]
	\arrow["{a_1}", from=4-1, to=3-2]
	\arrow["\ind"{description}, draw=none, from=4-3, to=2-3]
	\arrow["{a_2}", from=4-3, to=3-2]
	\arrow["{b_1}"', from=4-3, to=3-4]
	\arrow["\ind"{description}, draw=none, from=4-5, to=2-5]
	\arrow["{b_2}", from=4-5, to=3-4]
	\arrow["{c_1}"', from=4-5, to=3-6]
	\arrow["{c_2}"', from=4-7, to=3-6]
\end{tikzcd}
\caption{}
\label{d:gal-associativity}
\end{diagram}
The squares
% https://q.uiver.app/#q=WzAsOCxbMCwxLCJZIl0sWzAsMCwiQSJdLFsyLDAsIlUiXSxbMiwxLCJUIl0sWzUsMSwiWiJdLFs1LDAsIkMiXSxbNywxLCJTIl0sWzcsMCwiVSJdLFswLDMsInRfMSBiXzEiLDJdLFswLDEsImFfMiJdLFsxLDIsInVfMSBzXzEiXSxbMywyLCJ1XzIiLDJdLFswLDIsIlxcaW5kIiwxLHsic3R5bGUiOnsiYm9keSI6eyJuYW1lIjoibm9uZSJ9LCJoZWFkIjp7Im5hbWUiOiJub25lIn19fV0sWzQsNSwiY18xIl0sWzQsNiwic18yIGJfMiIsMl0sWzUsNywidV8yIHRfMiJdLFs2LDcsInVfMSIsMl0sWzQsNywiXFxpbmQiLDEseyJzdHlsZSI6eyJib2R5Ijp7Im5hbWUiOiJub25lIn0sImhlYWQiOnsibmFtZSI6Im5vbmUifX19XV0=
\[\begin{tikzcd}[sep=scriptsize]
	A && U \\
	Y && T
	\arrow["{u_1 s_1}", from=1-1, to=1-3]
	\arrow["{a_2}", from=2-1, to=1-1]
	\arrow["\ind"{description}, draw=none, from=2-1, to=1-3]
	\arrow["{t_1 b_1}"', from=2-1, to=2-3]
	\arrow["{u_2}"', from=2-3, to=1-3]
\end{tikzcd}
\qquad\text{and}\qquad
\begin{tikzcd}[sep=scriptsize]
	C && U \\
	Z && S
	\arrow["{u_2 t_2}", from=1-1, to=1-3]
	\arrow["{c_1}", from=2-1, to=1-1]
	\arrow["\ind"{description}, draw=none, from=2-1, to=1-3]
	\arrow["{s_2 b_2}"', from=2-1, to=2-3]
	\arrow["{u_1}"', from=2-3, to=1-3]
\end{tikzcd}\]
are independent by transitivity (and symmetry) of \(\ind\). Hence
\begin{align*}
&\big(\gtp(c_1, c_2) \circ \gtp(b_1, b_2)\big) \circ \gtp(a_1, a_2) \\
&\qquad = \gtp(t_1 b_1, t_2 c_2) \circ \gtp(a_1, a_2) \\
&\qquad = \gtp(u_1 s_1 a_1, u_2 t_2 c_2) \\
&\qquad = \gtp(c_1, c_2) \circ \gtp(s_1 a_1, s_2 b_2) \\
&\qquad = \gtp(c_1, c_2) \circ \big(\gtp(b_1, b_2) \circ \gtp(a_1, a_2)\big).
\end{align*}

The dagger fixes objects and identities, and applying it twice returns the original Galois type. In the notation of \cref{f:gal-comp}, symmetry makes $(s_2, s_1)$ an independent amalgam of $(b_1, a_2)$, so
\begin{align*}
\big(\gtp(b_1, b_2) \circ \gtp(a_1, a_2)\big)^\dagger
&= \gtp(s_2 b_2, s_1 a_1) \\
&= \gtp(a_2, a_1) \circ \gtp(b_2, b_1) \\
&= \gtp(a_1, a_2)^\dagger \circ \gtp(b_1, b_2)^\dagger.
\end{align*}
Thus we have constructed a dagger category $\Gtp(\K, \ind)$.
\end{proof}

\begin{remark}
The dagger category $\Gtp(\K, \ind)$
is locally small if and only if the category $\K$ is locally Galois-small (\cref{galois-local-smallness}).
\end{remark}

\begin{example}
\label{ex:gtp-set-mono}
Recall from \cref{ex:running-sets} that the pullback squares in the category \(\Mono(\Set)\) form an independence relation \(\ind\). The dagger category \(\Gtp(\Mono(\Set), \ind)\) is canonically isomorphic to \(\ParMono(\Set)\). In particular, the isomorphism is the identity on objects, and it sends the Galois type of a cospan \((a, b) \colon (X, Y) \to A\) to the injective partial function that sends each element \(x\) in its support \(a^{-1}(\im b)\) to the unique element \(y \in Y\) such that \(b(y) = a(x)\).
\end{example}

\begin{example}
\label{different-compositions}
In \cref{ex:running-graphs}, we saw that the category \(\RegMono(\Graph)\) has two different weakly stable independence relations, \(\ind\) and \(\ind'\). The dagger categories
\[\Gtp(\RegMono(\Graph), \ind) \qquad\text{and}\qquad \Gtp(\RegMono(\Graph), \ind\nolimits')\]
have the same objects, morphisms, and dagger, but their composition operations \(\circ\) and \(\circ'\) are different. To see this, write \(K_n\) for the complete graph on \(n\) vertices, and \(\overline{K_n}\) for its complement, the graph on \(n\) vertices with no edges. Each vertex of a graph \(G\) corresponds to a graph embedding \(K_1 \to G\), and will be identified with it. Let \(a\) and \(b\) be the two vertices of \(\overline{K_2}\), and let \(a'\) and \(b'\) be the two vertices of \(K_2\). Let \(h \colon K_0 \to K_1\) be the unique graph embedding from the graph with no vertices. The cospans \((a, b)\) and \((a', b')\) are both amalgams of \((h, h)\). The first is \(\ind\)-independent and the second is \(\ind'\)-independent, so the morphism \(r = \gtp(h, \id_{K_1})\) from \(K_0\) to \(K_1\) satisfies
\[
	r \circ r^\dagger = \gtp(a, b)
	\qquad\text{and}\qquad
	r \mathbin{\circ'} r^\dagger = \gtp(a', b').
\]
These two Galois types are distinct. Indeed, suppose that there were a cospan \((k, k') \colon (\overline{K_2}, K_2) \to E\) with \(ka = k'a'\) and \(kb = k'b'\). The vertices \(ka\) and \(kb\) of \(E\) would be non-adjacent because \(k\) is an embedding, whereas \(k'a'\) and \(k'b'\) would be adjacent because \(k'\) is one.
\end{example}

Next, we define the components of the unit of the relative 2-adjunction.

\begin{definition}
\label{eta-definition}
For each object \((\K, \ind)\) of \(\Ind_{\ws}\), let
\[
    \Theta_{(\K, \ind)} \colon \K \to \Isom(\Gtp(\K, \ind))
\]
be the identity-on-objects functor defined by
\[
    \Theta_{(\K, \ind)}(f) = \gtp(f, \id_Y)
\]
for each morphism \(f \colon X \to Y\) in \(\K\).
\end{definition}

We will omit the subscript of $\Theta_{(\K, \ind)}$ when it is clear from context.

\begin{proposition}
\label{eta-reflects-independence}
For each object \((\K, \ind)\) of \(\Ind_{\ws}\),
\begin{enumerate}[(i)]
\item\label{eta-reflects-independence:factorisation} \(\Theta(b)^\dagger \circ \Theta(a) = \gtp(a, b)\) for each cospan $(a, b) \colon (A, B) \to C$ in $\K$;
\item\label{eta-reflects-independence:well-defined} \(\Theta_{(\K, \ind)}\) is well defined; and
\item\label{eta-reflects-independence:independence} \(\Theta_{(\K, \ind)}\) preserves and reflects independence of commuting squares.
\end{enumerate}
\end{proposition}

\begin{proof}
\underline{\ref{eta-reflects-independence:factorisation}}. Basic existence makes the square in the diagram
% https://q.uiver.app/#q=WzAsNixbMCwyLCJBIl0sWzEsMSwiQyJdLFsyLDIsIkMiXSxbMywxLCJDIl0sWzQsMiwiQiJdLFsyLDAsIkMiXSxbMCwxLCJhIl0sWzQsMywiYiIsMl0sWzIsMywiIiwwLHsibGV2ZWwiOjIsInN0eWxlIjp7ImhlYWQiOnsibmFtZSI6Im5vbmUifX19XSxbMiwxLCIiLDIseyJsZXZlbCI6Miwic3R5bGUiOnsiaGVhZCI6eyJuYW1lIjoibm9uZSJ9fX1dLFsxLDUsIiIsMix7ImxldmVsIjoyLCJzdHlsZSI6eyJoZWFkIjp7Im5hbWUiOiJub25lIn19fV0sWzMsNSwiIiwyLHsibGV2ZWwiOjIsInN0eWxlIjp7ImhlYWQiOnsibmFtZSI6Im5vbmUifX19XSxbMiw1LCJcXGluZCIsMSx7InN0eWxlIjp7ImJvZHkiOnsibmFtZSI6Im5vbmUifSwiaGVhZCI6eyJuYW1lIjoibm9uZSJ9fX1dXQ==
\[\begin{tikzcd}[sep=small]
	&& C && \\
	& C && C \\
	A && C && B
	\arrow[equals, from=2-2, to=1-3]
	\arrow[equals, from=2-4, to=1-3]
	\arrow["a", from=3-1, to=2-2]
	\arrow["\ind"{description}, draw=none, from=3-3, to=1-3]
	\arrow[equals, from=3-3, to=2-2]
	\arrow[equals, from=3-3, to=2-4]
	\arrow["b"', from=3-5, to=2-4]
\end{tikzcd}\]
independent. Computing the composite using this square gives
\[
\Theta(b)^\dagger \circ \Theta(a)
= \gtp(\id_C, b) \circ \gtp(a, \id_C)
= \gtp(a, b).
\]

\underline{\ref{eta-reflects-independence:well-defined}}. First, $\Theta$ takes values in $\Isom(\Gtp(\K, \ind))$. Indeed, by~\ref{eta-reflects-independence:factorisation},
\[
\Theta(a)^\dagger \circ \Theta(a)
= \gtp(a, a)
= \gtp(\id_A, \id_A)
= \id_A
\]
for each morphism $a \colon A \to B$; the cospan $(\id_B, a)$ witnesses the equality of Galois types.

To check functoriality, consider morphisms \(a \colon A \to B\) and \(b \colon B \to C\). The square in the diagram
% https://q.uiver.app/#q=WzAsNixbMCwyLCJBIl0sWzEsMSwiQiJdLFsyLDIsIkIiXSxbMywxLCJDIl0sWzQsMiwiQyJdLFsyLDAsIkMiXSxbMyw1LCIiLDAseyJsZXZlbCI6Miwic3R5bGUiOnsiaGVhZCI6eyJuYW1lIjoibm9uZSJ9fX1dLFs0LDMsIiIsMCx7ImxldmVsIjoyLCJzdHlsZSI6eyJoZWFkIjp7Im5hbWUiOiJub25lIn19fV0sWzIsMSwiIiwwLHsibGV2ZWwiOjIsInN0eWxlIjp7ImhlYWQiOnsibmFtZSI6Im5vbmUifX19XSxbMCwxLCJhIl0sWzIsMywiYiIsMl0sWzEsNSwiYiJdLFsyLDUsIlxcaW5kIiwxLHsic3R5bGUiOnsiYm9keSI6eyJuYW1lIjoibm9uZSJ9LCJoZWFkIjp7Im5hbWUiOiJub25lIn19fV1d
\[\begin{tikzcd}[sep=small]
	&& C && \\
	& B && C \\
	A && B && C
	\arrow["b", from=2-2, to=1-3]
	\arrow[equals, from=2-4, to=1-3]
	\arrow["a", from=3-1, to=2-2]
	\arrow["\ind"{description}, draw=none, from=3-3, to=1-3]
	\arrow[equals, from=3-3, to=2-2]
	\arrow["b"', from=3-3, to=2-4]
	\arrow[equals, from=3-5, to=2-4]
\end{tikzcd}\]
is independent by basic existence. Consequently,
\[
\Theta(b) \circ \Theta(a)
= \gtp(b, \id_C) \circ \gtp(a, \id_B)
= \gtp(ba, \id_C)
= \Theta(ba).
\]
Identity morphisms are preserved by definition.

\underline{\ref{eta-reflects-independence:independence}}.
First, the image of an independent square
% https://q.uiver.app/#q=WzAsNCxbMCwwLCJBIl0sWzAsMSwiQyJdLFsxLDEsIkIiXSxbMSwwLCJEIl0sWzEsMCwiZiJdLFsxLDIsImciLDJdLFswLDMsInUiXSxbMiwzLCJ2IiwyXSxbMSwzLCJcXGluZCIsMSx7InN0eWxlIjp7ImJvZHkiOnsibmFtZSI6Im5vbmUifSwiaGVhZCI6eyJuYW1lIjoibm9uZSJ9fX1dXQ==
\[\begin{tikzcd}[sep=scriptsize]
	A & D \\
	C & B
	\arrow["u", from=1-1, to=1-2]
	\arrow["f", from=2-1, to=1-1]
	\arrow["\ind"{description}, draw=none, from=2-1, to=1-2]
	\arrow["g"', from=2-1, to=2-2]
	\arrow["v"', from=2-2, to=1-2]
\end{tikzcd}\]
in \(\K\) under \(\Theta\) is dagger independent. Indeed, by~\ref{eta-reflects-independence:factorisation},
\[
\Theta(g) \circ \Theta(f)^\dagger
= \gtp(g, \id_B) \circ \gtp(\id_A, f)
= \gtp(u, v)
= \Theta(v)^\dagger \circ \Theta(u).
\]

Finally, to show reflection, let \((u, v)\) be an amalgam of a span \((f, g) \colon C \to (A, B)\), and suppose that its image under \(\Theta\) is dagger independent. Choose an independent amalgam $(u', v')$ of $(f, g)$. Then its image under $\Theta$ is also dagger independent, so
\[
\gtp(u', v')
= \Theta(v')^\dagger \circ \Theta(u')
= \Theta(g) \circ \Theta(f)^\dagger
= \Theta(v)^\dagger \circ \Theta(u)
= \gtp(u, v)
\]
by~\ref{eta-reflects-independence:factorisation}. Since the original amalgam has the same Galois type as an independent amalgam of the same span, it is itself independent by invariance of $\ind$ (\cref{galois-invariance-equivalence}).
\end{proof}

\begin{example}
\label{ex:eta-set-mono}
 For each injective function \(f \colon X \to Y\), the isomorphism \(\Gtp(\Mono(\Set), \ind) \cong \ParMono(\Set)\) of \cref{ex:gtp-set-mono} sends \(\Theta(f) = \gtp(f, \id_Y)\) to \(f\). The isometries of \(\ParMono(\Set)\) are precisely the morphisms that are total (defined everywhere), so \(\Theta\) is an isomorphism from \(\Mono(\Set)\) to \(\Isom(\Gtp(\Mono(\Set), \ind))\). Hence, by \cref{eta-reflects-independence}\ref{eta-reflects-independence:independence}, the dagger independent squares in \(\Isom(\ParMono(\Set))\) are precisely the pullback squares (compare~\cite[Exs~2.7 and~3.5]{di_meglio-dagger_categories_relations}).
\end{example}

%%%%%%%%%%%%%%%%%%%%%%%%%%%%%%%%%%%%%%%%
\subsection{The relative 2-adjunction}
\label{s:rel-adj}
%%%%%%%%%%%%%%%%%%%%%%%%%%%%%%%%%%%%%%%%

We will express the universal property of \(\Theta_{(\K, \ind)}\) in terms of the 2-categorical generalisation~\cite[Sec.~1.11]{betti-complete_theories_two_categories} of the well-known concept of a \textit{universal morphism}~\cite[Sec.~III.1]{mac_lane-categories_working_mathematician}.

\begin{definition}
A \textit{2-universal morphism} from an object \(\oneVar{C}\) of a 2-category~\(\twoVar{C}\) to a 2-functor \(\oneVar{R} \colon \twoVar{D} \to \twoVar{C}\) is a pair \((\oneVar{X}, X)\) consisting of an object \(\oneVar{X}\) of \(\twoVar{D}\) and a morphism \(X \colon \oneVar{C} \to \oneVar{R}\oneVar{X}\) such that
\begin{enumerate}[(i)]
	\item for each object \(\oneVar{D}\) of \(\twoVar{D}\) and each morphism \(F \colon \oneVar{C} \to \oneVar{R}\oneVar{D}\), there is a unique morphism \(F^\flat \colon \oneVar{X} \to \oneVar{D}\) such that \(\oneVar{R} F^\flat \circ X = F\), and
	\item for each object \(\oneVar{D}\) of \(\twoVar{D}\), all morphisms \(F, G \colon \oneVar{C} \to \oneVar{R}\oneVar{D}\), and each 2-cell \(\alpha \colon F \Rightarrow G\), there is a unique 2-cell \(\alpha^\flat \colon F^\flat \Rightarrow G^\flat\) such that \(\oneVar{R} \alpha^\flat \circ X = \alpha\), as depicted in \cref{f:2-universal}.
	\begin{diagram}
	\centering
		\begin{tikzcd}[column sep={8em}]
			&
		\oneVar{R}\oneVar{X}
			\arrow[dd, "\oneVar{R}F^\flat" swap, bend right=30]
			\arrow[dd, "\oneVar{R}G^\flat", bend left=30]
			\arrow[dd, transformation={0.5}{180}, "\oneVar{R}\alpha^\flat"]
			\\
		\oneVar{C}
			\arrow[ur, "X"]
			\arrow[dr, "G", bend left=17]
			\arrow[dr, "F" swap, bend right=17]
			\arrow[dr, transformation={0.5}{-115}, "\alpha"{pos=0.3,inner sep={0.5ex}}]
			&
			\\
			&
		\oneVar{R}\oneVar{D}
		\end{tikzcd}
	\caption{}
	\label{f:2-universal}
	\end{diagram}
\end{enumerate}
\end{definition}

\begin{lemma}
\label{galois-type-category-initial}
For each object \((\K, \ind)\) of \(\Ind_{\ws}\), the pair \(\big(\Gtp(\K, \ind), \Theta_{(\K, \ind)}\big)\) is a 2-universal morphism from \((\K, \ind)\), viewed as an object of \(\Ind\), to \(\Isom\).

Explicitly, for each 2-cell \(\alpha \colon F \Rightarrow G \colon (\K, \ind) \to \Isom(\D)\) in \(\Ind\),
\begin{itemize}
	\item the dagger functor \(F^\flat \colon \Gtp(\K, \ind) \to \D\) is defined on objects by
	\[
		F^\flat X = FX
	\]
	and on morphisms by
	\[
		F^\flat(\gtp(a_1, a_2)) = F(a_2)^\dagger \circ F(a_1)
	\]
	for each cospan \((a_1, a_2)\) in \(\K\); and
	\item the natural isometry \(\alpha^\flat \colon F^\flat \Rightarrow G^\flat\) is defined by
	\[
		{\alpha^\flat}_X = \alpha_X
	\]
	for each object \(X\) of \(\K\).
\end{itemize}
\end{lemma}

The dagger functor $F^\flat$ will be the transpose of $F$ under our relative 2-adjunction.

\begin{proof}
For uniqueness of \(F^\flat\), suppose that it is a dagger functor satisfying \(F = \Isom(F^\flat) \circ \Theta\). Since \(\Theta\) is the identity on objects,
\[
	F^\flat(X) = F(X)
\]
for each object \(X\) of \(\K\). By \cref{eta-reflects-independence}\ref{eta-reflects-independence:factorisation},
\begin{align*}
	F^\flat(\gtp(a_1, a_2))
	&= F^\flat\big(\Theta(a_2)^\dagger \circ \Theta(a_1)\big) \\
	&= F^\flat(\Theta(a_2))^\dagger \circ F^\flat(\Theta(a_1)) \\
	&= F(a_2)^\dagger \circ F(a_1)
\end{align*}
for each cospan \((a_1, a_2)\). These equations determine \(F^\flat\).

For existence, define \(F^\flat\) on objects and morphisms by the equations that we just derived. To check that its action on morphisms does not depend on the chosen representatives of the Galois types, it again suffices to show that postcomposing representatives leaves the result unchanged. For each cospan \((a_1, a_2) \colon (X, Y) \to A\) and each morphism \(f \colon A \to A'\) in \(\K\), we have
\[
	F(fa_2)^\dagger \circ F(fa_1)
	= F(a_2)^\dagger \circ F(f)^\dagger \circ F(f) \circ F(a_1)
	= F(a_2)^\dagger \circ F(a_1),
\]
since \(F(f)\) is an isometry. Thus \(F^\flat\) is well defined on Galois types.

Next we verify that this action is functorial. Consider also a cospan
\[
    (b_1, b_2) \colon (Y, Z) \to B
\]
and an \(\ind\)-independent amalgam \((s_1, s_2) \colon (A, B) \to S\) of \((a_2, b_1)\), as in \cref{f:gal-comp}. Preservation of independence by \(F\) gives
\[
	F(b_1) \circ F(a_2)^\dagger = F(s_2)^\dagger \circ F(s_1).
\]
Consequently,
\begin{align*}
	F^\flat\big(\gtp(b_1, b_2) \circ \gtp(a_1, a_2)\big)
	&= F(s_2 b_2)^\dagger \circ F(s_1 a_1) \\
	&= F(b_2)^\dagger \circ F(s_2)^\dagger \circ F(s_1) \circ F(a_1) \\
	&= F(b_2)^\dagger \circ F(b_1) \circ F(a_2)^\dagger \circ F(a_1) \\
	&= F^\flat(\gtp(b_1, b_2)) \circ F^\flat(\gtp(a_1, a_2)).
\end{align*}
The identity morphisms are preserved because
\[
	F^\flat(\id_X)
	= F(\id_X)^\dagger \circ F(\id_X)
	= \id_{F(X)}.
\]
Finally, \(F^\flat\) commutes with the dagger:
\begin{align*}
	F^\flat\big(\gtp(a_1, a_2)^\dagger\big)
	&= F(a_1)^\dagger \circ F(a_2) \\
	&= \big(F(a_2)^\dagger \circ F(a_1)\big)^\dagger \\
	&= F^\flat(\gtp(a_1, a_2))^\dagger.
\end{align*}
Thus \(F^\flat\) is a dagger functor. For each morphism \(f \colon X \to Y\) in \(\K\),
\[
	F^\flat(\Theta(f))
	= F(\id_Y)^\dagger \circ F(f)
	= F(f),
\]
and the same equality holds on objects. Hence \(\Isom(F^\flat) \circ \Theta = F\).

Next, if \(\alpha^\flat\) satisfies \(\alpha = \Isom(\alpha^\flat) \circ \Theta\), then
\[
    {\alpha^\flat}_X = \alpha_X
\]
for each object \(X\) of \(\K\) because \(\Theta\) is the identity on objects; this equation uniquely determines \(\alpha^\flat\). For existence, define \(\alpha^\flat\) by this equation. Then \(\alpha^\flat\) is natural; indeed, for each cospan \((a_1, a_2)\) in \(\K\),
\begin{align*}
    \alpha_Y \circ F^\flat(\gtp(a_1, a_2))
    &= \alpha_Y \circ F(a_2)^\dagger \circ F(a_1) \\
    &= G(a_2)^\dagger \circ \alpha_A \circ F(a_1) \\
    &= G(a_2)^\dagger \circ G(a_1) \circ \alpha_X \\
    &= G^\flat(\gtp(a_1, a_2)) \circ \alpha_X
\end{align*}
since the naturality squares of \(\alpha\) are dagger independent. The components of \(\alpha\) are morphisms in \(\Isom(\D)\), so \(\alpha^\flat\) is in fact a natural isometry. It is straightforward to verify that \(\Isom(\alpha^\flat) \circ \Theta = \alpha\).
\end{proof}

To construct a left 2-adjoint of \(\Isom\), it suffices to construct a 2-universal morphism to \(\Isom\) from each object of \(\Ind\). \cref{galois-type-category-initial} does this only from each object in the full subcategory \(\Ind_{\ws}\). Rather than an (ordinary) left 2-adjoint of \(\Isom\), we have constructed a left 2-adjoint of \(\Isom\) \textit{relative to} the inclusion 2-functor \(\Ind_{\ws} \hookrightarrow \Ind\).

\begin{definition}
\label{d:rel-adj}
A \emph{left 2-adjoint} of a 2-functor \(\oneVar{R} \colon \twoVar{D} \to \twoVar{C}\) \emph{relative to} a 2-functor \(\oneVar{J} \colon \twoVar{A} \to \twoVar{C}\) is a 2-functor \(\oneVar{L} \colon \twoVar{A} \to \twoVar{D}\) equipped with a family of isomorphisms of hom-categories
\[
    (-)^\sharp \colon \twoVar{D}(\oneVar{L}\oneVar{A}, \oneVar{D}) \to \twoVar{C}(\oneVar{J}\oneVar{A}, \oneVar{R}\oneVar{D})
\]
that is 2-natural in \(\oneVar{A}\) and \(\oneVar{D}\). The \textit{unit} of the relative 2-adjunction is the 2-natural transformation \(\oneVar{J} \Rightarrow \oneVar{R} \circ \oneVar{L}\) whose component at \(\oneVar{A}\) is \({\id_{\oneVar{L}\oneVar{A}}}^\sharp\).
\end{definition}

\begin{remark}
While the concept of a \textit{relative left adjoint} of an (ordinary) functor is standard, it is perhaps not as widely known as it ought to be. The 2\nobreakdash-categorical variant defined above is the strict version of the notion of \textit{relative left pseudoadjoint}~\cite[Def.~3.6]{fiore-relative_pseudomonads_kleisli_bicategories_substitution_monoidal_structures}. It is the specialisation of the notion of relative left adjoint in a virtual equipment~\cite[Def.~5.1]{arkor-formal_theory_relative_monads} to the virtual equipment of $\oneCon{Cat}$-enriched categories~\cite[Def.~8.1]{arkor-formal_theory_relative_monads}. 
\end{remark}

The following result generalises the well-known alternative characterisation of left adjoints of (ordinary) functors in terms of the universal property of the unit~\cite[Thm~IV.1.2]{mac_lane-categories_working_mathematician}.

\begin{proposition}
\label{p:rel-adj-by-unit}
A 2-functor \(\oneVar{R} \colon \twoVar{D} \to \twoVar{C}\) has a left 2-adjoint relative to a 2-functor \(\oneVar{J} \colon \twoVar{A} \to \twoVar{C}\) if and only if for each object \(\oneVar{A}\) of \(\twoVar{A}\), there is a 2-universal morphism from \(\oneVar{J}\oneVar{A}\) to \(\oneVar{R}\).

In particular, given a left 2-adjoint \(\oneVar{L}\) of \(\oneVar{R}\) relative to \(\oneVar{J}\), for each object \(\oneVar{A}\) of \(\twoVar{A}\), the pair \((\oneVar{L}\oneVar{A}, {\id_{\oneVar{L}\oneVar{A}}}^\sharp)\) is a 2-universal morphism from \(\oneVar{J}\oneVar{A}\) to \(\oneVar{R}\).

Conversely, given a 2-universal morphism \((\oneVar{L}\oneVar{A}, \Theta_\oneVar{A})\) from \(\oneVar{J}\oneVar{A}\) to \(\oneVar{R}\) for each object \(\oneVar{A}\) of \(\twoVar{A}\), there is a unique extension of \(\oneVar{L}\) to a left 2-adjoint of \(\oneVar{R}\) relative to \(\oneVar{J}\) for which \(\Theta\) is the unit. The 2-functor \(\oneVar{L}\) is defined by
\[
	\oneVar{L}F = (\Theta_\oneVar{B} \circ \oneVar{J}F)^\flat
\]
on morphisms \(F \colon \oneVar{A} \to \oneVar{B}\) (and 2-cells). The 2-natural isomorphism \((-)^\sharp\) is defined by
\[
	G^\sharp = \oneVar{R}G \circ \Theta_\oneVar{A}
\]
on morphisms (and 2-cells).
\end{proposition}

The proof is standard; refer to~\cite[Lem.~5.5]{arkor-formal_theory_relative_monads},~\cite[Lem.~3.7]{fiore-relative_pseudomonads_kleisli_bicategories_substitution_monoidal_structures}, and~\cite[Secs.~1.10 and~1.11]{betti-complete_theories_two_categories} for more details.

\begin{theorem}
\label{gal-isom-adj}
There is a unique extension of \(\Gtp\) to a left 2-adjoint of \(\Isom\) relative to the inclusion \(\Ind_{\ws} \hookrightarrow \Ind\) for which \(\Theta\) is the unit.

Concretely, for each 2-cell \(\alpha \colon F \Rightarrow G \colon (\K, \ind) \to (\K', \ind')\) in \(\Ind_{\ws}\),
\[
    \Gtp(F)(\gtp(a, b)) = \gtp(Fa, Fb)
\]
for each cospan \((a, b)\) in \(\K\) and
\[
    \Gtp(\alpha)_X
    = \gtp(\alpha_X, \id_{GX})
\]
for each object \(X\) of \(\K\).
\end{theorem}

\begin{proof}
For the first claim combine \cref{galois-type-category-initial} and \cref{p:rel-adj-by-unit}.

As stated in \cref{p:rel-adj-by-unit}, the dagger functor \(\Gtp(F)\) is defined by
\[
    \Gtp(F) = (\Theta \circ F)^\flat,
\]
so it is characterised by
\[
    \Isom(\Gtp(F)) \circ \Theta
    = \Theta \circ F.
\]
By \cref{eta-reflects-independence}\ref{eta-reflects-independence:factorisation}, it follows that
\begin{align*}
    \Gtp(F)(\gtp(a, b))
    &= \Gtp(F)\big(\Theta(b)^\dagger \circ \Theta(a)\big) \\
    &= \Gtp(F)(\Theta(b))^\dagger \circ \Gtp(F)(\Theta(a)) \\
    &= \Theta(Fb)^\dagger \circ \Theta(Fa) \\
    &= \gtp(Fa, Fb).
\end{align*}

Similarly, the natural isometry \(\Gtp(\alpha)\) is defined by
\[
    \Gtp(\alpha) = (\Theta \circ \alpha)^\flat,
\]
so it is characterised by
\[
    \Isom(\Gtp(\alpha)) \circ \Theta
    = \Theta \circ \alpha.
\]
Since \(\Theta\) is the identity on objects, it follows that
\begin{align*}
	\Gtp(\alpha)_X
	&= \Isom(\Gtp(\alpha))_X
	\\&= \Isom(\Gtp(\alpha))_{\Theta(X)}
	\\&= \Theta(\alpha_X)
	\\&= \gtp(\alpha_X, \id_{GX})
\end{align*}
for each object \(X\) of \(\K\).
\end{proof}

\begin{example}
\label{ex:probability-gtp}
Let \(\ind\) denote the weakly stable independence relation on \(\ProbSB^\op\) from \cref{ex:running-probability}. Let \(\ProbStochSB\) be the dagger category of standard Borel probability spaces, measure-preserving Markov kernels modulo almost sure equality, and Bayesian inversion~\cite[Thm.~2.10]{dahlqvist-borel_kernels_approximation}. Two cospans between objects \((A,\PP_A)\) and \((B,\PP_B)\) in \(\ProbSB^\op\) have the same Galois type exactly when they have the same joint law. For each such cospan \((X, Y)\), the conditional distribution of \(Y\) given \(X\), which is a Markov kernel, exists and is unique up to almost sure equality~\cite[Thm.~4.3]{perrone-lifting_couplings_wasserstein_spaces}. Thus the well-known correspondence between couplings (probability measures on the product with prescribed marginals) and Markov kernels~\cite[Prop.~13.9(b) and Rem.~13.10]{fritz-synthetic_approach_markov_kernels} yields a canonical dagger isomorphism
\[
    F \colon \Gtp(\ProbSB^\op,\ind) \longrightarrow \ProbStochSB,
\]
namely, the identity-on-objects map that sends \(\gtp(X,Y)\) to the conditional distribution of \(Y\) given \(X\).

Since the conditional distribution of a random variable \(X\) given the identity is its delta kernel \(\delta_X\), the composite
\[
    \Isom(F) \circ \Theta_{(\ProbSB^\op,\ind)}
    \colon \ProbSB^\op \to \Isom(\ProbStochSB)
\]
sends \(X\) to \(F(\gtp(X,\id)) = {\delta_X}^\dagger\). In particular, 
\[F(\gtp(X,Y)) = \delta_Y {\delta_X}^\dagger\]
by \cref{eta-reflects-independence}\ref{eta-reflects-independence:factorisation}. Since the coisometries of \(\ProbStochSB\) are precisely the delta kernels~\cite[Sec.~7.1]{di_meglio-dagger_categories_relations}, the composite is full. It is not faithful. The random variables that it identifies are the ones that are almost surely equal~\cite[Ex.~13.3]{fritz-synthetic_approach_markov_kernels}, so it exhibits \(\Isom(\ProbStochSB)\) as the quotient of \(\ProbSB^\op\) by almost sure equality.
\end{example}

%%%%%%%%%%%%%%%%%%%%%%%%%%%%%%%%%%%%%%%%
%%%%%%%%%%%%%%%%%%%%%%%%%%%%%%%%%%%%%%%%
\section{The 2-adjoint 2-equivalence}
\label{s:adj-equiv}
%%%%%%%%%%%%%%%%%%%%%%%%%%%%%%%%%%%%%%%%
%%%%%%%%%%%%%%%%%%%%%%%%%%%%%%%%%%%%%%%%

Recall that every adjunction restricts to an adjoint equivalence between the full subcategories where its unit and counit are invertible. This result generalises to 2-adjunctions relative to replete full 2-subcategory inclusions, as we shall now see.

\begin{definition}
\label{d:fix}
Consider a left 2-adjoint \(\oneVar{L}\) of a 2-functor \(\oneVar{R} \colon \twoVar{D} \to \twoVar{C}\) relative to the inclusion of a 2-subcategory \(\twoVar{A}\).
\begin{itemize}
	\item Let \(\Fix(\oneVar{R}\oneVar{L})\) be the full 2-subcategory of \(\twoVar{A}\) on the objects \(\oneVar{A}\) for which the component \(\Theta_\oneVar{A}\) of the unit is invertible.
	\item For each object \(\oneVar{D}\) of \(\twoVar{D}\) with \(\oneVar{R}\oneVar{D} \in \twoVar{A}\), define \(\Upsilon_\oneVar{D} \colon \oneVar{L}\oneVar{R}\oneVar{D} \to \oneVar{D}\) by
	\[
		\Upsilon_\oneVar{D} = {\id_{\oneVar{R}\oneVar{D}}}^\flat.
	\]
	\item Let \(\Fix(\oneVar{L}\oneVar{R})\) be the full 2-subcategory of \(\twoVar{D}\) on the objects \(\oneVar{D}\) for which the component \(\Upsilon_\oneVar{D}\) of the counit is defined and invertible.
\end{itemize}
\end{definition}

Recall that a 2-subcategory of a 2-category is \textit{replete} if it is closed under isomorphisms.

\begin{proposition}
\label{relative-adjunction-fixed-points}
Consider a left 2-adjoint \(\oneVar{L}\) of a 2-functor \(\oneVar{R} \colon \twoVar{D} \to \twoVar{C}\) relative to the inclusion of a 2-subcategory \(\twoVar{A}\). Suppose that \(\twoVar{A}\) is full and replete as a 2-subcategory of \(\twoVar{C}\). Then the relative 2-adjunction restricts to a 2-adjoint 2-equivalence between \(\Fix(\oneVar{R}\oneVar{L})\) and \(\Fix(\oneVar{L}\oneVar{R})\).
\end{proposition}

These are the largest full 2-subcategories of \(\twoVar{A}\) and \(\twoVar{D}\) between which the relative 2-adjunction restricts to a 2-adjoint 2-equivalence.

\begin{proof}
The usual transposition argument ensures that \(\Upsilon\) is 2\nobreakdash-natural on the full 2\nobreakdash-subcategory where \(\oneVar{L}\oneVar{R}\) is defined, and that the triangle identities
\[
    \oneVar{R}\Upsilon_\oneVar{D} \circ \Theta_{\oneVar{R}\oneVar{D}} = \id_{\oneVar{R}\oneVar{D}}
    \qquad\text{and}\qquad
    \Upsilon_{\oneVar{L}\oneVar{A}} \circ \oneVar{L}\Theta_\oneVar{A} = \id_{\oneVar{L}\oneVar{A}}
\]
hold whenever the displayed terms are defined. If \(\Theta_\oneVar{A}\) is invertible, then fullness and repleteness ensure that \(\oneVar{L}\Theta_\oneVar{A}\) is defined, so \(\Upsilon_{\oneVar{L}\oneVar{A}} = (\oneVar{L}\Theta_\oneVar{A})^{-1}\). Conversely, if \(\oneVar{D}\) is in \(\Fix(\oneVar{L}\oneVar{R})\), then \(\Theta_{\oneVar{R}\oneVar{D}} = (\oneVar{R}\Upsilon_\oneVar{D})^{-1}\). Thus the 2-functors \(\oneVar{L}\) and \(\oneVar{R}\) restrict as claimed, and their inherited unit and counit exhibit the 2-adjoint 2-equivalence.
\end{proof}

\begin{definition}
Let
\[\Ind_{\wsr} = \Fix(\Isom \circ \Gtp)\qquad \text{and}\qquad \Dag_{\jc} = \Fix(\Gtp \circ \Isom).\]
\end{definition}

\begin{theorem}
\label{fixed-point-2-equivalence}
The relative 2-adjunction from \cref{gal-isom-adj} restricts to a 2-adjoint 2-equivalence
\[
    \begin{tikzcd}[column sep=huge, cramped]
        \Ind_{\wsr} \arrow[r, "\Gtp", shift left=2]\arrow[r, phantom, description, "\dashv"{rotate=-90}]
        & \Dag_{\jc} \arrow[l, "\Isom", shift left=2]
    \end{tikzcd}.
\]
\end{theorem}

\begin{lemma}
\label{l:replete}
The 2-category \(\Ind_{\ws}\) is a replete 2-subcategory of \(\Ind\).
\end{lemma}

\begin{proof}
Let \((\K, \ind)\) be an object of \(\Ind_{\ws}\) and let \(F \colon (\K, \ind) \to (\K', \ind')\) be an isomorphism in \(\Ind\), with inverse \(G\). By \cref{l:ind-iso-reflects}, both functors preserve and reflect independent squares. To prove symmetry, transitivity, and invariance, apply \(G\) to the squares in the hypothesis, use the corresponding axiom in~\(\K\), then apply \(F\) to obtain the required conclusion in \(\K'\). To prove existence, apply \(G\) to a span in \(\K'\), choose an independent amalgam in \(\K\), then apply \(F\) to this amalgam. For uniqueness, apply \(G\) to two independent amalgams of the same span, and then apply \(F\) to the cospan supplied by uniqueness in \(\K\). Hence \(\ind'\) is weakly stable, so \((\K', \ind')\) is an object of \(\Ind_{\ws}\). As \(\Ind_{\ws}\) is a full 2-subcategory of \(\Ind\), it also contains \(F\) and \(G\).
\end{proof}

\begin{proof}[Proof of \cref{fixed-point-2-equivalence}]
Apply \cref{relative-adjunction-fixed-points} to the relative 2-adjunction from \cref{gal-isom-adj} using \cref{l:replete}.
\end{proof}

The rest of this section builds to \cref{p:eta-isomorphism} and \cref{p:epsilon-isomorphism}, which are nicer characterisations, respectively, of the objects in \(\Ind_{\wsr}\) and \(\Dag_{\jc}\). The meaning of the subscripts ``wsr'' and ``jc'' will be explained in due course.

%%%%%%%%%%%%%%%%%%%%%%%%%%%%%%%%%%%%%%%%
\subsection{Isometric Galois types and the unit-fixed objects}
%%%%%%%%%%%%%%%%%%%%%%%%%%%%%%%%%%%%%%%%

To characterise the objects \((\K, \ind)\) of \(\Ind_{\ws}\) for which \(\Theta_{(\K, \ind)}\) is an isomorphism, we need a better understanding of which morphisms in \(\Gtp(\K, \ind)\) are isometries.

\begin{lemma}
\label{isometry-characterisation}
For each cospan \((f, g) \colon (A, B) \to C\) in a category \(\K\) with a weakly stable independence relation \(\ind\), the following claims are equivalent:
\begin{enumerate}[(i)]
\item\label{isometry-characterisation:isometry} \(\gtp(f, g)\) is an isometry in \(\Gtp(\K, \ind)\);
\item\label{isometry-characterisation:all-amalgams} for each \(\ind\)-independent amalgam \((u, v) \colon (C, C) \to D\) of \((g, g)\), there is a morphism \(h \colon D \to E\) such that \(huf = hvf\);
\item\label{isometry-characterisation:forks-amalgam} there exists an \(\ind\)-independent amalgam \((u, v)\) of \((g, g)\) such that \(uf = vf\);
\item\label{isometry-characterisation:eta-factorisation} \(\Theta(g) \circ \gtp(f, g) = \Theta(f)\) in \(\Gtp(\K, \ind)\); and
\item\label{isometry-characterisation:parallel-pairs} for each parallel pair \(u, v \colon C \to D\) with \(ug = vg\), there is a morphism \(h \colon D \to E\) such that \(huf = hvf\).
\end{enumerate}
\end{lemma}

\begin{proof}
\underline{\ref{isometry-characterisation:isometry} \(\Rightarrow\) \ref{isometry-characterisation:all-amalgams}}
The definitions of the dagger and composition give
\[
	\gtp(f, g)^\dagger \circ \gtp(f, g) = \gtp(uf, vf).
\]
Since \(\gtp(f, g)\) is an isometry, it follows that \((uf, vf) \sim_{\gtp} (\id_A, \id_A)\). There is thus a cospan \((h, k) \colon (D, A) \to E\) satisfying \(huf = k = hvf\).

\underline{\ref{isometry-characterisation:all-amalgams} \(\Rightarrow\) \ref{isometry-characterisation:forks-amalgam}} By the existence property of \(\ind\), the span \((g, g)\) has an independent amalgam \((u, v) \colon (C, C) \to D\). By assumption, there is a morphism \(h \colon D \to E\) such that \(huf = hvf\). By invariance of \(\ind\), the cospan \((hu, hv)\) is another independent amalgam of \((g, g)\).

\underline{\ref{isometry-characterisation:forks-amalgam} \(\Rightarrow\) \ref{isometry-characterisation:eta-factorisation}}  Observe that
\[
\Theta(g) \circ \gtp(f, g) = \gtp(uf, v) = \gtp(vf, v) = \Theta(f)
\]
by the definition of composition in \(\Gtp(\K, \ind)\) and of Galois types.

\underline{\ref{isometry-characterisation:eta-factorisation} \(\Rightarrow\) \ref{isometry-characterisation:isometry}} Since \(\Theta(f)\) and \(\Theta(g)\) are isometries,
\begin{align*}
\gtp(f, g)^\dagger \circ \gtp(f, g)
&= \gtp(f, g)^\dagger \circ \Theta(g)^\dagger \circ \Theta(g) \circ \gtp(f, g)
\\&= \Theta(f)^\dagger \circ \Theta(f)
\\&= \id_A.
\end{align*}

\underline{\ref{isometry-characterisation:eta-factorisation} \(\Rightarrow\) \ref{isometry-characterisation:parallel-pairs}} By functoriality of \(\Theta\) and the assumption,
\begin{align*}
	\Theta(uf)
	= \Theta(u) \circ \Theta(f)
	= \Theta(u) \circ \Theta(g) \circ \gtp(f, g)
	= \Theta(ug) \circ \gtp(f, g).
\end{align*}
Similarly \(\Theta(vf) = \Theta(vg) \circ \gtp(f, g)\). Hence \(\Theta(uf) = \Theta(vf)\). The definition of \(\sim_{\gtp}\) then yields a morphism \(h \colon D \to E\) such that \(huf = hvf\).

\underline{\ref{isometry-characterisation:parallel-pairs} \(\Rightarrow\) \ref{isometry-characterisation:all-amalgams}} The target is a special case of the assumption.
\end{proof}

Since condition~\ref{isometry-characterisation:parallel-pairs} of \cref{isometry-characterisation} does not refer to \(\ind\), the collection of Galois types that are isometries does not depend on \(\ind\). Neither do their composites: if \(\gtp(f, g)\) is an isometry, then \(\gtp(h, k) \circ \gtp(f, g) = \gtp(uf, vk)\) for every amalgam \((u, v)\) of \((g, h)\), by \cref{isometry-characterisation}\ref{isometry-characterisation:eta-factorisation}, \cref{eta-reflects-independence}\ref{eta-reflects-independence:factorisation} and~\ref{eta-reflects-independence:well-defined}, and the functoriality of~\(\Theta\).

\begin{lemma}
\label{comparison-faithful}
For each object \((\K, \ind)\) of \(\Ind_{\ws}\), the functor $\Theta_{(\K, \ind)}$ is faithful if and only if every morphism in $\K$ is a monomorphism.
\end{lemma}

\begin{proof}
If \(\Theta\) is faithful, then each morphism \(r\) in \(\K\) is monic because \(\Theta(r)\) is an isometry and \(\Theta\) reflects monomorphisms. Conversely, suppose that every morphism in $\K$ is monic. Consider morphisms $r$ and $s$ in \(\K\) such that $\Theta(r) = \Theta(s)$. By the definition of Galois types, there is a morphism $h$ such that $hr = hs$. Then $r = s$ because
\(h\) is monic.
\end{proof}

\begin{lemma}
\label{regular-monomorphism-characterisation}
For each morphism \(g \colon B \to C\) in a category \(\K\) with a weakly stable independence relation \(\ind\) in which all morphisms are monic, the following statements are equivalent:
\begin{enumerate}[(i)]
\item\label{regular-monomorphism-characterisation:regular-monomorphism} \(g\) is a regular monomorphism;
\item\label{regular-monomorphism-characterisation:factorisation} for each morphism \(f \colon A \to C\), if \(\gtp(f, g)\) is an isometry, then \(f\) factors through \(g\); and
\item\label{regular-monomorphism-characterisation:equaliser} \(g\) is an equaliser of each \(\ind\)-independent amalgam of \((g, g)\).
\end{enumerate}
\end{lemma}

\begin{proof}
\underline{\ref{regular-monomorphism-characterisation:equaliser} \(\Rightarrow\) \ref{regular-monomorphism-characterisation:regular-monomorphism}} Apply the existence property of \(\ind\).

\underline{\ref{regular-monomorphism-characterisation:regular-monomorphism} \(\Rightarrow\) \ref{regular-monomorphism-characterisation:factorisation}}
Since \(g\) is a regular monomorphism, it is an equaliser of some morphisms \(u, v \colon C \to D\). Since $\gtp(f, g)$ is an isometry, and \ref{isometry-characterisation:isometry} implies \ref{isometry-characterisation:parallel-pairs} in \cref{isometry-characterisation}, there is a morphism \(h \colon D \to E\) such that \(huf = hvf\). But \(h\) is monic, so \(uf = vf\). The claim follows by universality of equalisers.

\underline{\ref{regular-monomorphism-characterisation:factorisation} \(\Rightarrow\) \ref{regular-monomorphism-characterisation:equaliser}} Let $(u, v) \colon (C, C) \to D$ be an \(\ind\)-independent amalgam of $(g, g)$. Consider a morphism \(f\) in \(\K\) that satisfies $uf = vf$. Since \ref{isometry-characterisation:forks-amalgam} implies \ref{isometry-characterisation:isometry} in \cref{isometry-characterisation}, the Galois type $\gtp(f, g)$ is an isometry. By assumption, \(f\) factors through \(g\). This factorisation is unique because \(g\) is monic.
\end{proof}

Recall the following fact about dagger independence~\cite[Prop.~3.8]{di_meglio-dagger_categories_relations}.

\begin{proposition}
\label{dagger-independent-implies-pullback}
Every dagger independent square in a dagger category $\D$ is a pullback square, both in $\D$ and in $\Isom(\D)$.
\end{proposition}

\begin{theorem}
\label{p:eta-isomorphism}
For each object \((\K, \ind)\) of \(\Ind_{\ws}\), the following statements are equivalent:
\begin{enumerate}[(i)]
\item \label{p:eta-isomorphism:isomorphism} \(\Theta_{(\K, \ind)}\) is an isomorphism in \(\Ind\),
\item\label{p:eta-isomorphism:invertible} \(\Theta_{(\K, \ind)}\) is an isomorphism in \(\Cat\),
\item\label{p:eta-isomorphism:pullbacks} every \(\ind\)-independent square is a pullback square, and
\item\label{p:eta-isomorphism:regular-monomorphisms} every morphism in \(\K\) is a regular monomorphism.
\end{enumerate}
\end{theorem}

By statement~\ref{p:eta-isomorphism:isomorphism}, these four statements characterise the objects of \(\Ind_{\wsr}\) among those of \(\Ind_{\ws}\). Statement~\ref{p:eta-isomorphism:regular-monomorphisms} explains the notation: the ``r'' in the subscript ``wsr'' stands for ``regular monic''.

\begin{proof}[Proof of \cref{p:eta-isomorphism}]
\underline{\ref{p:eta-isomorphism:isomorphism} \(\Rightarrow\) \ref{p:eta-isomorphism:invertible}} This is trivial.

\underline{\ref{p:eta-isomorphism:invertible} \(\Rightarrow\) \ref{p:eta-isomorphism:pullbacks}} 
Consider an \(\ind\)-independent square. Its image under \(\Theta\) is dagger independent, and thus, by \cref{dagger-independent-implies-pullback}, a pullback. But \(\Theta\) is an isomorphism in \(\Cat\), so the square is itself a pullback.

\underline{\ref{p:eta-isomorphism:pullbacks} \(\Rightarrow\) \ref{p:eta-isomorphism:regular-monomorphisms}} Let \(g \colon B \to C\) be a morphism in \(\K\). By the existence property of \(\ind\), there is an independent amalgam $(u, v) \colon (C, C) \to D$ of $(g, g)$. By assumption, the span \((g, g)\) is a pullback of the cospan \((u, v)\). If a morphism $f$ satisfies \(uf = vf\), then \((u, v)\) is an amalgam of \((f, f)\), so universality of pullbacks yields a unique morphism \(h\) such that \(f = gh\).

\underline{\ref{p:eta-isomorphism:regular-monomorphisms} 
\(\Rightarrow\) \ref{p:eta-isomorphism:invertible}} Since \(\Theta\) is the identity on objects (by definition), and faithful (by \cref{comparison-faithful}), it suffices to show that it is also full. Consider an isometry $\gtp(f, g)$ in \(\Gtp(\K, \ind)\). By \cref{regular-monomorphism-characterisation}, there is a morphism \(h\) such that $f = gh$. Hence
\[
	\gtp(f, g)
	= \Theta(g)^\dagger \circ \Theta(f)
	= \Theta(g)^\dagger \circ \Theta(g) \circ \Theta(h)
	= \Theta(h).
\]

\underline{\ref{p:eta-isomorphism:invertible} \(\Rightarrow\) \ref{p:eta-isomorphism:isomorphism}}
This follows from \cref{l:ind-iso-reflects} and \cref{eta-reflects-independence}.
\end{proof}

In each of the categories of \cref{ex:running-sets,ex:running-vect,ex:running-graphs,ex:running-fields}, every independent square is a pullback, and so is every dagger independent square in \(\Isom(\Hilb)\), by \cref{dagger-independent-implies-pullback}. So, by \cref{p:eta-isomorphism}, the unit \(\Theta\) is an isomorphism for each of these examples. Hence all of them are objects of \(\Ind_{\wsr}\). For instance, \(\Isom(\Gtp(\Mono(\Set), \ind)) \cong \Mono(\Set)\) (\cref{ex:eta-set-mono}). The unit need not be an isomorphism, even when all morphisms are monic.

\begin{example}
\label{pullback-property-is-necessary}
\label{weakly-stable-outside-the-2-equivalence}
Let \(\Ab_\tf\) denote the category of torsion-free abelian groups and homomorphisms, and \(\Mono(\Ab_\tf)\) its wide subcategory of injective homomorphisms. For each torsion-free abelian group \(X\), write \(X_\Q\) for the \(\Q\)-vector space \(X \otimes \Q\), and \(\eta_X \colon X \to X_\Q\) for the homomorphism \(x \mapsto x \otimes 1\), which is injective. As \(\Q\) is flat, the assignment \(X \mapsto X_\Q\) extends to a functor \((-)_\Q \colon \Mono(\Ab_\tf) \to \Mono(\Vect[\Q])\). Call a commuting square
\[\begin{tikzcd}[sep=small]
	A & D \\
	C & B
	\arrow[from=1-1, to=1-2]
	\arrow[from=2-1, to=1-1]
	\arrow[from=2-1, to=2-2]
	\arrow[from=2-2, to=1-2]
\end{tikzcd}\]
in \(\Mono(\Ab_\tf)\) \emph{rationally independent} if its image under this functor is a pullback, that is, if \(A_\Q \cap B_\Q = C_\Q\) inside \(D_\Q\). In terms of the images of \(A\), \(B\), and \(C\) in \(D\), this means that each element of \(A \cap B\) has a non-zero multiple in \(C\).

Rational independence is a weakly stable independence relation~\(\ind\). Indeed, symmetry, transitivity, and invariance are inherited from the pullback squares in \(\Mono(\Vect[\Q])\) (\cref{ex:running-vect}). For existence, let \((f, g) \colon C \to (A, B)\) be a span in \(\Mono(\Ab_\tf)\), and let \((u, v) \colon (A_\Q, B_\Q) \to V\) be an independent amalgam of \((f_\Q, g_\Q)\) in \(\Mono(\Vect[\Q])\). Then \((u \eta_A, v \eta_B)\) is a rationally independent amalgam of \((f, g)\) because, inside \(V\), each element of \(A_\Q \cap B_\Q = C_\Q\) has a non-zero multiple in \(C\). For uniqueness, given rationally independent amalgams \((A, B) \to D_1\) and \((A, B) \to D_2\) of \((f, g)\), uniqueness for their images in \(\Mono(\Vect[\Q])\) supplies a cospan \((d_1, d_2)\), and \((d_1 \eta_{D_1}, d_2 \eta_{D_2})\) is then the required cospan.

However, not every rationally independent square is a pullback. So the unit \(\Theta_{(\Mono(\Ab_\tf), \ind)}\) is not an isomorphism, and \((\Mono(\Ab_\tf), \ind)\) is an object of \(\Ind_{\ws}\) outside \(\Ind_{\wsr}\) (\cref{p:eta-isomorphism}). Equivalently, not every morphism in \(\Mono(\Ab_\tf)\) is a regular monomorphism. Indeed, identify \(\Z_\Q\) with \(\Q\), so that \(\eta_\Z\) is the inclusion of \(\Z\) into \(\Q\). The square with span \((\eta_\Z, \eta_\Z)\) and cospan \((\id_\Q, \id_\Q)\) is rationally independent because every rational number has a non-zero multiple in \(\Z\). Since there is no injective homomorphism \(\Q \to \Z\), it is not a pullback.
\end{example}

%%%%%%%%%%%%%%%%%%%%%%%%%%%%%%%%%%%%%%%%
\subsection{Joint codilations and the counit-fixed objects}
%%%%%%%%%%%%%%%%%%%%%%%%%%%%%%%%%%%%%%%%

In this final subsection, we characterise the objects \(\D\) of \(\Dag\) for which \(\Upsilon_\D\) is an isomorphism, and we show that the dagger categories of Galois types are among them.

The counit component \(\Upsilon_\D\) is defined exactly when dagger independence on \(\Isom(\D)\) is weakly stable. Unpacking the definition \(\Upsilon_\D = {\id_{\Isom(\D)}}^\flat\) using \cref{galois-type-category-initial}, we see that \(\Upsilon_\D\) is the identity on objects and is defined by
\begin{equation}
	\label{e:counit}
    \Upsilon_\D(\gtp(s_1, s_2)) = {s_2}^\dagger s_1
\end{equation}
for each cospan \((s_1, s_2)\) of isometries in \(\D\). 

Whether \(\Upsilon_\D\) is full and faithful are properties of the \textit{codilations} in \(\D\).

\begin{definition}
\label{codilations}
A \emph{codilation} of a morphism \(f \colon A \to B\) in a dagger category \(\D\) is a cospan \((s_1, s_2)\) of isometries such that \({s_2}^\dagger s_1 = f\). Let \(\Codil(f)\) denote the full subcategory of \(\Cospan_{\Isom(\D)}(A, B)\) on the codilations of \(f\). Its morphisms are called \emph{morphisms of codilations}: a morphism of codilations from \((s_1, s_2)\) to \((t_1, t_2)\) is an isometry~\(w\) such that \(w s_1 = t_1\) and \(w s_2 = t_2\).
\end{definition}

\begin{remark}
Codilations first appeared in the study of contractions in pre-Hilbert \(*\)-categories~\cite[Def.~8.6]{di_meglio-pre_hilbert_star_categories}. The paper~\cite[Def.~2.10]{di_meglio-dagger_categories_relations} mainly works with \emph{dilations}, which are dual to codilations in the following sense: a span $(s_1, s_2) \colon S \to (A, B)$ is a dilation of a morphism $f \colon A \to B$ exactly when the cospan $({s_1}^\dagger, {s_2}^\dagger)$ is a codilation of $f$. We will only consider codilations in this paper.
\end{remark}

\begin{definition}
\label{joint-codilations}
A morphism \(f\) in a dagger category \emph{has joint codilations} if \(\Codil(f)\) is non-empty and has the joint continuation property. This means that \(f\) has a codilation and, for all codilations \((s_1, s_2)\) and \((t_1, t_2)\) of \(f\), there exist isometries \(u\) and \(v\) such that \(u s_1 = v t_1\) and \(u s_2 = v t_2\). A dagger category \emph{has joint codilations} if each of its morphisms has joint codilations.
\end{definition}

This is similar to how the existence and uniqueness properties of a weakly stable independence relation are equivalent to the categories of independent amalgams being non-empty and having the joint continuation property (\cref{r:amalg-jcp}).

The following theorem characterises the objects of \(\Dag_{\jc}\) as the dagger categories with joint codilations; this explains the subscript ``jc'', which stands for ``joint codilations''.

\begin{theorem}
\label{p:epsilon-isomorphism}
A dagger category \(\D\) has joint codilations if and only if \(\Upsilon_\D\) is defined and invertible (in \(\Dag\)).
\end{theorem}

To prove \cref{p:epsilon-isomorphism}, we need to understand when \(\Upsilon_\D\) is defined. This requires a comparison of codilations with dagger independent amalgams. We return to the proof once this comparison has been made.

By \cref{dagger-independence}, each dagger independent amalgam of a span \((f, g)\) of isometries in a dagger category is a codilation of \(gf^\dagger\). Conversely, one might wonder when every codilation of \(gf^\dagger\) is a dagger independent amalgam of \((f, g)\). For the span \((\id_A, \id_A)\), this amounts to asking when all isometries \(u\) and \(v\) such that \(v^\dagger u = \id_A\) are equal. They need not be: in the dagger category of sets and relations, the relations \(\{(a, b_1), (a, b_2)\}\) and \(\{(a, b_1)\}\) from \(\{a\}\) to \(\{b_1, b_2\}\) are such isometries. This motivates the following definition.

\begin{definition}
\label{d:isometry-proper}
A dagger category is \emph{isometry proper}\footnote{The name is borrowed from semigroup theory, where a \(*\)\nobreakdash-semigroup is called \emph{proper} if \(a^*a = a^*b = b^*b\) implies \(a = b\).} if, for all isometries \(f, g \colon A \to B\), the equation \(g^\dagger f = \id_A\) implies that \(f = g\).
\end{definition}

Although isometry properness concerns only the identity spans, it is all that is needed to answer the question about codilations above for every span of isometries.

\begin{proposition}
\label{dagger-independence-commutes-automatically}
\label{codilations-correspond-to-independent-completions}
For each span \((f, g) \colon C \to (A, B)\) of isometries in an isometry-proper dagger category, the codilations of \(gf^\dagger\) are exactly the dagger independent amalgams of \((f, g)\), that is, \(\Codil(gf^\dagger) = \Amalg_{\perp}(f, g)\).
\end{proposition}

\begin{proof}
Let \((u, v)\) be a codilation of \(gf^\dagger\). It suffices to show that \(uf = vg\). The morphisms \(uf\) and \(vg\) are isometries, and
\[
    (vg)^\dagger uf = g^\dagger v^\dagger uf = g^\dagger g f^\dagger f = \id_C.
\]
Hence \(uf = vg\) by isometry properness.
\end{proof}

\begin{definition}
\label{split-partial-isometry}
A morphism in a dagger category is a \emph{split partial isometry} if it is of the form \(gf^\dagger\) for some span \((f, g)\) of isometries.
\end{definition}

Every split partial isometry is a partial isometry, and every identity morphism is a split partial isometry.

\begin{theorem}
\label{dagger-independence-weakly-stable}
The split partial isometries of a dagger category have joint codilations if and only if the dagger category is isometry proper and dagger independence satisfies the existence and uniqueness properties. Moreover, when these equivalent conditions hold, dagger independence is weakly stable.
\end{theorem}

\begin{proof}
Each side of the claimed equivalence implies that the dagger category is isometry proper. Indeed, suppose that its split partial isometries have joint codilations, and let \(f, g \colon A \to B\) be isometries such that \(g^\dagger f = \id_A\). Then \((f, g)\) and \((\id_A, \id_A)\) are codilations of \(\id_A\), which is a split partial isometry. So there are isometries \(u\) and \(v\) such that \(uf = v = ug\). Hence \(f = g\) because \(u\) is monic. So suppose that the dagger category is isometry proper. Let \((f, g)\) be a span of isometries. By \cref{codilations-correspond-to-independent-completions}, the codilations of \(gf^\dagger\) are exactly the dagger independent amalgams of \((f, g)\). Hence \(gf^\dagger\) has joint codilations if and only if \(\perp\) satisfies existence and uniqueness for \((f, g)\) (compare \cref{joint-codilations} with \cref{weakly-stable-independence,r:amalg-jcp}). Since every split partial isometry is of the form \(gf^\dagger\), the equivalence follows. The final claim holds because \(\perp\) is symmetric, transitive, and invariant by \cref{dagger-independence-basic-properties}.
\end{proof}

Isometry properness cannot be dropped from \cref{dagger-independence-weakly-stable}: in the dagger category of sets and relations, dagger independence satisfies existence and uniqueness, but the identity morphism of a one-element set does not have joint codilations, as will be shown in \cref{ex:rel}.

\begin{proof}[Proof of \cref{p:epsilon-isomorphism}]
Suppose that \(\Upsilon_\D\) is defined. It is an isomorphism in \(\Dag\) if and only if it is an isomorphism in \(\Cat\). Indeed, the inverse \(G\) of an invertible dagger functor \(F\) is again a dagger functor, as 
\[G(f^\dagger) = G(F(G(f))^\dagger) = GF(G(f)^\dagger) = G(f)^\dagger.\] Since it is the identity on objects, it is an isomorphism in \(\Cat\) if and only if it is full and faithful. By \eqref{e:counit}, it is full if and only if every morphism in \(\D\) admits a codilation. Similarly, it is faithful if and only if every two codilations of the same morphism in \(\D\) are related by \(\sim_{\gtp}\) in \(\Isom(\D)\). In other words, it is full and faithful if and only if \(\D\) has joint codilations. Finally, if \(\D\) has joint codilations, then dagger independence is weakly stable by \cref{dagger-independence-weakly-stable}, so \(\Upsilon_\D\) is defined.
\end{proof}

Every dagger category of Galois types has joint codilations, as \cref{t:idempotent} below shows. Its proof uses the following lemma, which says that every cospan of isometries in such a dagger category becomes the image under \(\Theta\) of a cospan in the original category, once it is composed with an isometry of the form \(\Theta(f)\).

\begin{lemma}
\label{l:isometric-cospans}
Let \((\K, \ind)\) be an object of \(\Ind_{\ws}\), and let \((a, b)\) be a cospan of isometries in \(\Gtp(\K, \ind)\). Then there are a morphism~\(f\) and a cospan \((a', b')\) in \(\K\) such that \(\Theta(f)\) is a morphism of cospans from \((a, b)\) to \((\Theta(a'), \Theta(b'))\).
\end{lemma}

\begin{proof}
Let \((a, b) \colon (X, Y) \to P\). Choose cospans \((a_1, a_2) \colon (X, P) \to A\) and \((b_1, b_2) \colon (Y, P) \to B\) in \(\K\) such that \(a = \gtp(a_1, a_2)\) and \(b = \gtp(b_1, b_2)\). As \(a\) and \(b\) are isometries, \cref{isometry-characterisation} gives \(\Theta(a_2) \circ a = \Theta(a_1)\) and \(\Theta(b_2) \circ b = \Theta(b_1)\). Let \((u, v) \colon (A, B) \to Q\) be an amalgam of the span \((a_2, b_2)\), and let \(f = u a_2 = v b_2\). Then \(\Theta(f) \circ a = \Theta(u a_1)\) and \(\Theta(f) \circ b = \Theta(v b_1)\), so \(f\) and \((a', b') = (u a_1, v b_1)\) are as required.
\end{proof}

\begin{theorem}
\label{t:idempotent}
Let \((\K, \ind)\) be an object of \(\Ind_{\ws}\). Then \(\Gtp(\K, \ind)\) has joint codilations. Consequently, \(\Upsilon_{\Gtp(\K, \ind)}\) is invertible, its inverse is \(\Gtp(\Theta_{(\K, \ind)})\), and \(\Isom(\Gtp(\K, \ind))\) with dagger independence is an object of \(\Ind_{\wsr}\).
\end{theorem}

\begin{proof}
Consider a cospan \((r_1, r_2)\) in \(\K\). We show that \(\Codil(\gtp(r_1, r_2))\) is non-empty and has the joint continuation property. By \cref{eta-reflects-independence}, \((\Theta(r_1), \Theta(r_2))\) is a codilation of \(\gtp(r_1, r_2)\).

Now let \((s_1, s_2)\) and \((t_1, t_2)\) be codilations of \(\gtp(r_1, r_2)\). By \cref{l:isometric-cospans}, there are morphisms of cospans \(\Theta(f)\) from \((s_1, s_2)\) to \((\Theta(s'_1), \Theta(s'_2))\) and \(\Theta(g)\) from \((t_1, t_2)\) to \((\Theta(t'_1), \Theta(t'_2))\), for some cospans \((s'_1, s'_2)\) and \((t'_1, t'_2)\) in \(\K\). As \(\Theta(f)\) and \(\Theta(g)\) are isometries, they are morphisms of codilations of \(\gtp(r_1, r_2)\). So, by \cref{eta-reflects-independence}, both \((s'_1, s'_2)\) and \((t'_1, t'_2)\) have Galois type \(\gtp(r_1, r_2)\). By \cref{galois-similar}, there is a cospan \((u, v)\) in \(\K\) such that \(u s'_1 = v t'_1\) and \(u s'_2 = v t'_2\). Then \(\Theta(u)\) and \(\Theta(v)\) are morphisms of codilations from \((\Theta(s'_1), \Theta(s'_2))\) and \((\Theta(t'_1), \Theta(t'_2))\) to \((\Theta(u s'_1), \Theta(u s'_2))\). Composing gives morphisms of codilations from \((s_1, s_2)\) and \((t_1, t_2)\) to this common codilation.

This shows that \(\Gtp(\K, \ind)\) has joint codilations, and hence, by \cref{p:epsilon-isomorphism}, that \(\Upsilon_{\Gtp(\K, \ind)}\) is defined and invertible. In particular, dagger independence on \(\Isom(\Gtp(\K, \ind))\) is weakly stable, which makes \(\Theta_{(\K, \ind)}\) a morphism in \(\Ind_{\ws}\). So \(\Gtp(\Theta_{(\K, \ind)})\) is defined, and it is inverse to \(\Upsilon_{\Gtp(\K, \ind)}\) by the second triangle identity in the proof of \cref{relative-adjunction-fixed-points}. The final claim follows from \cref{fixed-point-2-equivalence}.
\end{proof}

The relative 2-adjunction of \cref{gal-isom-adj} is thus idempotent, in the following sense. Its counit is invertible at each object of the form \(\Gtp(\K, \ind)\), and its unit is invertible at each object of \(\Ind_{\ws}\) of the form \(\Isom(\D)\) (\cref{dagger-independent-implies-pullback,p:eta-isomorphism}). Consequently, \(\Ind_{\wsr}\) is a reflective 2-subcategory of \(\Ind_{\ws}\), and the reflection of an object \((\K, \ind)\) is \(\Theta_{(\K, \ind)} \colon (\K, \ind) \to \Isom(\Gtp(\K, \ind))\). Indeed, for each object \((\K', \ind')\) of \(\Ind_{\wsr}\), the isomorphism \(\Theta_{(\K', \ind')}\) and the relative 2-adjunction (\cref{gal-isom-adj}) turn precomposition with \(\Theta_{(\K, \ind)}\) into precomposition with the invertible morphism \(\Gtp(\Theta_{(\K, \ind)})\).

Let \(\Dag_{\ws}\) denote the full 2-subcategory of \(\Dag\) on the dagger categories \(\D\) for which dagger independence on \(\Isom(\D)\) is weakly stable, that is, for which \(\Upsilon_\D\) is defined. By definition, \(\Dag_{\jc}\) is contained in \(\Dag_{\ws}\). For instance, \(\ParMono(\Set)\) and \(\Con(\Hilb)\) lie in \(\Dag_{\jc}\), as we will see in \cref{ex:counits}. The following two examples show that the containment is strict.

\begin{example}
\label{dagger-outside-the-2-equivalence}
Let \(\Mat[\N]\) be the dagger category whose objects are the finite sets, whose morphisms \(X \to Y\) are the \(Y \times X\) matrices with entries in~\(\N\), whose composition is matrix multiplication, and whose dagger is the transpose. The matrices of injective partial functions form a dagger subcategory, which is a copy of the full subcategory of \(\ParMono(\Set)\) on the finite sets. It contains every isometry of \(\Mat[\N]\) because the columns of an isometry are orthonormal vectors with entries in \(\N\). Hence dagger independence on \(\Isom(\Mat[\N])\) is given by the pullback squares, which makes it weakly stable as in \cref{ex:running-sets}, so \(\Mat[\N]\) lies in \(\Dag_{\ws}\). It does not lie in \(\Dag_{\jc}\): every morphism with a codilation lies in the subcategory, and the \(1 \times 1\) matrix with entry \(2\) does not. In fact, \(\Upsilon_{\Mat[\N]}\) is, up to isomorphism, the inclusion of the subcategory, by \eqref{e:counit}.
\end{example}

\begin{example}
\label{ex:bounded-hilb}
The dagger category \(\Hilb\) of \cref{ex:running-dagger} has the same isometries as its wide subcategory \(\Con(\Hilb)\), so it lies in \(\Dag_{\ws}\), as will be shown in \cref{ex:counits}. However, since \(\lVert {s_2}^\dagger s_1 \rVert \leq 1\) for every cospan \((s_1, s_2)\) of isometries, only contractions have codilations in \(\Hilb\). So \(\Upsilon_{\Hilb}\) is not full by \eqref{e:counit}, and \(\Hilb\) does not lie in \(\Dag_{\jc}\). In fact, \(\Con(\Hilb)\) lies in \(\Dag_{\jc}\) (\cref{ex:counits} below). So 
\[\Gtp(\Isom(\Hilb), \perp) = \Gtp(\Isom(\Con(\Hilb)), \perp) \cong \Con(\Hilb),\]
and \(\Upsilon_{\Hilb}\) is, up to this isomorphism, the inclusion of \(\Con(\Hilb)\) into \(\Hilb\).
\end{example}

%%%%%%%%%%%%%%%%%%%%%%%%%%%%%%%%%%%%%%%%
%%%%%%%%%%%%%%%%%%%%%%%%%%%%%%%%%%%%%%%%
\section{Independent pushouts, codilators, and weakenings}
\label{independent-pushouts-section}
%%%%%%%%%%%%%%%%%%%%%%%%%%%%%%%%%%%%%%%%
%%%%%%%%%%%%%%%%%%%%%%%%%%%%%%%%%%%%%%%%

So far we have followed the model-theoretic approach to categorical independence~\cite{lieberman-forking_independence_categorical_point_view}. A parallel line of work, motivated by probability theory and computer science, strengthens existence and uniqueness by asking for \emph{independent pushouts}, that is, initial independent amalgams~\cite{simpson-equivalence_conditional_independence_atomic_sheaf_logic}. \Cref{s:correspondence} relates independent pushouts to \emph{codilators}, which are initial codilations~\cite{di_meglio-dagger_categories_relations}. It also introduces weaker versions of independent pushouts and of codilators, and establishes analogous correspondences between these weaker notions. All of these notions are distinct, as is shown in \cref{s:examples}. \Cref{s:factorisation} characterises when the dagger category of Galois types has codilators. From this, the 2-equivalence of the earlier work on dagger categories of relations~\cite[Thm~4.12]{di_meglio-dagger_categories_relations} is recovered as a restriction of our 2-equivalence.

%%%%%%%%%%%%%%%%%%%%%%%%%%%%%%%%%%%%%%%%
\subsection{Independent pushouts and codilators}
\label{s:correspondence}
%%%%%%%%%%%%%%%%%%%%%%%%%%%%%%%%%%%%%%%%

Recall from \cref{r:amalg-jcp} that the existence and uniqueness properties of an invariant independence relation~\(\ind\) mean that each category \(\Amalg_{\ind}(f, g)\) is non-empty and has the joint continuation property. Similarly, a dagger category has joint codilations when each category \(\Codil(h)\) is non-empty and has the joint continuation property (\cref{joint-codilations}). This section is about stronger requirements on these categories: that each of them has an object that is initial or satisfies one of the two following weaker conditions~\cite[Def.~1.1]{tholen-macneille_completion_concrete_categories_local_properties}.\footnote{What we call polyinitial objects were originally called \textit{quasi-initial objects}.}

\begin{definition}
\label{d:initial-variants}
An object~\(I\) of a category is \emph{weakly initial} if, for each object~\(X\), there is a morphism \(I \to X\). An object~\(I\) of a category is \emph{polyinitial} if it is weakly initial and, for each object~\(X\) and all morphisms \(x, x' \colon I \to X\), there is a unique endomorphism~\(a\) of \(I\) such that \(x' = xa\).
\end{definition}

Every initial object is polyinitial, and every polyinitial object is weakly initial. Every endomorphism of a polyinitial object is invertible. So polyinitial objects are unique up to (not necessarily unique) isomorphism.

For example, an algebraic closure~\(\overline{K}\) of a field~\(K\) is polyinitial in the category of algebraically closed field extensions of \(K\) and homomorphisms that fix \(K\). Indeed, for each such extension~\(L\), there is a homomorphism \(\overline{K} \to L\) that fixes \(K\), and it is unique up to an automorphism of \(\overline{K}\) that fixes~\(K\). Other polyinitial objects appear in \cref{independent-polypushout-example,ex:phase-hilbert}.

\begin{remark}
\label{r:polyinitial-sets}
The prefix ``poly-'' comes from the more general notion of a \emph{polyinitial set}~\cite[Defs.~0.9 and~0.12]{lamarche-modelling_polymorphism_categories}: a set~\(\I\) of objects such that, for each object~\(X\) in the ambient category, there is exactly one member~\(I\) of \(\I\) with a morphism \(I \to X\), and, for all morphisms \(x, x' \colon I \to X\), there is a unique endomorphism~\(a\) of \(I\) such that \(x' = xa\). A polyinitial object is the same as the unique element of a singleton polyinitial set. In a non-empty category with the joint continuation property, every polyinitial set is a singleton. In particular, this applies to the categories \(\Amalg_{\ind}(f, g)\) and \(\Codil(h)\) considered at the start of this subsection.
\end{remark}

\begin{definition}
\label{d:pushouts-codilators}
In a category with an independence relation~\(\ind\), an \emph{\(\ind\)\nobreakdash-\hspace{0pt}independent pushout}, \emph{\(\ind\)\nobreakdash-\hspace{0pt}independent polypushout}, or \emph{weak \(\ind\)\nobreakdash-\hspace{0pt}independent pushout} of a span \((f, g)\) is, respectively, an initial, polyinitial, or weakly initial object of \(\Amalg_{\ind}(f, g)\). Similarly, a \emph{codilator}, \emph{polycodilator}, or \emph{weak codilator} of a morphism~\(h\) in a dagger category is, respectively, an initial, polyinitial, or weakly initial object of \(\Codil(h)\).
\end{definition}

The prefix ``\(\ind\)-'' will be omitted when \(\ind\) is clear from the context. Explicitly, let \((f, g) \colon C \to (A, B)\) be a span. An independent amalgam \((i_1, i_2) \colon (A, B) \to P\) of \((f, g)\) is a weak independent pushout when, for each independent amalgam \((u, v) \colon (A, B) \to D\) of \((f, g)\), there is a morphism \(w \colon P \to D\) such that \(w i_1 = u\) and \(w i_2 = v\), that is, such that \cref{d:ind-push} commutes.
\begin{diagram}
	\centering
	\begin{tikzcd}[sep=scriptsize]
		&& D \\
		A & P \\
		C & B
		\arrow["u", out=80, in=-180, from=2-1, to=1-3, looseness=0.8]
		\arrow["{i_1}", from=2-1, to=2-2]
		\arrow["w", from=2-2, to=1-3]
		\arrow["f", from=3-1, to=2-1]
		\arrow["g"', from=3-1, to=3-2]
		\arrow["v"', out=10, in=-100, from=3-2, to=1-3]
		\arrow["{i_2}"', from=3-2, to=2-2]
	\end{tikzcd}
	\caption{}
	\label{d:ind-push}
\end{diagram}
It is an independent polypushout when it also has the following property: for each such amalgam \((u, v)\) and all such morphisms~\(w\) and \(w'\), there is a unique morphism \(p \colon P \to P\) such that \(p i_1 = i_1\), \(p i_2 = i_2\), and \(w' = wp\). It is an independent pushout when, for each such amalgam \((u, v)\), there is exactly one such morphism~\(w\). The three kinds of codilator unpack in a similar way, in terms of morphisms of codilations (\cref{codilations}).

\begin{definition}
\label{d:has-pushouts}
A category~\(\K\) with an independence relation~\(\ind\) \emph{has independent pushouts} if every span in \(\K\) has one. A dagger category \emph{has codilators} if each of its morphisms has one, and it \emph{has codilators of split partial isometries} if each of its split partial isometries does. The same conventions apply to the weakenings and to joint codilations.
\end{definition}

Independent pushouts are the duals of independent pullbacks~\cites[Def.~6.1]{simpson-equivalence_conditional_independence_atomic_sheaf_logic}[Def.~3.12]{di_meglio-dagger_categories_relations}, and codilators were introduced together with their duals, the dilators~\cite[Def.~2.10]{di_meglio-dagger_categories_relations}. Up to duality, a weakly stable independence relation with independent pushouts is the same thing as a system of independent pullbacks with descent~\cite[Defs.~6.1 and~6.2]{simpson-equivalence_conditional_independence_atomic_sheaf_logic}. Indeed, descent is dual to the \textit{if} half of invariance, axioms (IP1) and (IP3) for independent pullbacks give the other half, and independent pushouts give uniqueness, as will be shown in \cref{t:correspondence}\ref{t:correspondence:independence}. Conversely, (IP1) follows from \cref{l:basic-existence}, and (IP4) follows by comparing with an independent amalgam, using uniqueness, invariance, and the fact that independent pushouts are jointly epic~\cite[Lem.~3.16]{di_meglio-dagger_categories_relations}.

Isometry properness (\cref{d:isometry-proper}) is itself a condition on codilators, namely on those of the identity morphisms (compare~\cite[Lems.~2.16 and~3.3]{di_meglio-dagger_categories_relations}).

\begin{proposition}
\label{c:isometry-proper}
The following statements about an object~\(A\) of a dagger category are equivalent:
\begin{enumerate}[(i)]
    \item
    \label{c:isometry-proper:weak}
    the identity morphism~\(\id_A\) has a weak codilator,
    \item
    \label{c:isometry-proper:codilator}
    the cospan \((\id_A, \id_A)\) is a codilator of \(\id_A\), and
    \item
    \label{c:isometry-proper:legs}
    every codilation \((s_1, s_2)\) of \(\id_A\) satisfies \(s_1 = s_2\).
\end{enumerate}
Consequently, a dagger category is isometry proper if and only if each of its identity morphisms has a weak codilator.
\end{proposition}

\begin{proof}
Every codilator is a weak codilator, so \ref{c:isometry-proper:codilator} implies \ref{c:isometry-proper:weak}. Suppose that \ref{c:isometry-proper:weak} holds. Let \((f_1, f_2)\) be a weak codilator of \(\id_A\), and let \(g\) be a morphism of codilations from \((f_1, f_2)\) to \((\id_A, \id_A)\). Then \(g f_1 = \id_A = g f_2\), so \(f_1 = f_2\) because isometries are monic. Each codilation \((s_1, s_2)\) of \(\id_A\) is of the form \((s f_1, s f_2)\) for some isometry~\(s\), so \(s_1 = s_2\). This is \ref{c:isometry-proper:legs}. Finally, suppose that \ref{c:isometry-proper:legs} holds, and let \((s_1, s_2)\) be a codilation of \(\id_A\). A morphism of codilations from \((\id_A, \id_A)\) to \((s_1, s_2)\) is an isometry~\(u\) such that \(s_1 = u = s_2\). As \(s_1 = s_2\), there is exactly one, and \ref{c:isometry-proper:codilator} holds. The final assertion is \cref{d:isometry-proper} because, for all objects~\(A\), \ref{c:isometry-proper:legs} says that all isometries \(s_1\) and \(s_2\) with \({s_2}^\dagger s_1 = \id_A\) are equal.
\end{proof}

\begin{table}
\centering
\begin{tabular}{@{}ll@{}}
    \toprule
    dagger categories & independence relations \\
    \midrule
    codilators & independent pushouts \\
    polycodilators & independent polypushouts \\
    weak codilators & weak independent pushouts \\
    joint codilations & existence and uniqueness \\
    \bottomrule
\end{tabular}
\caption{The properties compared in \cref{t:correspondence}}
\label{tab:correspondence}
\end{table}

By \cref{codilations-correspond-to-independent-completions}, in an isometry-proper dagger category, the codilations of a split partial isometry \(gf^\dagger\) are exactly the dagger independent amalgams of the span \((f, g)\) of isometries. The following theorem says that the two columns of \cref{tab:correspondence} correspond row by row, for split partial isometries, and that each property in the table implies the one below it.

\begin{theorem}
\label{t:correspondence}
The following statements about \cref{tab:correspondence} hold.
\begin{enumerate}[(i)]
    \item
    \label{t:correspondence:rows}
	The split partial isometries in a dagger category have one of the properties in the left-hand column if and only if the dagger category is isometry proper and dagger independence has the corresponding property in the right-hand column.
    \item
    \label{t:correspondence:independence}
	If an independence relation has one of the properties in the right-hand column, then it also has all of the properties beneath that property.
    \item
    \label{t:correspondence:all}
    If all morphisms of a dagger category have one of the properties in the left-hand column, then they also all have all of the properties beneath that property.
\end{enumerate}
\end{theorem}

\begin{proof}
\underline{\ref{t:correspondence:rows}}
The equivalence of joint codilations with existence and uniqueness is \cref{dagger-independence-weakly-stable}. Each of the other three properties on the left implies that the identity morphisms of \(\D\), which are split partial isometries, have weak codilators, and hence, by \cref{c:isometry-proper}, that \(\D\) is isometry proper. As the right-hand side also requires this, we may assume it. Then, by \cref{codilations-correspond-to-independent-completions}, the categories \(\Codil(gf^\dagger)\) and \(\Amalg_{\perp}(f, g)\) coincide for each span \((f, g)\) of isometries. The remaining three equivalences follow because every split partial isometry is of the form \(gf^\dagger\).

\underline{\ref{t:correspondence:independence}}
The first two implications follow from \cref{d:initial-variants}. For the third, let \(\ind\) be an independence relation with weak independent pushouts. It satisfies existence, so the ambient category has the amalgamation property. Let \((u_1, v_1)\) and \((u_2, v_2)\) be independent amalgams of a span, and let \(w_1\) and \(w_2\) be morphisms of cospans from a weak independent pushout of the span to \((u_1, v_1)\) and to \((u_2, v_2)\). An amalgam \((d_1, d_2)\) of the span \((w_1, w_2)\) satisfies \(d_1 w_1 = d_2 w_2\), and hence \(d_1 u_1 = d_2 u_2\) and \(d_1 v_1 = d_2 v_2\). This is the uniqueness property.

\underline{\ref{t:correspondence:all}}
As in \ref{t:correspondence:independence}, only the third implication needs an argument. Let \(\D\) be a dagger category with weak codilators. By \ref{t:correspondence:rows} and \ref{t:correspondence:independence}, dagger independence on \(\Isom(\D)\) satisfies existence, so \(\Isom(\D)\) has the amalgamation property. The argument of \ref{t:correspondence:independence} then applies in \(\Isom(\D)\), with codilations of a morphism in place of independent amalgams of a span (recall the first paragraph of \cref{s:correspondence}).
\end{proof}

\begin{remark}
\label{r:per-morphism}
The last implication in \cref{t:correspondence}\ref{t:correspondence:all} is about all morphisms at once: a single morphism with a codilator need not have joint codilations, even in an isometry-proper dagger category. For example, let \(a\) and \(b\) be the functions from \(\{\ast\}\) to \(\{p_0, p_1\}\) and to \(\{q_0, q_1\}\) that pick out \(p_0\) and \(q_0\), and consider the dagger subcategory of \(\ParMono(\Set)\) that they generate (\cref{ex:pinj}). Its only isometries are \(a\), \(b\), and the identities. So it is isometry proper, and the identity morphism of \(\{\ast\}\) has a codilator, by \cref{c:isometry-proper}. But there are no morphisms of codilations from \((a, a)\) and from \((b, b)\) to a common codilation because \(a\) and \(b\) have no amalgam in the subcategory of isometries. This is where the proof of \cref{t:correspondence} uses the amalgamation property of the category of isometries.
\end{remark}

Isometry properness cannot be dropped from \cref{t:correspondence}\ref{t:correspondence:rows}, not even for codilators and independent pushouts.

\begin{example}
\label{ex:rel}
Let \(\Rel\) be the dagger category of sets and relations, where the dagger is relational converse. For each relation \(r \colon X \to Y\) and each \(x \in X\), let \(r(x)\) denote the set of elements of \(Y\) that are related by \(r\) to \(x\). The image of \(r\) is the subset \(\im r = \bigcup_{x \in X} r(x)\) of \(Y\). A relation \(r\) is an isometry exactly when the sets \(r(x)\) are non-empty and pairwise disjoint~\cite[Sec.~3.1]{heunen-quantum_logic_dagger_kernel_categories}.

Consider a span \((f, g) \colon C \to (A, B)\) of isometries. An independent pushout of it is given by the cospan \((i_1, i_2) \colon (A, B) \to (A \setminus \im f) \sqcup gf^\dagger \sqcup (B \setminus \im g)\) where \(i_1\) is defined for each \(a \in A\) by
\[
	i_1(a) =
	\begin{cases}
		\{a\} \times (gf^\dagger)(a) &\text{if \(a \in \im f\), and}\\
		\{a\} &\text{otherwise,}
	\end{cases}
\]
and \(i_2\) is defined symmetrically. For each 
dagger independent amalgam \((u, v) \colon (A, B) \to D\), the comparison isometry sends each \((a, b) \in gf^\dagger\) to \(u(a) \cap v(b)\), and it agrees with \(u\) on \(A \setminus \im f\) and with \(v\) on \(B \setminus \im g\). Since dagger independence on \(\Isom(\Rel)\) has independent pushouts, it is weakly stable by \cref{dagger-independence-basic-properties,t:correspondence}. 

The identity morphism on the one-element set \(\{\ast\}\) has neither joint codilations nor a weak codilator, despite being a split partial isometry. Indeed, the relations \(s_1 = \{(\ast, 0), (\ast, 1)\}\) and \(s_2 = \{(\ast, 0)\}\) from \(\{\ast\}\) to \(\{0, 1\}\) form a codilation \((s_1, s_2)\) of \(\id_{\{\ast\}}\) with \(s_1 \neq s_2\). So \(\id_{\{\ast\}}\) has no weak codilator, by \cref{c:isometry-proper}. Moreover, morphisms of codilations \(u\) from \((s_1, s_2)\) and \(v\) from \((\id_{\{\ast\}}, \id_{\{\ast\}})\) to a common codilation of \(\id_{\{\ast\}}\) would satisfy \(us_1 = v = us_2\), which is impossible because \(u\) is monic.
\end{example}

The equivalences in \cref{t:correspondence}\ref{t:correspondence:rows} concern only the split partial isometries. For example, \(\Mat[\N]\) and \(\Hilb\) have the same isometries as their dagger subcategories of \cref{dagger-outside-the-2-equivalence,ex:bounded-hilb}. So their split partial isometries have codilators, namely those that they have in these subcategories~\cite[Ex.~2.12 and Prop.~8.1]{di_meglio-dagger_categories_relations}, although some of their other morphisms have no codilation at all.

\begin{example}
\label{ex:probability}
The independence relation \(\ind\) on \(\ProbSB^\op\) from \cref{ex:running-probability} has independent pushouts~\cite[Thm~4]{simpson-probability_sheaves_giry_monad}. Consequently, by \cref{t:correspondence}, it satisfies existence and uniqueness. This completes the verification of weak stability from \cref{ex:running-probability}.
\end{example}

%%%%%%%%%%%%%%%%%%%%%%%%%%%%%%%%%%%%%%%%
\subsection{Examples}
\label{s:examples}
%%%%%%%%%%%%%%%%%%%%%%%%%%%%%%%%%%%%%%%%

Let us now consider examples of the notions introduced in \cref{s:correspondence}. The first five are chosen so that, between them, they show that all of these notions are distinct. All of the examples lie within the 2-equivalence of \cref{fixed-point-2-equivalence}, as each of them shows by checking that every independent square is a pullback (\cref{p:eta-isomorphism}) or that every morphism has a weak codilator (\cref{p:epsilon-isomorphism} and \cref{t:correspondence}\ref{t:correspondence:all}). The following remark therefore applies, and we use it throughout without further mention.

\begin{remark}
\label{r:examples-correspondence}
By \cref{codilations-correspond-to-independent-completions}, in an isometry-proper dagger category, the dagger independent amalgams of a span \((f, g)\) of isometries are the codilations of the split partial isometry \(gf^\dagger\). Hence independent pushouts, independent polypushouts, and weak independent pushouts of \((f, g)\), for dagger independence, are, respectively, codilators, polycodilators, and weak codilators of \(gf^\dagger\). Now let \((\K, \ind)\) be an object of \(\Ind_{\wsr}\). Then \(\Gtp(\K, \ind)\) is isometry proper, and \(\Theta\) is an isomorphism from \((\K, \ind)\) onto \(\Isom(\Gtp(\K, \ind))\) with dagger independence (\cref{p:eta-isomorphism,dagger-independence-weakly-stable,t:idempotent}). So \(\Theta\) identifies the independent amalgams of each span \((f, g)\) in \(\K\) with the codilations of \(\Theta(g) \circ \Theta(f)^\dagger\). Moreover, \(\Theta\) identifies the cospans in \(\K\) with a given Galois type~\(\gamma\), and the morphisms of cospans between them, with the codilations of~\(\gamma\) and the morphisms of codilations (\cref{eta-reflects-independence}). Thus a cospan in \(\K\) is initial, polyinitial, or weakly initial among the cospans with its Galois type exactly when its image under \(\Theta\) is, respectively, a codilator, a polycodilator, or a weak codilator of that Galois type.
\end{remark}

The first category in the next example has independent pushouts, but also a Galois type with no weak codilator. The second has a span with no weak independent pushout, despite every Galois type having joint codilations.

\begin{example}
\label{ex:connected-graphs}
Recall the independence relation~\(\ind\) on \(\RegMono(\Graph)\) from \cref{ex:running-graphs}. Its independent pushouts are the pushouts in \(\Graph\) of the spans of embeddings, by the alternative characterisation of \(\ind\) given there. Recall also the notation \(K_0\), \(K_1\), and \(h\) of \cref{different-compositions}, where each vertex of a graph~\(G\) is identified with the corresponding embedding \(K_1 \to G\). Let \(P_3\) be the path with vertices \(x\), \(c\), and \(y\) and edges \(xc\) and \(cy\), and let \(P_4\) be the path with vertices \(x\), \(c_1\), \(c_2\), and \(y\) and edges \(xc_1\), \(c_1c_2\), and \(c_2y\). Call a cospan \((s_1, s_2) \colon (K_1, K_1) \to D\) of embeddings into a connected graph~\(D\) \emph{separated} if the vertices \(s_1\) and \(s_2\) of \(D\) are distinct and non-adjacent. Then \((x, y) \colon (K_1, K_1) \to P_3\) and \((x, y) \colon (K_1, K_1) \to P_4\) are separated cospans.

We need two facts about separated cospans. The first is that embeddings preserve and reflect separation, and that, for every two separated cospans, there are morphisms of cospans from both to a common separated cospan, obtained by gluing their apices along the two distinguished vertices. The second fact is that there is no separated cospan with morphisms of cospans to both \((x, y) \colon (K_1, K_1) \to P_3\) and \((x, y) \colon (K_1, K_1) \to P_4\). Such a cospan would be isomorphic to the cospan into \(P_3\), since \(P_3\) has no proper connected induced subgraph containing \(x\) and \(y\), and no embedding \(P_3 \to P_4\) fixes \(x\) and \(y\), as \(x\) and \(y\) have a common neighbour in \(P_3\) but not in \(P_4\).

Consider the full subcategory \(\RegMono(\Graph)_\conn\) of \(\RegMono(\Graph)\) on the non-empty connected graphs. The restriction of \(\ind\) is weakly stable. Indeed, symmetry, transitivity, and invariance come from \(\RegMono(\Graph)\). A pushout in \(\Graph\) of a span in \(\RegMono(\Graph)_\conn\) is connected, so it is again an independent pushout. Existence and uniqueness follow, by \cref{t:correspondence}\ref{t:correspondence:independence}. Every independent square is a pullback, as in \(\RegMono(\Graph)\), so \((\RegMono(\Graph)_\conn, \ind)\) lies in \(\Ind_{\wsr}\) (\cref{p:eta-isomorphism}).

However, in the dagger category \(\Gtp(\RegMono(\Graph)_\conn, \ind)\), the morphism \(\gtp(x, y) \colon K_1 \to K_1\), where \((x, y) \colon (K_1, K_1) \to P_3\), has no weak codilator. Indeed, by the first fact, the cospans with Galois type \(\gtp(x, y)\) are exactly the separated cospans, and, by the second, none of them is weakly initial.

Now consider the full subcategory \(\RegMono(\Graph)_{\conn, \emptyset}\) of \(\RegMono(\Graph)\) on the graphs that are connected or empty, with the restriction of \(\ind\). Symmetry, transitivity, and invariance are inherited from \(\RegMono(\Graph)\). To obtain existence and uniqueness from those properties of \(\RegMono(\Graph)\), compose, where needed, with the embedding of a graph into the connected graph obtained by adding a vertex adjacent to all others. Every independent square is a pullback.

Here, the independent amalgams of the span \((h, h) \colon K_0 \to (K_1, K_1)\) are exactly the separated cospans. So \(\Theta(h) \circ \Theta(h)^\dagger\) is the Galois type of the cospan \((x, y) \colon (K_1, K_1) \to P_3\), and, by the second fact, the span \((h, h)\) has no weak independent pushout.
\end{example}

In the next example, every Galois type has a polycodilator, but there is a span with no independent pushout.

\begin{example}
\label{independent-polypushout-example}
Let \(\ind\) be the algebraic independence on \(\Field_\ac\) of \cref{ex:running-fields}. Every morphism of \(\Gtp(\Field_\ac, \ind)\) has a polycodilator. To see this, consider a cospan \((s_1, s_2) \colon (A, B) \to S\) in \(\Field_\ac\). Let \(E\) be the algebraic closure in \(S\) of the compositum of the images of \(s_1\) and \(s_2\), that is, of the subfield of \(S\) that they generate, and let \((e_1, e_2) \colon (A, B) \to E\) be the corestriction of \((s_1, s_2)\) to \(E\). For each cospan \((t_1, t_2) \colon (A, B) \to T\) with the same Galois type, there is, by \cref{galois-similar}, a cospan \((u, v) \colon (S, T) \to U\) such that \(u s_1 = v t_1\) and \(u s_2 = v t_2\). As the image of \(v\) is algebraically closed, \(u\) maps \(E\) into it, which gives a morphism of cospans from \((e_1, e_2)\) to \((t_1, t_2)\). Any two such morphisms agree on the images of \(e_1\) and \(e_2\), hence on their compositum, and so have the same image~\cite[Thm~V.2.8]{lang-algebra}. They therefore differ by a unique automorphism of \(E\) over this compositum. Thus \((e_1, e_2)\) is polyinitial among the cospans with Galois type \(\gtp(s_1, s_2)\), so its image under \(\Theta\) is a polycodilator of \(\gtp(s_1, s_2)\).

For the failure, write \(\overline{K}\) for an algebraic closure of \(K\). The cospan of inclusions \((\overline{\Q(X)}, \overline{\Q(Y)}) \to \overline{\Q(X, Y)}\), the first two closures being taken inside the third, is an independent amalgam of the span of inclusions \(\overline{\Q} \to (\overline{\Q(X)}, \overline{\Q(Y)})\), as \(X\) and \(Y\) are algebraically independent over \(\overline{\Q}\). By the first paragraph this cospan is an independent polypushout of the span. There is a square root \(\sqrt{X + Y}\) of \(X + Y\) in \(\overline{\Q(X, Y)}\) that does not lie in this compositum~\cite[Cor.~2.6]{shapiro-composites_algebraically_closed_fields}, so there is an automorphism of \(\overline{\Q(X, Y)}\) over the compositum that sends \(\sqrt{X + Y}\) to \(-\sqrt{X + Y}\)~\cite[Thm~V.2.8]{lang-algebra}. As this automorphism is a non-identity endomorphism of the cospan, the cospan is not initial. Since an independent pushout would be isomorphic to the cospan, which is polyinitial, the span has no independent pushout.
\end{example}

\Cref{ex:sets-not-two} sits one level below \cref{independent-polypushout-example}: every Galois type has a weak codilator, but there is a span with no independent polypushout.

\begin{example}
\label{ex:sets-not-two}
Let \(\Mono(\Set)_{\neq 2}\) be the full subcategory of \(\Mono(\Set)\) on the sets whose cardinality is not~\(2\). Let \(\ind\) be the restriction of the independence relation on \(\Mono(\Set)\) of \cref{ex:running-sets}, whose independent squares are the pullbacks in \(\Mono(\Set)\). Symmetry, transitivity, and invariance are inherited from \(\Mono(\Set)\). To obtain existence and uniqueness from those properties of \(\Mono(\Set)\), compose, where needed, with an inclusion of the form \(E \to E \sqcup \{\ast\}\), called a \emph{padding}. As \(\Mono(\Set)_{\neq 2}\) is a full subcategory of \(\Mono(\Set)\), every independent square is also a pullback in \(\Mono(\Set)_{\neq 2}\), so \((\Mono(\Set)_{\neq 2}, \ind)\) lies in \(\Ind_{\wsr}\).

Every morphism of the dagger category \(\Gtp(\Mono(\Set)_{\neq 2}, \ind)\) has a weak codilator. Indeed, as in \cref{ex:gtp-set-mono}, sending the Galois type of a cospan to an injective partial function defines an isomorphism from \(\Gtp(\Mono(\Set)_{\neq 2}, \ind)\) to the full subcategory \(\ParMono(\Set)_{\neq 2}\) of \(\ParMono(\Set)\) on the sets whose cardinality is not~\(2\). Use paddings to show that this assignment is full. In \(\ParMono(\Set)_{\neq 2}\), each injective partial function has a weak codilator, namely its codilator in \(\ParMono(\Set)\)~\cite[Ex.~2.12]{di_meglio-dagger_categories_relations}, padded if the apex of that codilator has two elements.

However, the span \(\emptyset \to (\{\ast\}, \{\ast\})\) has no independent polypushout. By the previous paragraph, the cospan \((x, y) \colon (\{\ast\}, \{\ast\}) \to \{x, y, z\}\), obtained by padding the pushout in \(\Set\) of the span, is a weak independent pushout of the span. As the apex of every independent amalgam of the span has at least three elements, an independent polypushout of the span would map bijectively onto \(\{x, y, z\}\), and would therefore be isomorphic to \((x, y)\). But \((x, y)\) is not polyinitial: the identity is its only automorphism, whereas the morphisms of cospans from \((x, y) \colon (\{\ast\}, \{\ast\}) \to \{x, y, z\}\) to \((x, y) \colon (\{\ast\}, \{\ast\}) \to \{x, y, z, w\}\) that send \(z\) to \(z\) and to \(w\) are distinct.
\end{example}

The next example separates the same two properties as \cref{independent-polypushout-example}. It is constructed as a quotient of the dagger category \(\Con(\Hilb)\) of \cref{ex:running-dagger}.

\begin{example}
\label{ex:phase-hilbert}
Let \(\TT\) be the set of complex numbers of modulus~\(1\). Call contractions \(f, f' \colon A \to B\) equivalent if \(f' = \lambda f\) for some \(\lambda \in \TT\) (compare~\cite[Ex.~3.4]{tull-quotient_categories_phases}), and write \([f]\) for the equivalence class of~\(f\). Let \(\Con(\Hilb)/\TT\) be the dagger category whose objects are the Hilbert spaces, and whose morphisms \(A \to B\) are the equivalence classes of contractions \(A \to B\), with composition \([g][f] = [gf]\) and dagger \([f]^\dagger = [f^\dagger]\). Its isometries are the equivalence classes of isometries. Indeed, for each contraction \(h \colon A \to B\) with \(A \neq 0\) and each \(\lambda \in \TT\), if \(h^\dagger h = \lambda \id_A\), then \(\lambda = 1\) because \(h^\dagger h\) is positive (compare~\cite[Ex.~8.12]{tull-quotient_categories_phases}). Hence the codilations of \([f]\) are the cospans \(([s_1], [s_2])\) such that \((s_1, s_2)\) is a codilation of \(f\) in \(\Con(\Hilb)\): if \({s_2}^\dagger s_1 = \lambda f\) with \(\lambda \in \TT\), replace \(s_1\) by \(\bar\lambda s_1\).

Recall that every contraction has a codilator~\cite[Prop.~8.1]{di_meglio-dagger_categories_relations}. For each codilator \((f_1, f_2)\) of a contraction~\(f\), the cospan \(([f_1], [f_2])\) is a polycodilator of \([f]\) in \(\Con(\Hilb)/\TT\). Indeed, let \(u\) and \(v\) be isometries such that \([u]\) and \([v]\) are morphisms of codilations from \(([f_1], [f_2])\) to the same codilation \(([s_1], [s_2])\). Then \(v f_1 = \alpha u f_1\) and \(v f_2 = \beta u f_2\) for some \(\alpha, \beta \in \TT\). Hence \(f = (v f_2)^\dagger v f_1 = \bar\beta \alpha f\). Since \((\alpha f_1, \beta f_2)\) is therefore a codilation of \(f\), universality of the codilator \((f_1, f_2)\) yields an isometry~\(w\) such that \(w f_1 = \alpha f_1\) and \(w f_2 = \beta f_2\). Both \(uw\) and \(v\) are morphisms of codilations from \((f_1, f_2)\) to \((v f_1, v f_2)\), so \(uw = v\). Thus \([w]\) is an endomorphism of \(([f_1], [f_2])\) with \([u][w] = [v]\), and it is unique, as \([u]\) is monic. In particular, every morphism of \(\Con(\Hilb)/\TT\) has a weak codilator, so \(\Con(\Hilb)/\TT\) lies in \(\Dag_{\jc}\) (\cref{p:epsilon-isomorphism} and \cref{t:correspondence}\ref{t:correspondence:all}).

However, for dagger independence, the span \(([0], [0]) \colon 0 \to (\CC, \CC)\) of isometries has no independent pushout. By \cref{c:isometry-proper}, \(\Con(\Hilb)/\TT\) is isometry proper. So the independent amalgams of the span are the codilations of \([0_{0, \CC}]\,{[0_{0, \CC}]}^\dagger = [0_{\CC, \CC}]\), that is, the cospans \(([s_1], [s_2]) \colon (\CC, \CC) \to D\) of isometries with \({s_2}^\dagger s_1 = 0\). For each of them, the unitary \(\id_D - 2 s_2 {s_2}^\dagger\) fixes \(s_1\) and negates \(s_2\). As this unitary is not a scalar multiple of the identity, its equivalence class is a non-identity endomorphism of \(([s_1], [s_2])\). Therefore no independent amalgam of the span is initial.
\end{example}

In \cref{ex:rational-contractions}, every morphism has a weak codilator and every split partial isometry has a codilator, but there is a morphism with no polycodilator.

\begin{example}
\label{ex:rational-contractions}
Let \(\Con(\Mat[\Q])\) be the dagger category whose objects are the spaces \(\Q^n\) with the standard inner product, whose morphisms \(M \colon \Q^m \to \Q^n\) are the rational \(n \times m\) matrices such that \(\lvert Mx \rvert \leq \lvert x \rvert\) for all \(x \in \Q^m\), and whose dagger is the transpose. Its isometries are the matrices with orthonormal columns. Hence a cospan \((S_1, S_2) \colon (\Q^m, \Q^n) \to \Q^p\) is a codilation of \(M\) exactly when \([S_1 \;\; S_2]^\top [S_1 \;\; S_2] = G_M\), where \(G_M = \bigl[\begin{smallmatrix} I & M^\top \\ M & I \end{smallmatrix}\bigr]\).

Every morphism~\(M\) of \(\Con(\Mat[\Q])\) has a weak codilator. Indeed, by the diagonalisation of quadratic forms~\cite[Cor.~I.2.4]{lam-introduction_quadratic_forms_fields}, there is an invertible rational matrix~\(P\) such that \(P^\top G_M P\) is diagonal. Its diagonal entries are non-negative because \(z^\top G_M z = \lvert Mx + y \rvert^2 + \lvert x \rvert^2 - \lvert Mx \rvert^2 \geq 0\) for each rational \(z = [x^\top \;\; y^\top]^\top\). Being non-negative rational numbers, these entries are sums of squares of rational numbers, so \(P^\top G_M P = C^\top C\) for some rational matrix~\(C\). Then \(E = C P^{-1}\) satisfies \(E^\top E = G_M\), and the two blocks of columns of \(E\) form a codilation of \(M\). Now let \((S_1, S_2) \colon (\Q^m, \Q^n) \to \Q^p\) and \((T_1, T_2) \colon (\Q^m, \Q^n) \to \Q^q\) be codilations of \(M\), where \(p \leq q\). As \([S_1 \;\; S_2]^\top [S_1 \;\; S_2] = G_M = [T_1 \;\; T_2]^\top [T_1 \;\; T_2]\), the map \([S_1 \;\; S_2] z \mapsto [T_1 \;\; T_2] z\) is well defined and preserves inner products. If we regard \(\Q^p\) as a subspace of \(\Q^q\), this map extends to an isometry of \(\Q^q\), by Witt's theorem~\cite[Ch.~1, Thm~5.3]{scharlau-quadratic_hermitian_forms}. The restriction of that isometry to \(\Q^p\) is a morphism of codilations from \((S_1, S_2)\) to \((T_1, T_2)\). Therefore each codilation of \(M\) of minimal apex dimension is a weak codilator.

Moreover, every split partial isometry of \(\Con(\Mat[\Q])\) has a codilator. To see this, let \(M = B A^\top\) for isometries \(A \colon \Q^k \to \Q^m\) and \(B \colon \Q^k \to \Q^n\). By Witt's theorem, there are isometries \(A' \colon \Q^{m-k} \to \Q^m\) and \(B' \colon \Q^{n-k} \to \Q^n\) such that \([A' \;\; A] \colon \Q^m \to \Q^m\) and \([B \;\; B'] \colon \Q^n \to \Q^n\) are isometries. Let \((M_1, M_2) \colon (\Q^m, \Q^n) \to \Q^{m+n-k}\) be the cospan with \({M_1}^\top = [A' \;\; A \;\; 0]\) and \({M_2}^\top = [0 \;\; B \;\; B']\). As \([A' \;\; A]\) and \([B \;\; B']\) are unitary, the legs \(M_1\) and \(M_2\) are isometries whose images together span the apex, and \({M_2}^\top M_1 = B A^\top = M\). Hence, for each codilation \((S_1, S_2)\) of \(M\), the map \([M_1 \;\; M_2] z \mapsto [S_1 \;\; S_2] z\) is defined on the whole apex. As in the previous paragraph, it preserves inner products, and it is the only morphism of codilations from \((M_1, M_2)\) to \((S_1, S_2)\).

In contrast, the morphism \(1/3 \colon \Q \to \Q\) has no polycodilator. Its codilations with apex $\Q^n$ are the pairs \((u, v)\) of rational unit vectors in $\Q^n$ such that \(v^\top u = 1/3\). For example, the vectors \(x = [2/3 \;\; 2/3 \;\; 1/3]^\top\) and \(y = [0 \;\; 0 \;\; 1]^\top\) form a codilation with apex $\Q^3$. There are no codilations of \(1/3\) with apices \(\Q^0\) or \(\Q^1\). Nor are there any with apex \(\Q^2\): in the orthonormal basis \((v, \rho v)\), where \(\rho\) is the rotation by \(\pi/2\), the vector~\(u\) has coordinates \(1/3\) and~\(t\) for some \(t \in \Q\), and \(\lvert u \rvert = 1\) forces \((3t)^2 = 8\). So if \(1/3\) had a polycodilator, its apex would have dimension at least \(3\). Since polyinitiality would yield an isometry to \((x, y)\), the apex of the polycodilator would actually have dimension exactly \(3\). Hence the induced isometry to \((x, y)\), being an isometric square matrix, would actually be unitary. But \((x, y)\) is not a polycodilator. Indeed, consider the inclusion \(J \colon \Q^3 \to \Q^4\) on the first three coordinates. There are two morphisms of codilations from \((x, y)\) to \((Jx, Jy)\) with different images: \(J\) itself, and the linear map that agrees with \(J\) on \(x\) and~\(y\) and sends \([1 \;\; {-1} \;\; 0]^\top\) to \([1/3 \;\; {-1/3} \;\; 0 \;\; 4/3]^\top\).
\end{example}

Finally, prime extensions from model theory give rise to a whole family of examples of independence relations with weak independent pushouts. The rest of this subsection assumes familiarity with some stability theory, including types, prime extensions, \(\omega\)-stability, and forking~\cite{marker-model_theory_introduction}. Readers without this background can safely skip to \cref{s:factorisation}.
\begin{definition}
\label{mod-t}
For a first-order theory $T$, write $\Mod(T)$ for the category of models of $T$ with elementary embeddings.
\end{definition}
\begin{theorem}
\label{omega-stability-implies-weak-independent-pushouts}
Let \(T\) be a complete countable \(\omega\)-stable first-order theory. Then non-forking independence on \(\Mod(T)\) is a stable independence relation with weak independent pushouts and such that independent squares are pullback squares.
\end{theorem}
We have not defined what a stable independence relation is. For the interested reader we refer to \cite[Definition 3.24]{lieberman-forking_independence_categorical_point_view}, but for this paper it is enough to know that any stable independence relation is in particular weakly stable (by definition).

Our proof will use the following well-known theorem~\cite[Thm~4.2.20]{marker-model_theory_introduction}.

\begin{theorem}
\label{omega-stable-yields-prime-extensions}
Let \(T\) be a complete countable \(\omega\)-stable first-order theory. Then, for each subset~\(A\) of a model~\(M\) of \(T\), there is an elementary submodel \(N\) of \(M\) that contains \(A\) and is prime over \(A\).
\end{theorem}
We briefly recall that being prime over \(A\) means that any partial elementary map \(A \to M'\), with \(M' \models T\), extends to an elementary map \(N \to M'\).

\begin{proof}[Proof of \cref{omega-stability-implies-weak-independent-pushouts}]
As \(T\) is \(\omega\)-stable, it is stable, so non-forking independence on \(\Mod(T)\) is a stable independence relation \cite[Example 3.31(5)]{lieberman-forking_independence_categorical_point_view}. The fact that independent squares are pullback squares is quickly proved from the definition of forking (see e.g., \cite[Remark 7.1.3(1)]{tentCourseModelTheory2012}).

Let \(C \to (A, B)\) be a span in \(\Mod(T)\). By existence, it has an independent amalgam \((A, B) \to D\), and we may assume that all of these elementary embeddings are inclusions. By \cref{omega-stable-yields-prime-extensions}, there is an elementary submodel~\(P\) of \(D\) that contains \(A \cup B\) and is prime over \(A \cup B\). The inclusions \((i_1, i_2) \colon (A, B) \to P\) form an independent amalgam of the span, by invariance. Let \((u, v) \colon (A, B) \to E\) be another independent amalgam of the span. By uniqueness, there are elementary embeddings \(d_1 \colon P \to F\) and \(d_2 \colon E \to F\) such that \(d_1 i_1 = d_2 u\) and \(d_1 i_2 = d_2 v\). Consequently, the map \(A \cup B \to E\) that agrees with \(u\) on \(A\) and with \(v\) on \(B\) is the restriction of \({d_2}^{-1} d_1\) to \(A \cup B\). So it is well defined and, as \(d_1\) and \(d_2\) are elementary embeddings, partial elementary. As \(P\) is prime over \(A \cup B\), the map extends to an elementary embedding \(w \colon P \to E\), and then \(w i_1 = u\) and \(w i_2 = v\).
\end{proof}

For example, for each \(p\) that is either prime or zero, the theory \(\mathrm{ACF}_p\) of algebraically closed fields of characteristic~\(p\) is countable, complete, and model complete~\cite[Cor.~3.2.3]{marker-model_theory_introduction}, and it is \(\omega\)-stable~\cite[Cor.~4.1.18 and the discussion after Def.~4.2.17]{marker-model_theory_introduction}. So \(\Mod(\mathrm{ACF}_p)\) is the full subcategory of \(\Field_\ac\) on the fields of characteristic~\(p\). On \(\Mod(\mathrm{ACF}_p)\), non-forking independence is algebraic independence~\cite[Cor.~8.5.13]{tentCourseModelTheory2012} (see \cref{ex:running-fields}), so the weak independent pushouts that \cref{omega-stability-implies-weak-independent-pushouts} gives are even independent polypushouts, by \cref{independent-polypushout-example}.

%%%%%%%%%%%%%%%%%%%%%%%%%%%%%%%%%%%%%%%%
\subsection{Jointly epic cospans and Galois types}
\label{s:factorisation}
%%%%%%%%%%%%%%%%%%%%%%%%%%%%%%%%%%%%%%%%

Both this paper and the earlier work on dagger categories of relations~\cite{di_meglio-dagger_categories_relations} represent co-relations by cospans. In the earlier work, a co-relation is an isomorphism class of jointly epic cospans. Composing two of them uses an independent pushout and a factorisation through a jointly epic cospan, both of which the earlier work assumes to exist. Here, a co-relation is the Galois type of an arbitrary cospan, and Galois types can be composed whenever the independence relation is weakly stable (\cref{s:gtp-category}).

A cospan \((a, b) \colon (A, B) \to D\) in a category \emph{factors through} a cospan \((e_1, e_2) \colon (A, B) \to E\) if there is a morphism of cospans from \((e_1, e_2)\) to \((a, b)\), that is, a morphism \(m \colon E \to D\) such that \(a = m e_1\) and \(b = m e_2\). The two cospans are then related by \(\sim_{\gtp}\), so they have the same Galois type whenever the category has the amalgamation property. The following theorem relates such factorisations to codilators. This theorem and the lemmas on which it depends generalise results about dagger categories with codilators~\cite[Lem.~3.22 and Props~3.24 and~4.3]{di_meglio-dagger_categories_relations}.

\begin{theorem}
\label{t:factorisation}
Let \(\ind\) be a weakly stable independence relation on a category~\(\K\). If every cospan in \(\K\) factors through a jointly epic cospan, then \(\Gtp(\K, \ind)\) has codilators. The converse holds when every morphism in \(\K\) is a regular monomorphism.
\end{theorem}

The proof uses the following two lemmas.

\begin{lemma}
\label{l:codilator-jointly-epic}
In a dagger category with joint codilations, a codilation of a morphism~\(s\) is jointly epic in the subcategory of isometries if and only if it is a codilator of~\(s\).
\end{lemma}

\begin{proof}
Let \((s_1, s_2) \colon (A, B) \to S\) be a codilation of a morphism \(s \colon A \to B\). Suppose that \((s_1, s_2)\) is jointly epic in the subcategory of isometries. Let \((t_1, t_2) \colon (A, B) \to T\) be a codilation of~\(s\). There are isometries \(u \colon S \to Q\) and \(v \colon T \to Q\) such that \(u s_j = v t_j\) for each \(j \in \{1, 2\}\). By \cref{p:epsilon-isomorphism,fixed-point-2-equivalence,p:eta-isomorphism}, in the subcategory of isometries, \(v\) is the equaliser of some parallel pair \(f, g \colon Q \to R\). Then \(f u s_j = f v t_j = g v t_j = g u s_j\) for each \(j \in \{1, 2\}\), so \(f u = g u\) because \((s_1, s_2)\) is jointly epic. Universality of the equaliser yields an isometry \(w \colon S \to T\) such that \(u = v w\). As \(v\) is monic, \(w s_j = t_j\) for each \(j \in \{1, 2\}\). So \(w\) is a morphism of codilations from \((s_1, s_2)\) to \((t_1, t_2)\), and it is the only one, as \((s_1, s_2)\) is jointly epic.

Conversely, suppose that \((s_1, s_2)\) is a codilator of~\(s\). Let \(f, g \colon S \to X\) be isometries satisfying \(f s_j = g s_j\) for each \(j \in \{1, 2\}\). Then \(f\) and \(g\) are both morphisms of codilations from \((s_1, s_2)\) to the codilation \((f s_1, f s_2)\), so \(f = g\).
\end{proof}

\begin{lemma}
\label{l:jointly-epic-codilator}
Let \(\ind\) be a weakly stable independence relation on a category~\(\K\), and let \((e_1, e_2) \colon (A, B) \to E\) be a cospan in \(\K\). If \((e_1, e_2)\) is jointly epic, then \((\Theta(e_1), \Theta(e_2))\) is a codilator of \(\gtp(e_1, e_2)\) in \(\Gtp(\K, \ind)\). The converse holds when every morphism in \(\K\) is monic.
\end{lemma}

\begin{proof}
By \cref{eta-reflects-independence}, the cospan \((\Theta(e_1), \Theta(e_2))\) is a codilation of \(\gtp(e_1, e_2)\). As \(\Gtp(\K, \ind)\) has joint codilations (\cref{t:idempotent}), this codilation is a codilator if and only if it is jointly epic in \(\Isom(\Gtp(\K, \ind))\), by \cref{l:codilator-jointly-epic}.

Suppose that \((e_1, e_2)\) is jointly epic. We show that \((\Theta(e_1), \Theta(e_2))\) is jointly epic in \(\Isom(\Gtp(\K, \ind))\). Let \(f, g \colon E \to X\) be isometries in \(\Gtp(\K, \ind)\) such that \(f \circ \Theta(e_j) = g \circ \Theta(e_j)\) for each \(j \in \{1, 2\}\). By \cref{l:isometric-cospans}, there are morphisms \(h \colon X \to Y\) and \(f', g' \colon E \to Y\) in \(\K\) such that \(\Theta(h) \circ f = \Theta(f')\) and \(\Theta(h) \circ g = \Theta(g')\). Then, for each \(j \in \{1, 2\}\), we have \(\Theta(f' e_j) = \Theta(g' e_j)\), so there is a cospan \((k_j, \ell_j) \colon (Y, Y) \to Z_j\) such that \(k_j f' e_j = \ell_j g' e_j\) and \(k_j \id_Y = \ell_j \id_Y\) (\cref{galois-similar}); thus \(k_j = \ell_j\), and \(k_j f' e_j = k_j g' e_j\). By the existence property of \(\ind\), there is a morphism~\(k\) that factors through both \(k_1\) and \(k_2\), and so \(k f' e_j = k g' e_j\) for each \(j \in \{1, 2\}\). Hence \(k f' = k g'\) because \((e_1, e_2)\) is jointly epic. So \(\Theta(k h) \circ f = \Theta(k h) \circ g\), and \(f = g\) because isometries are monic.

Conversely, if every morphism in \(\K\) is monic, then \(\Theta\) is faithful (\cref{comparison-faithful}), and faithful functors reflect jointly epic cospans.
\end{proof}

\begin{proof}[Proof of \cref{t:factorisation}]
If every cospan in \(\K\) factors through a jointly epic cospan, then each morphism in \(\Gtp(\K, \ind)\) is the Galois type of a jointly epic cospan, and so has a codilator, by \cref{l:jointly-epic-codilator}.

Conversely, suppose that every morphism in \(\K\) is a regular monomorphism and that \(\Gtp(\K, \ind)\) has codilators. Let \((a, b) \colon (A, B) \to D\) be a cospan in \(\K\). By \cref{p:eta-isomorphism}, \(\Theta\) is an isomorphism from \(\K\) onto \(\Isom(\Gtp(\K, \ind))\). So \(\gtp(a, b)\) has a codilator of the form \((\Theta(e_1), \Theta(e_2))\) for some cospan \((e_1, e_2) \colon (A, B) \to E\) in \(\K\), whose Galois type is \(\gtp(a, b)\) by \cref{eta-reflects-independence}. This cospan is jointly epic, by \cref{l:jointly-epic-codilator}. The morphism of codilations from \((\Theta(e_1), \Theta(e_2))\) to \((\Theta(a), \Theta(b))\) is of the form \(\Theta(m)\) for some morphism \(m \colon E \to D\) in \(\K\). Since \(\Theta\) is faithful, \(m e_1 = a\) and \(m e_2 = b\). Hence \((a, b)\) factors through the jointly epic cospan \((e_1, e_2)\).
\end{proof}

To compare the two representations of co-relations, we first recall the setting of the earlier work, which is that of \emph{epi-regular independence categories}. The dual of their definition is as follows~\cite[Defs.~3.1 and~3.26]{di_meglio-dagger_categories_relations}.\footnote{The earlier work calls the dual notion a \emph{mono-coregular co-independence category}~\cite[Sec.~6]{di_meglio-dagger_categories_relations}; we omit the prefix ``co-''. Although the definition there differs from \cref{d:mono-coregular}, the two are equivalent~\cite[Prop.~3.20(iv), Cor.~3.33, and the discussion after Def.~3.1]{di_meglio-dagger_categories_relations}.}

\begin{definition}
\label{d:mono-coregular}
A \emph{mono-coregular independence category} is a category equipped with a symmetric and transitive independence relation satisfying basic existence, such that
\begin{enumerate}[(M1)]
    \item
    \label{d:mono-coregular:pushouts}
    every span has an independent pushout,
    \item
    \label{d:mono-coregular:factorisation}
    every cospan factors through a jointly epic cospan, and
    \item
    \label{d:mono-coregular:regular}
    every morphism is a regular monomorphism.
\end{enumerate}
\end{definition}

The following proposition restates the definition in terms of weak stability. Its three conditions are the hypotheses of \cref{t:factorisation} and of its converse.

\begin{proposition}
\label{p:mono-coregular}
A category equipped with an independence relation is a mono-coregular independence category if and only if the independence relation is weakly stable, every cospan factors through a jointly epic cospan, and every morphism is a regular monomorphism. In that case, the independent pushouts are exactly the jointly epic independent amalgams.
\end{proposition}

\begin{proof}
Let \((\K, \ind)\) be a mono-coregular independence category. Then \(\ind\) is symmetric and transitive by definition, and it is invariant~\cite[Lems.~3.11 and~3.28]{di_meglio-dagger_categories_relations}. By \cref{t:correspondence}\ref{t:correspondence:independence}, \ref{d:mono-coregular:pushouts} implies existence and uniqueness. So \(\ind\) is weakly stable.

Conversely, let \(\ind\) be a weakly stable independence relation on a category~\(\K\), and suppose that \ref{d:mono-coregular:factorisation} and \ref{d:mono-coregular:regular} hold. Symmetry and transitivity are part of weak stability, and basic existence holds by \cref{l:basic-existence}. By \cref{t:factorisation}, the dagger category \(\Gtp(\K, \ind)\) has codilators. So dagger independence on its isometries has independent pushouts, by \cref{t:correspondence}\ref{t:correspondence:rows}. By \cref{p:eta-isomorphism}, \(\Theta\) is an isomorphism from \((\K, \ind)\) onto \(\Isom(\Gtp(\K, \ind))\) with dagger independence, and \ref{d:mono-coregular:pushouts} follows.

For the final claim, note that \((\K, \ind)\) is an object of \(\Ind_{\wsr}\), by \cref{p:eta-isomorphism}, as every morphism in \(\K\) is a regular monomorphism. So, by \cref{r:examples-correspondence}, \(\Theta\) identifies the independent amalgams of each span \((f, g)\) in \(\K\) with the codilations of \(\Theta(g) \circ \Theta(f)^\dagger\). The independent pushouts are those whose image is a codilator, and these are the jointly epic ones, by \cref{l:jointly-epic-codilator}. This last argument uses only weak stability and \ref{d:mono-coregular:regular}.
\end{proof}

For each mono-coregular independence category \((\K, \ind)\), let \(\Corel(\K, \ind)\) denote the dagger category of relations of the earlier work~\cite[Prop.~4.1]{di_meglio-dagger_categories_relations}, formed in the dual of \((\K, \ind)\). Its objects are the objects of \(\K\), and its morphisms are the isomorphism classes of jointly epic cospans in \(\K\). Two composable morphisms are composed by forming an independent pushout of the inner legs of representatives and then taking the jointly epic part of a factorisation of the resulting cospan. The dagger swaps the legs.

By \cref{p:mono-coregular}, each mono-coregular independence category is weakly stable, so its dagger category of Galois types is defined.

\begin{proposition}
\label{jointly-epic-vs-galois-types}
Let \((\K, \ind)\) be a mono-coregular independence category. Sending each jointly epic cospan to its Galois type defines an isomorphism of dagger categories from \(\Corel(\K, \ind)\) to \(\Gtp(\K, \ind)\).
\end{proposition}

\begin{proof}
The assignment is clearly well defined. It preserves identities and the dagger by definition. It also preserves composition: an independent pushout is an independent amalgam and factoring does not change the Galois type. So it is an identity-on-objects dagger functor. It is full by \ref{d:mono-coregular:factorisation}, as a cospan has the same Galois type as each cospan through which it factors. For faithfulness, let \((e_1, e_2)\) and \((e'_1, e'_2)\) be jointly epic cospans in \(\K\) with the same Galois type. By \cref{l:jointly-epic-codilator}, their images under \(\Theta\) are codilators of that Galois type, so they are isomorphic as codilations. As \(\Theta \colon \K \to \Isom(\Gtp(\K, \ind))\) is an isomorphism (\cref{p:eta-isomorphism}), the original two cospans are isomorphic.
\end{proof}

Thus Galois types extend the earlier representation of co-relations to categories in which cospans need not factor through jointly epic ones. For example, by the contrapositive of \cref{l:jointly-epic-codilator}, the cospan \((x, y) \colon (K_1, K_1) \to P_3\) in \(\RegMono(\Graph)_\conn\) from \cref{ex:connected-graphs} does not factor through a jointly epic cospan. In \(\RegMono(\Graph)\), it factors through the cospan into the edgeless graph on \(\{x, y\}\), which is not connected.

The 2-equivalence of \cref{fixed-point-2-equivalence} restricts to the known 2-equivalence between the 2-category of mono-coregular independence categories and the 2-category of dagger categories with codilators~\cite[Thm~4.12]{di_meglio-dagger_categories_relations}. Indeed, the dagger categories with codilators are objects of \(\Dag_{\jc}\) (\cref{t:correspondence,p:epsilon-isomorphism}). Under the 2-equivalence of \cref{fixed-point-2-equivalence}, they correspond to the mono-coregular independence categories (\cref{t:factorisation,p:mono-coregular}). On these, \(\Corel\) agrees with \(\Gtp\) (\cref{jointly-epic-vs-galois-types}). By \cref{l:jointly-epic-codilator}, the dagger functors that preserve codilators correspond to the functors that preserve independence and jointly epic cospans (and thus independent pushouts, by \cref{p:mono-coregular}). Finally, the 2-cells agree~\cite[Defs.~4.8 and~4.9]{di_meglio-dagger_categories_relations}.

\begin{example}
\label{ex:counits}
The dagger categories \(\ParMono(\Set)\) and \(\Con(\Hilb)\) have codilators~\cite[Ex.~2.12 and Prop.~8.1]{di_meglio-dagger_categories_relations}. So they lie in \(\Dag_{\jc}\), by \cref{t:correspondence,p:epsilon-isomorphism}. Their categories of isometries, \(\Mono(\Set)\) and \(\Isom(\Hilb)\), with dagger independence, are mono-coregular independence categories~\cite[Prop.~3.27]{di_meglio-dagger_categories_relations}. Hence, by \cref{p:mono-coregular}, dagger independence on these isometries is weakly stable. Moreover, the codilators in \(\ParMono(\Set)\) and \(\Con(\Hilb)\) are exactly the cospans that are jointly epic in the category of isometries~\cite[Lem.~3.22]{di_meglio-dagger_categories_relations}. In \(\ParMono(\Set)\), these are the jointly surjective cospans of injective functions. In \(\Con(\Hilb)\), they are the cospans of isometries whose images together span a dense subspace.
\end{example}

There are many other examples of mono-coregular independence categories and their duals. These include the regular monomorphisms of a coregular or rm-adhesive category~\cite[Props~5.1 and~6.1]{di_meglio-dagger_categories_relations}, and the measure-preserving almost surely deterministic morphisms modulo almost sure equality between the probability spaces of a Markov category with conditionals~\cite[Props~3.27 and~7.4]{di_meglio-dagger_categories_relations}.

\section*{Acknowledgements}
Funded by the European Union. Views and opinions expressed are however those of the author(s) only and do not necessarily reflect those of the European Union or the European Research Executive Agency (REA). Neither the European Union nor the granting authority can be held responsible for them.

\textbf{Statement on AI use.} An initial draft of this paper, which included a 2-adjunction restricting to the 2-equivalence of \cref{fixed-point-2-equivalence} and a variant of \cref{t:correspondence}, was produced without AI use. When revising and extending it, AI tools were used in a collaborative capacity: to search the literature, to work out and check proofs, to check citations, and to draft and revise the exposition. In particular, the authors recast the 2-adjunction as a relative 2-adjunction (\cref{gal-isom-adj}) and the proof of the 2-equivalence as a restriction to fixed points (\cref{relative-adjunction-fixed-points}), and the tools worked out parts of the resulting proofs. In answer to the authors' questions, the tools also found the faithfulness criterion of \cref{comparison-faithful}, the extension of the first claim of \cref{t:factorisation} beyond regular monomorphisms (\cref{l:jointly-epic-codilator}), and \cref{ex:rel,ex:rational-contractions,pullback-property-is-necessary,dagger-outside-the-2-equivalence,ex:connected-graphs,ex:phase-hilbert}.

% References
\printbibliography

\end{document}